\pdfoutput=1

\documentclass[11pt,reqno,a4paper]{article}
\usepackage[
  top=2.5cm,
  bottom=2.5cm,
  left=2cm,
  right=2cm
]{geometry}
\usepackage{amsmath,amssymb,amsthm,graphicx,epsfig,float,color,mathtools,enumitem,booktabs,array,authblk}
\usepackage[bb=boondox]{mathalfa}
\definecolor{lightblue}{rgb}{0.22,0.45,0.70}
\definecolor{mygray}{rgb}{0.7,0.7,0.7}
\definecolor{green1}{rgb}{0.09, 0.45, 0.27}
\definecolor{teal1}{rgb}{0.0, 0.50, 0.50}
\definecolor{olive}{rgb}{0.50, 0.50, 0.0}

\usepackage[colorlinks=true,breaklinks=true,linkcolor=lightblue,citecolor=lightblue,urlcolor=lightblue]{hyperref}

\newcommand{\keywords}[1]{%
  \par\medskip\noindent\textbf{Keywords: }%
  \begingroup\def\and{; }#1\endgroup}
\newcommand{\subclass}[1]{%
  \par\medskip\noindent\textbf{Mathematics Subject Classification: }%
  \begingroup\def\and{; }#1\endgroup}

\newtheorem{theorem}{Theorem}
\newtheorem{lemma}{Lemma}
\newtheorem{corollary}{Corollary}

\theoremstyle{definition}

\newtheorem{remark}{Remark}

\numberwithin{equation}{section}
\numberwithin{theorem}{section}
\numberwithin{figure}{section}
\numberwithin{table}{section}
\numberwithin{remark}{section}
\numberwithin{lemma}{section}
\numberwithin{corollary}{section}
\numberwithin{proposition}{section}
\numberwithin{definition}{section}

\newcommand\cero{\boldsymbol{0}}

\newcommand{\jump}[1]{[\![#1]\!]}
\newcommand\vdiv{\mathop{\mathrm{div}}\nolimits}

\newcommand\rot{\mathop{\mathrm{rot}}\nolimits}
\newcommand\bcurl{\mathop{\mathbf{curl}}\nolimits}
\newcommand\bdiv{\mathop{\mathbf{div}}\nolimits}

\newcommand\tr{\mathop{\mathrm{tr}}\nolimits}
\newcommand{\beps}{\boldsymbol{\varepsilon}}

\newcommand{\bS}{\mathbf{S}}

\newcommand{\bP}{\mathbf{P}}
\newcommand{\bQ}{\mathbf{Q}}
\newcommand{\bH}{\mathbf{H}}

\newcommand{\bL}{\mathbf{L}}

\newcommand{\bbS}{\mathbb{S}}
\newcommand{\bbR}{\mathbb{R}}
\newcommand{\bbH}{\mathbb{H}}
\newcommand{\bbL}{\mathbb{L}}
\newcommand{\bbI}{\mathbb{I}}
\newcommand{\bbV}{\mathbb{V}}

\newcommand{\bbP}{\mathbb{P}}
\newcommand{\bbX}{\mathbb{X}}
\newcommand{\bbY}{\mathbb{Y}}

\newcommand\rL{\mathrm{L}}

\newcommand\rH{\mathrm{H}}

\newcommand{\rP}{\mathrm{P}}
\newcommand{\rd}{\mathrm{d}}

\newcommand{\bu}{\boldsymbol{u}}

\newcommand{\bn}{\boldsymbol{n}}
\newcommand{\bs}{\boldsymbol{s}}

\newcommand{\bv}{\boldsymbol{v}}
\newcommand{\bw}{\boldsymbol{w}}
\newcommand{\bx}{\boldsymbol{x}}

\newcommand{\bz}{\boldsymbol{z}}
\newcommand{\be}{\boldsymbol{e}}
\newcommand{\bR}{\boldsymbol{R}}
\newcommand{\bJ}{\boldsymbol{J}}
\newcommand{\ff}{\boldsymbol{f}}
\newcommand{\bphi}{\boldsymbol{\varphi}}
\newcommand{\bpsi}{\boldsymbol{\psi}}
\newcommand{\bnabla}{\boldsymbol{\nabla}}
\newcommand{\bkappa}{\boldsymbol{\kappa}}
\newcommand\bsigma{\boldsymbol{\sigma}}
\newcommand\btau{\boldsymbol{\tau}}
\newcommand\bgamma{\boldsymbol{\gamma}}
\newcommand{\bchi}{\boldsymbol{\chi}}
\newcommand{\bxi}{\boldsymbol{\xi}}
\newcommand{\bzeta}{\boldsymbol{\zeta}}
\newcommand{\eeta}{\boldsymbol{\eta}}

\newcommand\cA{\mathcal{A}}

\newcommand\cC{\mathcal{C}}

\newcommand\cG{\mathcal{G}}
\newcommand\cT{\mathcal{T}}
\newcommand\cE{\mathcal{E}}

\newcommand\cR{\mathcal{R}}
\newcommand\cP{\mathcal{P}}

\newcommand\cI{\mathcal{I}}
\newcommand\cM{\mathcal{M}}
\newcommand\cS{\mathcal{S}}

\newcommand{\xx}{\mathsf{x}}
\newcommand{\yy}{\mathsf{y}}
\newcommand{\ee}{\mathsf{e}}

\DeclareMathOperator*{\argmin}{argmin}
\newcommand\qan{\quad\text{and}\quad}
\newcommand{\sk}{\mathrm{skew}}
\newcommand{\osc}{\mathrm{osc}}

\renewenvironment{proof}{\noindent{\it Proof.}}{\hfill$\square$}
\allowdisplaybreaks

\begin{document}
\title{Parameter-robust residual minimisation methods for fully mixed poroelasticity\thanks{\textbf{Funding:} This work has been partially supported by the National Agency for Research and Development (ANID), Chile, through the Scholarship Program {\sc Becas Chile/2025}-72250012, FONDECYT Regular project 1240643, and the Basal project CENIA (ANID FB210017); and by the Australian Research Council through the \textsc{Future Fellowship} grant FT220100496.}}

\author[1]{Sergio Carrasco}
\author[1]{Syed Zaid Ali Syed Mudzhar}
\author[1]{Sergio Rojas}
\author[1,2]{Ricardo Ruiz-Baier}
\affil[1]{School of Mathematics, Monash University, 9 Rainforest Walk, Clayton 3800 VIC, Australia\\
\texttt{\{sergio.carrascohidalgo,ssye0038,sergio.rojas,ricardo.ruizbaier\}@monash.edu}}
\affil[2]{Universidad Adventista de Chile, Casilla 7-D, Chill\'an, Chile}

\date{\today}
\maketitle

\begin{abstract}
We study the Biot equations of poroelasticity written in terms of stress, discharge flux, displacement, solid rotation, and fluid pressure. We equip the problem with norms that are weighted by the physical parameters. The pressure norm is a sum-space norm and the flux norm is an intersection-space norm, in the spirit of operator preconditioning. In these norms we prove a global inf-sup condition whose constant does not depend on the Lam\'e parameters, the storativity, the Biot--Willis coefficient, or the size of the permeability. The key ingredient is an energy identity that handles the coupling between the stress and the pressure exactly, without any assumption on the size of the Lam\'e parameter $\lambda$. The same holds at the discrete level for Arnold--Falk--Winther elements (stress, displacement, rotation) combined with Brezzi--Douglas--Marini elements (flux, pressure). {For Galerkin, we prove an optimal-order error estimate in an extended discrete norm, with a data oscillation term from the mass balance. We then use the stable formulation in a residual minimisation (MinRes) method with an enriched test space. We prove robust well-posedness and an optimal-order error estimate in the extended discrete norm, with an additional data oscillation term from the enriched pressure tests. Both oscillations vanish when the mass source is elementwise polynomial of the trial pressure degree. We also derive a residual-based a posteriori error estimator and construct block preconditioners for the Galerkin and MinRes systems. Numerical examples illustrate the properties of the methods.}
\subclass{65N30 \and 65N15 \and 65F08 \and 74F10}
\end{abstract}

\section{Introduction}\label{sec:intro}
\paragraph{Scope.} Poroelasticity describes the interaction between the deformation of a porous solid and the flow of a fluid that saturates it. The one-dimensional theory goes back to Terzaghi \cite{terzaghi}, and the three-dimensional theory to Biot \cite{biot41}. The model is used in geomechanics, in biomechanics, and in many other applications. A main difficulty is that the physical parameters (the Lam\'e constants, the storativity, the Biot--Willis coefficient, and the permeability) vary over many orders of magnitude. Discretisations that behave well for moderate parameters can lose accuracy, or produce non-physical pressure oscillations, in the limits of nearly incompressible solids, small storativity, or low permeability \cite{MURAD1992359,RODRIGO2016183,yi14}.

Fully mixed formulations, where the stress and the discharge flux are primary unknowns, are more expensive than the classical displacement--pressure formulation. On the other hand, they give exact local conservation of mass and linear momentum, produce continuous normal fluxes and normal tractions, and are robust with respect to the Lam\'e constant $\lambda$ \cite{elyes19,lee16,baerland2017weakly}. In this paper we use the formulation in terms of stress, pressure, displacement, rotation and flux, with weakly imposed symmetry of the stress \cite{arnold-2007,baerland2017weakly,khan25,lee16,li20}. Related fully mixed and mixed-type schemes include \cite{botti2025fullymixedvirtualelementmethod,bustos26,lamichhane24,yi14}, and parameter-robust discretisations and preconditioners for other formulations of the Biot equations can be found in \cite{boon2021robust,leemardalwinther17,rodrigo2024parameter}. A posteriori error estimators for mixed poroelasticity are available in \cite{caucao23,elyes19,khan25,riedlbeck2017stress}.

The parameter-robust analysis of saddle-point problems with penalty terms is based on the work of Braess \cite{braess96} (see also \cite{boon2021robust}). The main idea is to consider parameter-dependent norms for which the stability constants become independent of the model parameters. For the mixed elasticity part this was done in \cite{baerland2017weakly}, and for the perturbed mixed Darcy part (with flux and pressure) in \cite{baerland2020observation,boon2021robust}. In the latter case{, a key ingredient is the pressure norm, defined through an infimum corresponding to the sum space} $\rL^2(\Omega)+\kappa^{1/2}\rH^1(\Omega)${,  together with a corresponding intersection-space norm for the flux. In the present formulation, these norms are combined with the weighted elasticity norms to establish parameter-robust stability of the coupled problem. The resulting norms also provide the basis for block-diagonal preconditioners through the operator preconditioning framework \cite{mardal-winther}.}

Residual minimisation (MinRes) methods compute a discrete solution by minimising the residual in a dual norm. Related approaches include least-squares finite element methods \cite{jiang2013least} and discontinuous Petrov--Galerkin methods \cite{dpgreview}. In practical DPG methods, the residual is measured in the discrete dual norm induced by an enriched finite-dimensional test-search space; the corresponding residual representative also yields an equivalent mixed formulation \cite[Sections~5--6]{dpgreview}. In the conforming setting used here, the trial space is a subspace of a larger stable test space, as in \cite{calo19,hasbani2023bubble}. Related local constructions use an enriched test space to obtain simultaneously a postprocessed mixed finite element approximation and a residual-based error indicator \cite{muga2023superconvergent}. Introducing the Riesz representative of the discrete residual gives the equivalent Hilbert-space saddle-point system; cf.\cite[Section~2.2, equation~(2.16)]{cohen12}.

The norm of the residual representative is a natural error indicator for adaptive mesh refinement \cite{calo19,hasbani2023bubble}. The same discrete-dual residual principle was extended to neural-network trial classes in the RVPINN method \cite{ROJAS2024116904}. A general a posteriori framework for neural-network approximations, which also controls the residual component not detected by the finite test space, is developed in \cite{fuhrer2025}. In the present work, the residual is measured in the discrete dual norm induced by the parameter-weighted test norm, which includes an infimum-based norm for the pressure. We obtain the required discrete inf-sup condition by choosing the trial space as a subspace of an enriched test space for which the corresponding Galerkin method is uniformly stable. More generally, the abstract MinRes stability and quasi-optimality arguments extend to other trial--test pairs, provided the required discrete inf-sup and continuity bounds hold uniformly in the parameters.

\paragraph{Contributions.} We define parameter-weighted norms for all five unknowns, combining the norms of \cite{baerland2017weakly} for the elasticity block and of \cite{boon2021robust} for the perturbed Darcy block, and we prove a global inf-sup condition with constants independent of $\lambda,\mu,\alpha,s_0$ and of the size of the permeability (Section~\ref{sec:model}). With the ordering of the unknowns used here (stress and flux first), the problem is a non-symmetric perturbed saddle-point problem in which the coupling term is not small; we handle it with an energy identity instead of a perturbation argument as in \cite{abgr26}. The discrete analogue holds for AFW and BDM elements{. For the Galerkin method, we combine discrete stability, canonical interpolation, and the mass balance to obtain optimal-order error bounds in an extended discrete norm with a weighted data oscillation term (Section~\ref{sec:fem}). For MinRes, the enriched pressure tests detect an additional component of the flux divergence. A local flux lifting and the mass balance control this component by the approximation errors and an additional oscillation of the mass datum. Both estimates have parameter-independent constants under the stated weighted regularity assumptions, and both oscillations vanish when the mass datum belongs to the trial pressure space. The weighted norms also yield block-diagonal preconditioners for the Galerkin and MinRes systems (Section~\ref{sec:minres}). Finally, we derive a residual-based a posteriori estimator (Section~\ref{sec:apost}) and compare its effectivity with that of the MinRes indicator in the numerical experiments (Section~\ref{sec:results}).}

\paragraph{Plan of the paper.} The rest of this section contains notation. Section~\ref{sec:model} states the model problem and its weak formulation, introduces the weighted norms, and proves robust well-posedness of the continuous problem. Section~\ref{sec:fem} gives the Galerkin method, its robust stability, and a priori error bounds. Section~\ref{sec:minres} presents the MinRes method, its analysis, and the preconditioners. Section~\ref{sec:apost} derives the residual-based a posteriori error estimator and compares it with the MinRes indicator. Section~\ref{sec:results} contains numerical examples.

\paragraph{Preliminaries and recurrent notation.}
Let $\Omega\subset\bbR^\rd$, $\rd \in \{2,3\}$, be a simply connected, bounded, Lipschitz domain. Its boundary is split into two disjoint parts, $\partial\Omega= \overline{\Gamma_{\mathrm{D}}} \cup \overline{\Gamma_{\mathrm{N}}}$, and we assume that $|\Gamma_{\mathrm{D}}|>0$ and $|\Gamma_{\mathrm{N}}|>0$. The outward unit normal vector is $\bn$. Given a normed space $S$, by $\bS$ and $\bbS$ we denote the vector and tensor extensions $S^\rd$ and $S^{\rd\times \rd}$. For a domain $\mathcal{O}$ we write $(\bullet,\bullet)_{\mathcal{O}}$ for the inner product of $\rL^2(\mathcal{O})$ (also for $\bL^2(\mathcal{O})$ and $\bbL^2(\mathcal{O})$), and $\|\bullet\|_{0,\mathcal{O}}$ for its norm. When $\mathcal{O}=\Omega$ we omit the subscript. For $s\ge0$, $\|\bullet\|_{s,\mathcal{O}}$ and $|\bullet|_{s,\mathcal{O}}$ are the usual norm and seminorm of $\rH^s(\mathcal{O})$.

We use $\bH(\vdiv,\Omega)=\{\bw \in \bL^2(\Omega): \vdiv\bw \in \rL^2(\Omega) \}$ with norm $\|\bw\|_{\vdiv,\Omega}^2:=\|\bw\|^2_{0,\Omega}+\|\vdiv\bw\|^2_{0,\Omega}$, and its tensor version $\bbH(\bdiv,\Omega)$, where $\bdiv$ acts along the rows. We also set
\begin{gather*}
\bH_{\mathrm{N}}(\vdiv,\Omega) := \{\bw\in \bH(\vdiv,\Omega): \bw \cdot \bn = 0 \text{ on } \Gamma_{\mathrm{N}}\},\quad
\bbH_{\mathrm{N}}(\bdiv,\Omega):=\{\btau \in \bbH(\bdiv,\Omega): \btau\bn=\cero\ \text{on}\ \Gamma_{\mathrm{N}}\},\\
\rH^1_{\mathrm{D}}(\Omega):=\{r\in\rH^1(\Omega): r = 0 \text{ on }\Gamma_{\mathrm{D}}\},\qquad
\bbL_{\mathrm{skew}}^2(\Omega):=\{\eeta \in \bbL^2(\Omega):\,\eeta = -\eeta^{\tt t} \}.
\end{gather*}
For tensors $\btau,\bzeta$ we use the transpose $\btau^{\tt t}$, the trace $\tr(\btau)=\sum_i\tau_{ii}$, the product $\btau:\bzeta=\sum_{i,j}\tau_{ij}\zeta_{ij}$, the deviatoric part $\btau^{\tt d} := \btau - \frac{1}{\rd}\tr(\btau)\bbI$, and the skew-symmetric part $\sk(\btau):=\frac12(\btau-\btau^{\tt t})$. Here $\bbI$ is the identity tensor. Note that $\|\btau\|^2_{0,\Omega} = \|\btau^{\tt d}\|^2_{0,\Omega} + \frac1d\|\tr\btau\|^2_{0,\Omega}$.

The space $\rH^{1/2}(\Gamma_{\mathrm{D}})$ contains the restrictions to $\Gamma_{\mathrm{D}}$ of functions in $\rH^{1/2}(\partial\Omega)$, with the quotient norm. For $\btau\in\bbH_{\mathrm{N}}(\bdiv,\Omega)$ and $\bu_{\mathrm{D}}\in\bH^{1/2}(\Gamma_{\mathrm{D}})$ we write $\langle \bu_{\mathrm{D}},\btau\bn\rangle_{\Gamma_{\mathrm{D}}} := \langle \btau\bn, E\bu_{\mathrm{D}}\rangle_{\partial\Omega}$, where $E\bu_{\mathrm{D}}\in\bH^{1/2}(\partial\Omega)$ is any extension of $\bu_{\mathrm{D}}$. This does not depend on the extension, because $\btau\bn$ vanishes on $\Gamma_{\mathrm{N}}$. The same convention is used for $\langle p_{\mathrm{D}},\bw\cdot\bn\rangle_{\Gamma_{\mathrm{D}}}$ with $\bw\in\bH_{\mathrm{N}}(\vdiv,\Omega)$.

When comparing two quantities $a$ and $b$, we write $a \lesssim b$ if $a \leq C b$ with a constant $C$ that does not depend on the mesh size and does not depend on the physical parameters $\lambda,\mu,\alpha,s_0$ and $\bkappa$ (unless we say otherwise). We say that such a constant is \emph{robust}.

\section{The model problem and its robust well-posedness}\label{sec:model}
\subsection{Strong form}
The steady (or one time step of the) Biot system states the balance of momentum and of mass
\begin{align*}
    -\bdiv \bsigma  = \ff  \qan  s_0 {p}+\alpha\vdiv \bu - \vdiv \left(\bkappa \nabla p \right) = g \quad \text{in $\Omega $}.
\end{align*}
Here $\bu$ is the displacement of the solid, $p$ is the fluid pressure, and $\bsigma= 2\mu \beps(\bu) + (\lambda \vdiv\bu- \alpha p) \bbI$ is the total poroelastic Cauchy stress, with $\beps(\bu)= \frac12(\bnabla \bu+(\bnabla\bu)^{\tt t})$. The parameters are the Lam\'e constants $\mu>0$, $\lambda\ge0$, the Biot--Willis coefficient $0\le\alpha\le1$, and the storativity $s_0\ge0$. We assume that they are constant. The analysis below only uses $\alpha\ge0$, and none of the constants depends on $\alpha$. The permeability (divided by the fluid viscosity, and multiplied by the time step in the quasi-static case) $\bkappa$ is a symmetric tensor field, and there are $0<\kappa_1\le\kappa_2$ such that
\begin{equation*}
	\kappa_1|\bxi|^2\leq \bkappa(\bx)\bxi\cdot \bxi\leq \kappa_2|\bxi|^2 \qquad \text{for a.e. $\bx\in \Omega$ and all $\bxi\in \bbR^\rd$}.
\end{equation*}
The data are the body load $\ff$ and the fluid source $g$. The compliance tensor $\cC^{-1}$ (the inverse of the isotropic elasticity tensor $\cC$) acts as
\begin{equation*}
\cC\beps(\bu) = 2\mu\beps(\bu) + \lambda(\vdiv\bu)\bbI,\qquad \cC^{-1}\bsigma = \frac{1}{2\mu}\biggl(\bsigma - \frac{\lambda}{2\mu+\rd\lambda} \tr(\bsigma)\bbI\biggr),
\end{equation*}
and from $\bsigma= \cC\beps(\bu)- \alpha p\bbI$ we obtain $\cC^{-1} (\bsigma +  \alpha p\bbI) = \beps(\bu)$.
The balance of angular momentum states that $\bsigma = \bsigma^{\tt t}$. To impose it weakly, we use the rotation $\bgamma := \frac{1}{2} (\bnabla \bu - [\bnabla \bu]^{\tt t}) = \bnabla \bu -\beps (\bu)$. We also use Darcy's law for the discharge flux, $\bz := -\bkappa \nabla p$, and we note that $\cC^{-1}(\alpha p\bbI) = \frac{\alpha p}{2\mu+\rd\lambda}\bbI$ and $\alpha\vdiv\bu = \alpha\tr\cC^{-1}(\bsigma+\alpha p\bbI)$. Then we arrive at the system
\begin{subequations}\label{eq:poroelast}
\begin{alignat}{2}
 \cC^{-1}\, \bsigma +\frac{\alpha p }{2\mu + \rd\lambda} \bbI & =  \bnabla \bu-\bgamma && \quad \text{in $\Omega$}, \label{eq:poroelast-1}\\
 -\bdiv\bsigma & = \ff  && \quad \text{in $\Omega$}, \label{eq:poroelast-2}\\
 \bsigma & = \bsigma^{\tt t} && \quad \text{in $\Omega$}, \label{eq:poroelast-3}\\
\bkappa^{-1} \bz + \nabla p & = \cero  && \quad \text{in $\Omega$}, \label{eq:poroelast-4}\\
s_0 p + \alpha \tr\cC^{-1} [\bsigma + \alpha p \bbI] + \vdiv\bz & = g && \quad \text{in $\Omega$}, \label{eq:poroelast-5}\\
 \bu  = \bu_{\mathrm{D}}, \quad p & = p_{\mathrm{D}}  && \quad \text{on $\Gamma_{\mathrm{D}}$}, \label{eq:poroelast-bd1}\\
\bsigma\bn  = \cero, \quad  \bz\cdot \bn&=0  && \quad \text{on $\Gamma_{\mathrm{N}}$}. \label{eq:poroelast-bd2}
\end{alignat}\end{subequations}
The unknowns are the stress $\bsigma$, the flux $\bz$, the displacement $\bu$, the rotation $\bgamma$, and the fluid pressure $p$.

\subsection{Weak formulation}
We test \eqref{eq:poroelast} with suitable functions, integrate by parts in \eqref{eq:poroelast-1} and \eqref{eq:poroelast-4}, and use the boundary conditions. We group the two $\rH(\vdiv)$-type unknowns and the three $\rL^2$-type unknowns, as in \cite{khan25,lee16} and in the recent work \cite{abgr26}:
\[\bbV:= \bbH_{\mathrm{N}}(\bdiv,\Omega)\times \bH_{\mathrm{N}}(\vdiv,\Omega), \qquad \bQ:= \bL^2(\Omega)\times \bbL^2_{\mathrm{skew}}(\Omega) \times \rL^2(\Omega),\]
\[    \vec{\bsigma} := (\bsigma, \bz), \  \vec{\btau} := (\btau, \bw) \in \bbV, \qquad  \vec{\bu} := (\bu, \bgamma, p), \  \vec{\bv} := (\bv, \eeta, q) \in \bQ.\]
For $\ff\in \bL^2(\Omega)$, $g\in \rL^2(\Omega)$, $\bu_{\mathrm{D}} \in \bH^{1/2}(\Gamma_{\mathrm{D}})$ and $p_{\mathrm{D}}  \in \rH^{1/2}(\Gamma_{\mathrm{D}})$, the weak formulation reads: find $(\vec{\bsigma}, \vec{\bu}) \in \bbV \times \bQ$  such that
\begin{subequations}\label{eq:weak2}
    \begin{align}
         a(\vec{\bsigma}, \vec{\btau})+b(\vec{\btau}, \vec{\bu}) + d(\btau,p)  &  = F(\vec{\btau})  &&\forall\, \vec{\btau} \in \bbV,\\
    b(\vec{\bsigma},  \vec{\bv}) - d(\bsigma,q) - c(\vec{\bu}, \vec{\bv}) &  = G(\vec{\bv})&&\forall\, \vec{\bv} \in \bQ,
    \end{align}
\end{subequations}
where the bilinear forms are
\begin{gather*}
   a(\vec{\bsigma}, \vec{\btau}) := (\cC^{-1}\bsigma, \btau) + (\bkappa^{-1}\bz,\bw), \qquad
  b(\vec{\btau}, \vec{\bv}) := (\bv, \bdiv \btau) + (\btau, \eeta) - (q , \vdiv \bw), \\
  c(\vec{\bu}, \vec{\bv}):=w_0\,(p,q),\qquad d(\btau,q) := \frac{\alpha}{2\mu+\rd\lambda}(\tr\btau,q),\qquad\text{with}\quad w_0 := s_0 + \frac{\rd\alpha^2}{2\mu+\rd\lambda} \;\ge 0,
\end{gather*}
and the linear functionals are
\begin{gather*} F(\vec{\btau}) : = \langle \bu_{\mathrm{D}},\btau\bn\rangle_{\Gamma_{\mathrm{D}}} - \langle p_{\mathrm{D}},\bw\cdot\bn\rangle_{\Gamma_{\mathrm{D}}}, \qquad G(\vec{\bv}): = - (\ff,\bv) - (g,q).\end{gather*}
 We will often use the global form. Let $\bbX:=\bbV\times\bQ$, and write $\xx = (\vec{\bsigma},\vec{\bu}) = (\bsigma,\bz,\bu,\bgamma,p)$ and $\yy = (\vec{\btau},\vec{\bv}) = (\btau,\bw,\bv,\eeta,q)$ for elements of $\bbX$. We define
\begin{equation}\label{eq:global-form}
\cA(\xx,\yy) := a(\vec{\bsigma}, \vec{\btau}) + b(\vec{\btau}, \vec{\bu}) + d(\btau,p) + b(\vec{\bsigma},  \vec{\bv}) - d(\bsigma,q) - c(\vec{\bu}, \vec{\bv}), \qquad \ell(\yy) := F(\vec{\btau}) + G(\vec{\bv}).
\end{equation}
Then \eqref{eq:weak2} is equivalent to: find $\xx\in\bbX$ such that
\begin{equation}\label{eq:weak-global}
\cA(\xx,\yy) = \ell(\yy)\qquad\forall\,\yy\in\bbX.
\end{equation}

The forms $a$ and $c$ are symmetric and positive semi-definite. Without the coupling term $d$ (that is, for $\alpha=0$), \eqref{eq:weak2} is a perturbed saddle-point problem in the classical form. The term $d$ enters with opposite signs in the two equations, so $\cA$ is not symmetric. Let $\cS:\bbX\to\bbX$ change the sign of the flux and pressure components, $\cS(\btau,\bw,\bv,\eeta,q) := (\btau,-\bw,\bv,\eeta,-q)$. A direct computation shows that
\begin{equation}\label{eq:As}
\begin{aligned}
\cA_{\rm s}(\xx,\yy):=\cA(\xx,\cS\yy) = {}& (\cC^{-1}\bsigma,\btau) + d(\btau,p) + d(\bsigma,q) + c(\vec\bu,\vec\bv) - (\bkappa^{-1}\bz,\bw)\\
& + (\bv,\bdiv\bsigma)+(\bu,\bdiv\btau) + (\bsigma,\eeta)+(\btau,\bgamma) + (p,\vdiv\bw) + (q,\vdiv\bz)
\end{aligned}
\end{equation}
is symmetric. $\cA_{\rm s}$ is the form obtained when Darcy's law and the mass balance are \emph{not} multiplied by $-1$. The map $\cS$ is an isometry for all the norms used below. Therefore, every stability result for $\cA$ is also a stability result for $\cA_{\rm s}$, and vice versa, and the two formulations have the same solution. Note that a symmetric formulation with $(\bsigma,\bz)$ in the first block and a positive semi-definite $a$ does not exist: the restriction of $\cA_{\rm s}$ to the pair $(\bsigma,p)$ is positive semi-definite (see \eqref{eq:e-identity} below), so $\bsigma$ and $p$ are always on the same side of the saddle point.

\subsection{Parameter-weighted norms}\label{sec:wellp}
For the stress, displacement, and rotation we follow \cite{baerland2017weakly}:
\begin{equation}\label{eq:norms-elast}
\|\btau\|^2_{\bbV_1} := \frac{1}{2\mu}\bigl(\|\btau\|^2_{0,\Omega} + \|\bdiv\btau\|^2_{0,\Omega}\bigr),\qquad
\|\bv\|^2_{\bQ_1} := 2\mu\|\bv\|^2_{0,\Omega},\qquad
\|\eeta\|^2_{\bQ_2} := 2\mu\|\eeta\|^2_{0,\Omega}.
\end{equation}
For the flux and the pressure we follow \cite{baerland2020observation,boon2021robust}:
\begin{subequations}\label{eq:norms-fluid}
\begin{align}
\|\bw\|^2_{\bbV_2} &:= \|\bkappa^{-1/2}\bw\|^2_{0,\Omega} + \frac{1}{1+w_0}\|\vdiv\bw\|^2_{0,\Omega}, \label{eq:norm-z}\\
\|q\|^2_{\bQ_3} &:= \inf_{r\in\rH^1_{\mathrm{D}}(\Omega)}\Bigl( (1+w_0)\|q-r\|^2_{0,\Omega} + w_0\|r\|^2_{0,\Omega} + \|\bkappa^{1/2}\nabla r\|^2_{0,\Omega}\Bigr).\label{eq:norm-p}
\end{align}
\end{subequations}
We also use the auxiliary sum-space norm (it does not contain the term $w_0\|r\|^2_{0,\Omega}$)
\begin{equation}\label{eq:norm-sigma}
\|q\|^2_{\Sigma} := \inf_{r\in\rH^1_{\mathrm{D}}(\Omega)}\Bigl( (1+w_0)\|q-r\|^2_{0,\Omega} + \|\bkappa^{1/2}\nabla r\|^2_{0,\Omega}\Bigr).
\end{equation}
Finally, on $\bbV$, $\bQ$ and $\bbX$ we use the product norms
\[\|\vec{\btau}\|^2_{\bbV} := \|\btau\|^2_{\bbV_1} + \|\bw\|^2_{\bbV_2},\qquad
\|\vec{\bv}\|^2_{\bQ} := \|\bv\|^2_{\bQ_1} + \|\eeta\|^2_{\bQ_2} + \|q\|^2_{\bQ_3},\qquad
\|\yy\|^2_{\bbX} := \|\vec{\btau}\|^2_{\bbV} + \|\vec{\bv}\|^2_{\bQ}.\]

\begin{remark}[on the weighted norms]\label{rem:norms}
\begin{enumerate}[label=(\alph*)]
\item For fixed parameters, all these norms are equivalent to the standard norms of $\bbH(\bdiv,\Omega)$, $\bH(\vdiv,\Omega)$, $\bL^2(\Omega)$, $\bbL^2(\Omega)$ and $\rL^2(\Omega)$. So the spaces do not change. What changes is that the stability constants below do not depend on the parameters. In the notation of sum and intersection spaces, $\bbV_2 = \bkappa^{-1/2}\bL^2(\Omega)\cap(1+w_0)^{-1/2}\bH_{\mathrm{N}}(\vdiv,\Omega)$ and $\bQ_3 = (1+w_0)^{1/2}\rL^2(\Omega)+ \bigl[w_0^{1/2}\rL^2(\Omega)\cap\bkappa^{1/2}\rH^1_{\mathrm{D}}(\Omega)\bigr]$.
\item By \cite[Lemma 3.1]{baerland2017weakly} (valid since $|\Gamma_{\mathrm{N}}|>0$) the norm $\|\bullet\|_{\bbV_1}$ is equivalent, with robust constants, to $\bigl((\cC^{-1}\btau,\btau)+(2\mu)^{-1}\|\bdiv\btau\|^2_{0,\Omega}\bigr)^{1/2}$. In \cite{baerland2017weakly} the parameters are scaled such that $\mu$ is of order one, which explains why $2\mu$ does not appear there.
\item Lemma~\ref{lem:sum-norm} below shows that $\|q\|^2_{\bQ_3}$ is equivalent to $w_0\|q\|^2_{0,\Omega}+\|q\|^2_{\Sigma}$. If $w_0\le1$ (which is the typical case after scaling), the factor $1+w_0$ lies in $[1,2]$ and can be dropped. Then we recover the norms $\|\bkappa^{-1/2}\bw\|^2_{0,\Omega}+\|\vdiv\bw\|^2_{0,\Omega}$ and $w_0\|p\|_{0,\Omega}^2 + \inf_{r}(\|p-r\|^2_{0,\Omega}+\|\bkappa^{1/2}\nabla r\|^2_{0,\Omega})$ from \cite[Section 3]{boon2021robust}. The factor $1+w_0$ makes the analysis robust also for large $w_0$, see \cite[eq. (3.7)]{boon2021robust}.
\item With the present ordering of the unknowns, $\|\bullet\|_{\bbX}$ is the energy norm of the Brezzi--Braess theory \cite{braess96}, \cite[Section 2]{boon2021robust}: by Lemma~\ref{lem:sum-norm}(iii) below, {we have $\|\vec\bv\|^2_{\bQ}\le\|\vec\bv\|^2_{\bQ_b} + |\vec\bv|^2_c\le3\|\vec\bv\|^2_{\bQ}$, where} 
\[\|\vec\bv\|^2_{\bQ_b} := 2\mu\|\bv\|^2_{0,\Omega}+2\mu\|\eeta\|^2_{0,\Omega}+\|q\|^2_{\Sigma}\qan |\vec\bv|_c^2 := c(\vec\bv,\vec\bv) = w_0\|q\|^2_{0,\Omega}.\]
Here $\|\bullet\|_{\bQ_b}$ is a norm on $\bQ$, and if the pressure is grouped with the stress instead, the corresponding $\|\bullet\|_{\bQ_b}$ is only a seminorm on the flux, since it does not see divergence-free fluxes. 
\item In \cite{baerland2017weakly} the pressure is in $\rH^1$, with norm $(w_0 p,p)+(\bkappa\nabla p,\nabla p)$. In our mixed setting, the pressure norm becomes the dual-type sum-space norm \eqref{eq:norm-p}.
\end{enumerate}
\end{remark}

\subsection{Preliminary results}
We recall two well-known estimates. Both need $|\Gamma_{\mathrm{N}}|>0$ and $|\Gamma_{\mathrm{D}}|>0$, and their constants depend only on $\Omega$, $\Gamma_{\mathrm{N}}$ and $\Gamma_{\mathrm{D}}$.
\begin{lemma}\label{lem:known}
\begin{enumerate}[label=(\roman*)]
\item There is $C_{\rm d}>0$ such that \cite[Lemmas 2.3 and 2.4]{gatica2006priori}, \cite[eq. (3.3)]{baerland2017weakly}
\begin{equation}\label{eq:Cd}
\|\btau\|^2_{0,\Omega} \le C_{\rm d}\bigl(\|\btau^{\tt d}\|^2_{0,\Omega} + \|\bdiv\btau\|^2_{0,\Omega}\bigr)\qquad\forall\,\btau\in\bbH_{\mathrm{N}}(\bdiv,\Omega).
\end{equation}
\item There is $C_{\rm e}>0$ such that for all $(\bv,\eeta)\in\bL^2(\Omega)\times\bbL^2_{\mathrm{skew}}(\Omega)$ there exists $\btau\in\bbH_{\mathrm{N}}(\bdiv,\Omega)$ with \cite{arnold-2007}, \cite[Section 2.4.3]{gatica2014}, \cite{cgorv2015,khan25}
\begin{equation}\label{eq:Ce}
\bdiv\btau = \bv,\qquad \sk(\btau) = \eeta,\qquad \|\btau\|_{\bdiv,\Omega} \le C_{\rm e}\bigl(\|\bv\|^2_{0,\Omega}+\|\eeta\|^2_{0,\Omega}\bigr)^{1/2}.
\end{equation}
\end{enumerate}
\end{lemma}

The coupling term $d$ is not small in the weighted norms: we only have $|d(\btau,q)|\le\|\btau\|_{\bbV_1}|q|_c$, see \eqref{eq:d-bound} below. So it cannot be treated as a perturbation of the case $\alpha=0$ without restrictions on the parameters (this is the approach of \cite{abgr26}, which requires $\lambda$ to be large enough). Instead, 
we combine $a$, $c$ and $d$ into the elastic energy, and it gives constants that do not depend on the parameters. We define, for $\btau\in\bbL^2(\Omega)$ and $q\in\rL^2(\Omega)$,
\[\cE(\btau,q) := (\cC^{-1}\btau,\btau) + 2d(\btau,q) + w_0\|q\|^2_{0,\Omega},\]
and we denote by $\cE(\bullet,\bullet;\bullet,\bullet)$ the associated symmetric bilinear form.
\begin{lemma}\label{lem:a-props}
For all $\btau\in\bbL^2(\Omega)$ and $q\in\rL^2(\Omega)$ there holds
\begin{equation}\label{eq:e-identity}
\cE(\btau,q) = \bigl(\cC^{-1}(\btau+\alpha q\bbI),\btau+\alpha q\bbI\bigr) + s_0\|q\|^2_{0,\Omega}\;\ge0.
\end{equation}
Moreover,
\begin{subequations}
\begin{gather}
\frac{1}{2\mu}\|\btau^{\tt d}\|^2_{0,\Omega} \le (\cC^{-1}\btau,\btau) \le \frac{1}{2\mu}\|\btau\|^2_{0,\Omega},\label{eq:Cinv-bounds}\\
\cE(\btau,q) \le \frac{2}{2\mu}\|\btau\|^2_{0,\Omega} + 2w_0\|q\|^2_{0,\Omega},\qquad
w_0\|q\|^2_{0,\Omega} \le 2\cE(\btau,q) + \frac{2}{2\mu}\|\btau\|^2_{0,\Omega},\label{eq:a-bounds}\\
|d(\btau,q)|\le(\cC^{-1}\btau,\btau)^{1/2}\bigl(w_0\|q\|^2_{0,\Omega}\bigr)^{1/2}\le\|\btau\|_{\bbV_1}\,|q|_c.\label{eq:d-bound}
\end{gather}
\end{subequations}
\end{lemma}
\begin{proof}
Since $\cC^{-1}(\alpha q\bbI) = \frac{\alpha q}{2\mu+\rd\lambda}\bbI$, expanding the right-hand side of \eqref{eq:e-identity} gives $(\cC^{-1}\btau,\btau) + \frac{2\alpha}{2\mu+\rd\lambda}(q,\tr\btau) + \frac{\rd\alpha^2}{2\mu+\rd\lambda}\|q\|^2_{0,\Omega} + s_0\|q\|_{0,\Omega}^2$, which is $\cE(\btau,q)$. Next, $(\cC^{-1}\btau,\btau) = \frac{1}{2\mu}\|\btau^{\tt d}\|^2_{0,\Omega} + \frac{1}{\rd(2\mu+\rd\lambda)}\|\tr\btau\|^2_{0,\Omega}$ (see \cite[Section 2.4.3]{gatica2014}), and \eqref{eq:Cinv-bounds} follows since $\lambda\ge0$. This also gives \eqref{eq:d-bound}, because 
$$\frac{\alpha}{2\mu+\rd\lambda}\|\tr\btau\|_{0,\Omega}\|q\|_{0,\Omega} = \bigl(\frac{1}{\rd(2\mu+\rd\lambda)}\|\tr\btau\|^2_{0,\Omega}\bigr)^{1/2}\bigl(\frac{\rd\alpha^2}{2\mu+\rd\lambda}\|q\|^2_{0,\Omega}\bigr)^{1/2}.$$ 
For \eqref{eq:a-bounds}, we use that $\cC^{-1}$ is symmetric and positive definite, so $(\cC^{-1}(\bzeta_1+\bzeta_2),\bzeta_1+\bzeta_2)\le 2(\cC^{-1}\bzeta_1,\bzeta_1)+2(\cC^{-1}\bzeta_2,\bzeta_2)$, together with $(\cC^{-1}\alpha q\bbI,\alpha q\bbI) = \frac{\rd\alpha^2}{2\mu+\rd\lambda}\|q\|^2_{0,\Omega}$ and \eqref{eq:Cinv-bounds}. For the second bound in \eqref{eq:a-bounds} we write $\alpha q\bbI = (\btau+\alpha q\bbI) - \btau$.
\end{proof}

The next lemma gives the properties of the pressure norm. The idea of the proof is from \cite{baerland2020observation,boon2021robust}. We include the short proof because of the extra weights.
\begin{lemma}\label{lem:sum-norm}
For every $q\in\rL^2(\Omega)$ the following holds.
\begin{enumerate}[label=(\roman*)]
\item $(q,\vdiv\bw) \le \|q\|_{\Sigma}\|\bw\|_{\bbV_2}$ for all $\bw\in\bH_{\mathrm{N}}(\vdiv,\Omega)$.
\item There is $\widetilde{\bw}_q\in\bH_{\mathrm{N}}(\vdiv,\Omega)$ such that $(q,\vdiv\widetilde\bw_q) = \|q\|^2_{\Sigma}$ and $\|\widetilde\bw_q\|_{\bbV_2} = \|q\|_{\Sigma}$. In particular, $\|q\|_{\Sigma} = \sup_{\bw}(q,\vdiv\bw)/\|\bw\|_{\bbV_2}$.
\item $\|q\|^2_{\Sigma}\le \|q\|^2_{\bQ_3} \le w_0\|q\|^2_{0,\Omega} + \|q\|^2_{\Sigma} \le 3\|q\|^2_{\bQ_3}$, and $w_0\|q\|^2_{0,\Omega}\le 2\|q\|^2_{\bQ_3}$.
\item $\|q\|^2_{\bQ_3}\le(1+w_0)\|q\|^2_{0,\Omega}$.
\end{enumerate}
\end{lemma}
\begin{proof}
(i) Let $r\in\rH^1_{\mathrm{D}}(\Omega)$. Since $r=0$ on $\Gamma_{\mathrm{D}}$ and $\bw\cdot\bn=0$ on $\Gamma_{\mathrm{N}}$, we have $(r,\vdiv\bw) = -(\nabla r,\bw)$. Then
\[(q,\vdiv\bw) = (q-r,\vdiv\bw) - (\bkappa^{1/2}\nabla r,\bkappa^{-1/2}\bw) \le \Bigl((1+w_0)\|q-r\|^2_{0,\Omega}+\|\bkappa^{1/2}\nabla r\|^2_{0,\Omega}\Bigr)^{1/2}\|\bw\|_{\bbV_2},\]
and we take the infimum over $r$.
(ii) Let $\widetilde r\in\rH^1_{\mathrm{D}}(\Omega)$ be the unique solution of
\begin{equation}\label{eq:rtilde}
(1+w_0)(\widetilde r,s) + (\bkappa\nabla\widetilde r,\nabla s) = (1+w_0)(q,s)\qquad\forall\,s\in\rH^1_{\mathrm{D}}(\Omega).
\end{equation}
This is the Euler--Lagrange equation of the infimum in \eqref{eq:norm-sigma}, so $\|q\|^2_{\Sigma} = (1+w_0)\|q-\widetilde r\|^2_{0,\Omega} + \|\bkappa^{1/2}\nabla\widetilde r\|^2_{0,\Omega}$. Let $\widetilde\bw_q := -\bkappa\nabla\widetilde r$. From \eqref{eq:rtilde} we get $\vdiv\widetilde\bw_q = (1+w_0)(q-\widetilde r)$ and $\widetilde\bw_q\cdot\bn = 0$ on $\Gamma_{\mathrm{N}}$. Testing \eqref{eq:rtilde} with $s=\widetilde r$ gives $(1+w_0)(\widetilde r,q-\widetilde r) = \|\bkappa^{1/2}\nabla\widetilde r\|^2_{0,\Omega}$. Hence
\begin{align*}(q,\vdiv\widetilde\bw_q) &= (1+w_0)\|q-\widetilde r\|^2_{0,\Omega} + (1+w_0)(\widetilde r,q-\widetilde r) = \|q\|^2_{\Sigma},\\
\|\widetilde\bw_q\|^2_{\bbV_2} & = \|\bkappa^{1/2}\nabla\widetilde r\|^2_{0,\Omega} + (1+w_0)\|q-\widetilde r\|^2_{0,\Omega} = \|q\|^2_{\Sigma}.\end{align*}
(iii) The first inequality is clear. For the second one we take $r=\widetilde r$ in \eqref{eq:norm-p} and use $\|\widetilde r\|_{0,\Omega}\le\|q\|_{0,\Omega}$, which follows from \eqref{eq:rtilde} with $s=\widetilde r$. For the last bound, $w_0\|q\|^2_{0,\Omega}\le 2w_0\|q-r\|^2_{0,\Omega}+2w_0\|r\|^2_{0,\Omega}$ for any $r$, which is bounded by twice the functional in \eqref{eq:norm-p}. Then $w_0\|q\|^2_{0,\Omega}+\|q\|^2_{\Sigma}\le 3\|q\|^2_{\bQ_3}$.
(iv) Take $r=0$ in \eqref{eq:norm-p}.
\end{proof}

\subsection{Robust stability of the continuous problem}
\begin{theorem}[robust stability]\label{th:robust-stab}
Let $C_{\cA}:=4$. There is $\beta>0$ depending only on $C_{\rm d}$ and $C_{\rm e}$, such that
\begin{subequations}
\begin{align}
|\cA(\xx,\yy)| &\le C_{\cA}\,\|\xx\|_{\bbX}\|\yy\|_{\bbX}\qquad\forall\,\xx,\yy\in\bbX,\label{eq:cont-A}\\
\sup_{\yy\in\bbX\setminus\{0\}} \frac{\cA(\xx,\yy)}{\|\yy\|_{\bbX}} &\ge \beta\,\|\xx\|_{\bbX}\quad\forall\,\xx\in\bbX,\qquad
\sup_{\xx\in\bbX\setminus\{0\}} \frac{\cA(\xx,\yy)}{\|\xx\|_{\bbX}} \ge \beta\,\|\yy\|_{\bbX}\quad\forall\,\yy\in\bbX.\label{eq:infsup-A}
\end{align}\end{subequations}
In particular, $\beta$ and $C_{\cA}$ do not depend on $\lambda,\mu,\alpha,s_0,\kappa_1,\kappa_2$. The same holds for the symmetric form $\cA_{\rm s}$ of \eqref{eq:As}.
\end{theorem}
\begin{proof}
\emph{Continuity.} Clearly $|a(\vec\bsigma,\vec\btau)|\le\|\vec\bsigma\|_{\bbV}\|\vec\btau\|_{\bbV}$. Next, $(\bv,\bdiv\btau)\le\|\bv\|_{\bQ_1}(2\mu)^{-1/2}\|\bdiv\btau\|_{0,\Omega}$, $(\btau,\eeta)\le (2\mu)^{-1/2}\|\btau\|_{0,\Omega}\|\eeta\|_{\bQ_2}$, and $(q,\vdiv\bw)\le\|q\|_{\bQ_3}\|\bw\|_{\bbV_2}$ by Lemma~\ref{lem:sum-norm}(i),(iii). So $|b(\vec\btau,\vec\bv)|\le\|\vec\btau\|_{\bbV}\|\vec\bv\|_{\bQ}$. By \eqref{eq:d-bound} and Lemma~\ref{lem:sum-norm}(iii), $|d(\btau,q)|\le\sqrt2\|\btau\|_{\bbV_1}\|q\|_{\bQ_3}$ and $|c(\vec\bu,\vec\bv)|\le2\|\vec\bu\|_{\bQ}\|\vec\bv\|_{\bQ}$. Then \eqref{eq:cont-A} follows, since the spectral norm of $\bigl(\begin{smallmatrix}1&1+\sqrt2\\1+\sqrt2&2\end{smallmatrix}\bigr)$ is less than $4$.

\emph{Inf-sup condition in the second argument.} Let $\xx = (\bsigma,\bz,\bu,\bgamma,p)\in\bbX$ be given. We set $\bzeta := \bsigma+\alpha p\bbI$, $A_0 := \cE(\bsigma,p) = (\cC^{-1}\bzeta,\bzeta)+s_0\|p\|^2_{0,\Omega}$ (see \eqref{eq:e-identity}), and $Z_0 := \|\bkappa^{-1/2}\bz\|^2_{0,\Omega}$. We build a test function in five steps.

\emph{Step 1.} For $\yy_1 := (\bsigma,\bz,-\bu,-\bgamma,-p)$ we have $\|\yy_1\|_{\bbX}=\|\xx\|_{\bbX}$ and, since the $b$ terms cancel and the two $d$ terms add up,
\[\cA(\xx,\yy_1) = (\cC^{-1}\bsigma,\bsigma) + Z_0 + 2d(\bsigma,p) + w_0\|p\|^2_{0,\Omega} = A_0 + Z_0.\]

\emph{Step 2.} Let $\btau_0$ be given by Lemma~\ref{lem:known}(ii) for $(\bv,\eeta)=(\bu,\bgamma)$, and set $\yy_2 := (2\mu\btau_0,\cero,\cero,\mathbb{0},0)$. Then $\|\yy_2\|^2_{\bbX} = 2\mu\|\btau_0\|^2_{\bdiv,\Omega}\le C_{\rm e}^2(\|\bu\|^2_{\bQ_1}+\|\bgamma\|^2_{\bQ_2})$ and, since $(\cC^{-1}\bsigma,\btau_0)+d(\btau_0,p) = (\cC^{-1}\bzeta,\btau_0)$,
\[\cA(\xx,\yy_2) = 2\mu(\cC^{-1}\bzeta,\btau_0) + \|\bu\|^2_{\bQ_1} + \|\bgamma\|^2_{\bQ_2}.\]
By \eqref{eq:Cinv-bounds}, $2\mu(\cC^{-1}\bzeta,\btau_0)\le (\cC^{-1}\bzeta,\bzeta)^{1/2}(2\mu)^{1/2}\|\btau_0\|_{0,\Omega} \le C_{\rm e}^2(\cC^{-1}\bzeta,\bzeta) + \frac14(\|\bu\|^2_{\bQ_1}+\|\bgamma\|^2_{\bQ_2})$. Hence $\cA(\xx,\yy_2)\ge\frac34(\|\bu\|^2_{\bQ_1}+\|\bgamma\|^2_{\bQ_2}) - C_{\rm e}^2A_0$.

\emph{Step 3.} For $\yy_3 := (\mathbb{0},\cero,(2\mu)^{-1}\bdiv\bsigma,\mathbb{0},0)$ we have $\cA(\xx,\yy_3) = \|\yy_3\|^2_{\bbX} = (2\mu)^{-1}\|\bdiv\bsigma\|^2_{0,\Omega}$.

\emph{Step 4.} Let $q_4 := (1+w_0)^{-1}\vdiv\bz$ and $\yy_4 := (\mathbb{0},\cero,\cero,\mathbb{0},-q_4)$. By Lemma~\ref{lem:sum-norm}(iv), $\|\yy_4\|^2_{\bbX}\le(1+w_0)^{-1}\|\vdiv\bz\|^2_{0,\Omega}$. Moreover
\[\cA(\xx,\yy_4) = (q_4,\vdiv\bz) + d(\bsigma,q_4) + w_0(p,q_4) = \frac{1}{1+w_0}\|\vdiv\bz\|^2_{0,\Omega} + \cE(\bsigma,p;\mathbb{0},q_4).\]
Since $\cE(\mathbb{0},q_4) = w_0\|q_4\|^2_{0,\Omega}\le(1+w_0)^{-1}\|\vdiv\bz\|^2_{0,\Omega}$, the Cauchy--Schwarz inequality for $\cE$ and Young's inequality give $\cA(\xx,\yy_4)\ge\frac12(1+w_0)^{-1}\|\vdiv\bz\|^2_{0,\Omega} - \frac12A_0$.

\emph{Step 5.} Let $\widetilde\bw_p$ be given by Lemma~\ref{lem:sum-norm}(ii) for $q=p$, and set $\yy_5 := (\mathbb{0},-\widetilde\bw_p,\cero,\mathbb{0},0)$. Then $\|\yy_5\|_{\bbX} = \|p\|_{\Sigma}$ and
\[\cA(\xx,\yy_5) = (p,\vdiv\widetilde\bw_p) - (\bkappa^{-1}\bz,\widetilde\bw_p) \ge \|p\|^2_{\Sigma} - Z_0^{1/2}\|p\|_{\Sigma}\ge \frac12\|p\|^2_{\Sigma} - \frac12 Z_0.\]

Finally, let $\yy := \yy_1 + \delta\yy_2 + \yy_3 + \frac12\yy_4 + \yy_5$ with $\delta := (4C_{\rm e}^2)^{-1}$. Adding the bounds of Steps 1--5 we get
\begin{equation}\label{eq:lower}
\cA(\xx,\yy)\ge \frac14A_0 + \frac12 Z_0 + \frac{3}{16C_{\rm e}^2}\bigl(\|\bu\|^2_{\bQ_1}+\|\bgamma\|^2_{\bQ_2}\bigr) + \frac{1}{2\mu}\|\bdiv\bsigma\|^2_{0,\Omega} + \frac{1}{4(1+w_0)}\|\vdiv\bz\|^2_{0,\Omega} + \frac12\|p\|^2_{\Sigma}.
\end{equation}
It remains to bound $\|\bsigma\|_{\bbV_1}$ and $\|p\|_{\bQ_3}$ by the right-hand side of \eqref{eq:lower}. By \eqref{eq:Cd} and \eqref{eq:Cinv-bounds}, and since $\bzeta^{\tt d} = \bsigma^{\tt d}$,
\[\frac{1}{2\mu}\|\bsigma\|^2_{0,\Omega}\le C_{\rm d}\Bigl(\frac{1}{2\mu}\|\bsigma^{\tt d}\|^2_{0,\Omega} + \frac{1}{2\mu}\|\bdiv\bsigma\|^2_{0,\Omega}\Bigr) \le C_{\rm d}\Bigl(A_0+\frac{1}{2\mu}\|\bdiv\bsigma\|^2_{0,\Omega}\Bigr).\]
By Lemma~\ref{lem:sum-norm}(iii) and \eqref{eq:a-bounds}, $\|p\|^2_{\bQ_3}\le w_0\|p\|^2_{0,\Omega}+\|p\|^2_{\Sigma}\le 2A_0 + \frac{2}{2\mu}\|\bsigma\|^2_{0,\Omega} + \|p\|^2_{\Sigma}$. Therefore $\|\xx\|^2_{\bbX}\le C_1\,\cA(\xx,\yy)$ with $C_1$ depending only on $C_{\rm d}$ and $C_{\rm e}$. Finally, by the bounds on $\|\yy_i\|_{\bbX}$ in each step, $\|\yy\|_{\bbX}\le (4+(4C_{\rm e})^{-1})\|\xx\|_{\bbX} =: C_2\|\xx\|_{\bbX}$. So the first inequality in \eqref{eq:infsup-A} holds with $\beta := (C_1C_2)^{-1}$.

\emph{Inf-sup condition in the first argument.} Since $\cA_{\rm s}$ is symmetric and $\cS$ is an isometry with $\cS^2 = I$, we have $\cA(\xx,\yy) = \cA_{\rm s}(\xx,\cS\yy) = \cA_{\rm s}(\cS\yy,\xx) = \cA(\cS\yy,\cS\xx)$. Hence $\sup_{\xx}\cA(\xx,\yy)/\|\xx\|_{\bbX} = \sup_{\xx}\cA(\cS\yy,\xx)/\|\xx\|_{\bbX}\ge\beta\|\cS\yy\|_{\bbX} = \beta\|\yy\|_{\bbX}$. The statement for $\cA_{\rm s}$ follows in the same way.
\end{proof}

\begin{corollary}[well-posedness]\label{cor:wellp}
Problem \eqref{eq:weak-global} (equivalently \eqref{eq:weak2}) has a unique solution $\xx\in\bbX$, and
\[\|\xx\|_{\bbX}\le\beta^{-1}\|\ell\|_{\bbX'} \le \beta^{-1}\Bigl( (2\mu)^{-1/2}\|\ff\|_{0,\Omega} + (2\mu)^{1/2}\|\bu_{\mathrm{D}}\|_{1/2,\Gamma_{\mathrm{D}}} + \|g\|_{\bQ_3'} + \|p_{\mathrm{D}}\|_{\ast}\Bigr),\]
where $\|g\|_{\bQ_3'}$ is the dual norm of $q\mapsto(g,q)$ with respect to $\|\bullet\|_{\bQ_3}$, and $\|p_{\mathrm{D}}\|_{\ast}:=\inf\{ ((1+w_0)\|P\|^2_{0,\Omega}+\|\bkappa^{1/2}\nabla P\|^2_{0,\Omega})^{1/2}: P\in\rH^1(\Omega),\ P|_{\Gamma_{\mathrm{D}}}=p_{\mathrm{D}}\}$.
\end{corollary}
\begin{proof}
By \eqref{eq:cont-A} and \eqref{eq:infsup-A}, the Banach--Ne\v{c}as--Babu\v{s}ka theorem \cite[Theorem 25.9]{guermond2021feII} gives existence, uniqueness, and the first bound. For the data, we use $\langle p_{\mathrm{D}},\bw\cdot\bn\rangle_{\Gamma_{\mathrm{D}}} = (\nabla P,\bw)+(P,\vdiv\bw)$ for any lifting $P$ of $p_{\mathrm{D}}$, and $\langle\bu_{\mathrm{D}},\btau\bn\rangle_{\Gamma_{\mathrm{D}}}\le\|\bu_{\mathrm{D}}\|_{1/2,\Gamma_{\mathrm{D}}}\|\btau\|_{\bdiv,\Omega}$.
\end{proof}

Note that for $\alpha=0$ we have $d=0$, and \eqref{eq:weak2} has   the structure of \cite[Theorem 2.1]{boon2021robust}, with $\|\bullet\|_{\bQ_b}$ and $|\bullet|_c$ as in Remark~\ref{rem:norms}(d). Its assumptions hold with robust constants: $a$ and $c$ are positive semi-definite; on the kernel of $b$ (where $\bdiv\btau=\cero$, $\btau$ is symmetric and $\vdiv\bw=0$) we have $a(\vec\btau,\vec\btau)\ge C_{\rm d}^{-1}\|\btau\|^2_{\bbV_1}+\|\bw\|^2_{\bbV_2}$ by \eqref{eq:Cd} and \eqref{eq:Cinv-bounds}; and $b$ satisfies an inf-sup condition in $\|\bullet\|_{\bQ_b}$ by Lemma~\ref{lem:known}(ii) and Lemma~\ref{lem:sum-norm}(ii) (Steps 2 and 5 above). For $\alpha>0$, the term $d$ is of the same size as $a$ and $c$ by \eqref{eq:d-bound}, so the abstract theory cannot be applied directly. In \cite{abgr26} (with the same ordering of the unknowns, but standard norms) the coupling term is treated as a perturbation, which requires $\lambda$ to be large. Here, the identity \eqref{eq:e-identity} handles the coupling exactly: in Step 1 the two $d$ terms combine with $(\cC^{-1}\bsigma,\bsigma)$ and $c$ into $\cE(\bsigma,p)$, and in Steps 2 and 4 they combine into $\cE(\bsigma,p;\bullet,\bullet)$. As a consequence, Theorem~\ref{th:robust-stab} holds for all $\lambda\ge0$. We also note that a direct application of \cite[Theorem 4.3.1]{boffi13} in the standard norms gives constants that depend on $\mu$, $\lambda$, and $\kappa_2$, so it is not robust.

\begin{remark}[clamped boundary]\label{rem:clamped}
If $|\Gamma_{\mathrm{N}}|=0$, then \eqref{eq:Cd} fails for $\btau=\bbI$, and the norm $\|\bullet\|_{\bbV_1}$ has to be replaced by
$\frac{1}{2\mu}\|P_0\btau\|^2_{0,\Omega} + \frac{1}{2\mu+\rd\lambda}\|(I-P_0)\btau\|^2_{0,\Omega} + \frac{1}{2\mu}\|\bdiv\btau\|^2_{0,\Omega}$, where $P_0$ removes the mean value of the trace \cite[Section 3.1]{baerland2017weakly}. The rest of the analysis is similar, but we do not consider that here.
\end{remark}

\section{Galerkin discretisation and a priori error bounds}\label{sec:fem}
\subsection{Finite element spaces}
Let $\{\cT_h\}_{h>0}$ be a shape-regular family of triangulations of $\Omega$ into triangles ($\rd=2$) or tetrahedra ($\rd=3$), which are compatible with the splitting of $\partial\Omega$. For $K\in\cT_h$ we write $h_K$ for its diameter (below, $K$ always runs over $\cT_h$), and $h:=\max_K h_K$. For an integer $k\ge0$, $\rP_k(K)$ is the space of polynomials of degree at most $k$ on $K$, and $\bP_k(K)$, $\bbP_k(K)$ are its vector and tensor versions. We use the Arnold--Falk--Winther (AFW) family \cite{arnold-2007} for the elasticity unknowns and the Brezzi--Douglas--Marini (BDM) family for the fluid unknowns:
\begin{align*}
\bbH^{\bsigma}_{h}&:=\{{\btau}_h \in \bbH_{\mathrm{N}}(\bdiv,\Omega):{\btau}_{h}|_{K}\in \bbP_{k+1}(K)\ \forall\,K\},\quad
\bH^{\bz}_{h}:=\{\bw_h\in \bH_{\mathrm{N}}(\vdiv,\Omega):\bw_h|_{K}\in \bP_{k+1}(K)\ \forall\,K\},\\
\bH^{\bu}_{h}&:= \{\bv_h \in \bL^2(\Omega):\bv_h|_{K}\in \bP_{k}(K)\ \forall\,K\},\quad
\bbH^{\bgamma}_{h}:=\{\eeta_h\in \bbL^2_{\mathrm{skew}}(\Omega):\eeta_h|_{K}\in \mathbb{P}_{k}(K)\ \forall\,K\},\\
\rH^{p}_{h}&:= \{q_h \in \rL^2(\Omega):q_h|_{K}\in \mathrm{P}_{k}(K)\ \forall\,K\}.
\end{align*}
So the stress uses row-wise $\mathbf{BDM}_{k+1}$ elements, and the flux--pressure pair is $\mathbf{BDM}_{k+1}$--$\rP_k$ (the pair $\mathbf{RT}_k$--$\rP_k$ can be used in the same way). We set
\[\bbV_h:=\bbH^{\bsigma}_{h}\times\bH^{\bz}_{h},\qquad \bQ_h:=\bH^{\bu}_{h}\times\bbH^{\bgamma}_{h}\times\rH^{p}_{h},\qquad \bbX_h := \bbV_h\times\bQ_h.\]
We denote by $\Pi^{p}_h$, $\Pi^{\bu}_h$, $\Pi^{\bgamma}_h$ the $\rL^2$-orthogonal projections onto $\rH^p_h$, $\bH^{\bu}_h$, $\bbH^{\bgamma}_h$, and use the  well-known properties:
\begin{enumerate}[label=(D\arabic*)]
\item\label{D1} $\bdiv\bbH^{\bsigma}_h = \bH^{\bu}_h$ and $\vdiv\bH^{\bz}_h = \rH^p_h$ \cite[Section 2.5]{boffi13}, \cite{arnold-2007}.
\item\label{D2} (discrete elasticity stability \cite{arnold-2007}, \cite[Theorem 11.4]{arnold2006finite}; for mixed boundary conditions see \cite{smoothed-christiansen-winther,licht2019smoothed}) There is $\bar C_{\rm e}>0$, independent of $h$, such that for all $(\bv_h,\eeta_h)\in\bH^{\bu}_h\times\bbH^{\bgamma}_h$ there is $\btau_h\in\bbH^{\bsigma}_h$ with $\bdiv\btau_h=\bv_h$, $(\btau_h,\bxi_h)=(\eeta_h,\bxi_h)$ for all $\bxi_h\in\bbH^{\bgamma}_h$, and $\|\btau_h\|_{\bdiv,\Omega}\le\bar C_{\rm e}(\|\bv_h\|^2_{0,\Omega}+\|\eeta_h\|^2_{0,\Omega})^{1/2}$.
\end{enumerate}

\subsection{A discrete pressure norm}
The norm \eqref{eq:norm-p} contains an infimum over $\rH^1_{\mathrm{D}}(\Omega)$, so it cannot be computed. Following \cite[Section 5.2]{boon2021robust} we use a discrete gradient. Let $\cG_h:\rH^p_h\to\bH^{\bz}_h$ be defined by
\begin{equation}\label{eq:discrete-grad}
(\bkappa^{-1}\cG_h r_h,\bw_h) = (r_h,\vdiv\bw_h)\qquad\forall\,\bw_h\in\bH^{\bz}_h.
\end{equation}
So $\cG_h r_h$ is the mixed finite element approximation of $-\bkappa\nabla r$. We define, for $q_h\in\rH^p_h$,
\begin{align*}
\|q_h\|^2_{\bQ_3,h} &:= \inf_{r_h\in\rH^p_h}\Bigl( (1+w_0)\|q_h-r_h\|^2_{0,\Omega} + w_0\|r_h\|^2_{0,\Omega} + \|\bkappa^{-1/2}\cG_h r_h\|^2_{0,\Omega}\Bigr),\\
\|q_h\|^2_{\Sigma,h} &:= \inf_{r_h\in\rH^p_h}\Bigl( (1+w_0)\|q_h-r_h\|^2_{0,\Omega} + \|\bkappa^{-1/2}\cG_h r_h\|^2_{0,\Omega}\Bigr),
\end{align*}
and $\|\bullet\|_{\bbX_h}$ is defined as $\|\bullet\|_{\bbX}$, with $\|\bullet\|_{\bQ_3}$ replaced by $\|\bullet\|_{\bQ_3,h}$.

\begin{lemma}\label{lem:discrete-sum-norm}
For every $q_h\in\rH^p_h$ the statements (i)--(iv) of Lemma~\ref{lem:sum-norm} hold with $\bH_{\mathrm{N}}(\vdiv,\Omega)$, $\|\bullet\|_{\Sigma}$ and $\|\bullet\|_{\bQ_3}$ replaced by $\bH^{\bz}_h$, $\|\bullet\|_{\Sigma,h}$ and $\|\bullet\|_{\bQ_3,h}$. In (ii), $\widetilde\bw_{q_h} = \cG_h\widetilde r_h$, where $\widetilde r_h\in\rH^p_h$ solves $(1+w_0)(\widetilde r_h,s_h)+(\bkappa^{-1}\cG_h\widetilde r_h,\cG_h s_h) = (1+w_0)(q_h,s_h)$ for all $s_h\in\rH^p_h$. Moreover,
\begin{equation}\label{eq:norm-equiv}
\|q_h\|_{\Sigma,h}\le \|q_h\|_{\Sigma},
\qquad
\|q_h\|^2_{\bQ_3,h}\le 3\|q_h\|^2_{\bQ_3}.
\end{equation}
\end{lemma}

\begin{proof}
{%
Steps (i)--(iv) follow Lemma~\ref{lem:sum-norm}, using $(\bkappa^{-1}\cG_h r_h,\bw_h)=(r_h,\vdiv\bw_h)$ and
$\vdiv\cG_h\widetilde r_h=(1+w_0)(q_h-\widetilde r_h)$ by \ref{D1}. The dual supremum defining $\|q_h\|_{\Sigma,h}$ is over the discrete flux subspace of the continuous space used for $\|q_h\|_{\Sigma}$. This gives the first inequality in \eqref{eq:norm-equiv}. Property (iii) for both norms gives the second inequality.}
\end{proof}

{The reverse inequalities in \eqref{eq:norm-equiv} do not hold with robust constants. For example, take $w_0=0$, a scalar $\kappa\ll h^2$ and a piecewise constant $q_h$ with jumps, the optimal $r$ in \eqref{eq:norm-sigma} smooths each jump over a layer of width $\kappa^{1/2}$, which gives $\|q_h\|_{\Sigma}^2\simeq\kappa^{1/2}\sum_E|E|\,|\jump{q_h}|^2$. On the other hand, $\|q_h\|^2_{\Sigma,h}\lesssim\kappa h^{-1}\sum_E|E|\,|\jump{q_h}|^2$ (take $r_h=q_h$). Therefore, the ratio $\|q_h\|_{\Sigma}/\|q_h\|_{\Sigma,h}$ can grow like $(h/\kappa^{1/2})^{1/2}$. For this reason, we state the a priori error bounds below in an extended discrete norm. In this norm, the discrete part of the pressure error is measured in $\|\bullet\|_{\bQ_3,h}$.}

\begin{remark}[a sparse discrete pressure norm]\label{rem:dg-norm}
The operator $\cG_h$ involves the inverse of the flux mass matrix. In practice one can replace $\|\bkappa^{-1/2}\cG_h r_h\|^2_{0,\Omega}$ by an interior penalty form $\kappa\, j_h(r_h,r_h)$, with $j_h(r,s) := \sum_{K}(\nabla r,\nabla s)_K + \sum_{E} h_E^{-1}(\jump{r},\jump{s})_E$, where the second sum runs over interior facets and facets on $\Gamma_{\mathrm{D}}$. For a scalar constant permeability, the two forms are equivalent on $\rH^p_h$ with constants that depend only on shape regularity and $k$ \cite{rusten1996interior}. This is the choice made in our implementation (see also \cite[Section 2]{boon2021robust}). {For a piecewise constant tensor $\bkappa$, with the mesh aligned with its discontinuities, one can include $\bkappa$ in the penalty form, $j_h^{\bkappa}(r,s) := \sum_{K}(\bkappa\nabla r,\nabla s)_K + \sum_{E}\kappa_E h_E^{-1}(\jump{r},\jump{s})_E$, where $\kappa_E$ is the average of the two traces of $\bn_E^{\tt t}\bkappa\bn_E$ on an interior facet $E$, and its one-sided value on $\Gamma_{\mathrm{D}}$. We expect $j_h^{\bkappa}(r_h,r_h)$ and $\|\bkappa^{-1/2}\cG_hr_h\|^2_{0,\Omega}$ to be equivalent with constants that depend on shape regularity, $k$, the local anisotropy of $\bkappa$ and its contrast between neighbouring elements, but not on the size of $\bkappa$. However, the experiments below use a scalar constant permeability.}
\end{remark}

\subsection{Robust discrete stability}
The Galerkin method reads: find $\xx_h\in\bbX_h$ such that
\begin{equation}\label{eq:galerkin}
\cA(\xx_h,\yy_h) = \ell(\yy_h)\qquad\forall\,\yy_h\in\bbX_h.
\end{equation}
\begin{theorem}[robust discrete stability]\label{th:robust-stab-h}
There is $\beta_{\flat}>0$, which depends only on $C_{\rm d}$ and $\bar C_{\rm e}$ (and not on $h$ or on the physical parameters), such that
\[ |\cA(\xx_h,\yy_h)|\le C_{\cA}\|\xx_h\|_{\bbX_h}\|\yy_h\|_{\bbX_h} \qan \sup_{\yy_h\in\bbX_h\setminus\{0\}}\frac{\cA(\xx_h,\yy_h)}{\|\yy_h\|_{\bbX_h}}\ge\beta_{\flat}\|\xx_h\|_{\bbX_h}\qquad\forall\,\xx_h,\yy_h\in\bbX_h,\]
and the same inf-sup condition holds with the roles of the two arguments exchanged.
Consequently, \eqref{eq:galerkin} has a unique solution, and $\|\xx_h\|_{\bbX_h}\le\beta_{\flat}^{-1}\sup_{\yy_h}\ell(\yy_h)/\|\yy_h\|_{\bbX_h}$.
\end{theorem}
\begin{proof}
We repeat the proof of Theorem~\ref{th:robust-stab} with discrete objects. Lemma~\ref{lem:a-props} and \eqref{eq:Cd} hold for discrete functions. In Step 2 we use \ref{D2} instead of Lemma~\ref{lem:known}(ii); then $\bdiv(2\mu\btau_h) = 2\mu\bu_h$ and $(2\mu\btau_h,\bgamma_h) = 2\mu\|\bgamma_h\|^2_{0,\Omega}$, so the computation is the same. In Steps 3 and 4 the test functions are discrete by \ref{D1}. In Step 5 we use $\widetilde\bw_{p_h}=\cG_h\widetilde r_h$ from Lemma~\ref{lem:discrete-sum-norm}. Continuity follows as before, using Lemma~\ref{lem:discrete-sum-norm}(i),(iii). The inf-sup condition in the first argument follows with the map $\cS$, which maps $\bbX_h$ onto itself.
\end{proof}

In the proof we do not use the discrete kernels of the operators induced by $b$, and we do not need a coercivity estimate for $(\cC^{-1}\btau_h,\btau_h)$ on discrete divergence-free tensors (as in the standard analysis, based on \cite[Section 7]{arnold-2007}). This is replaced by \eqref{eq:Cd}, which holds for all $\btau\in\bbH_{\mathrm{N}}(\bdiv,\Omega)$.

\subsection{A priori error bounds in an extended discrete norm}

{%
Let $m:=1+w_0$ and $c_\alpha:=\alpha/(2\mu+\rd\lambda)$, so that $d({\btau},q) = c_\alpha(\tr{\btau},q)$ and $2\mu \rd\,c_\alpha^2\le w_0\le m$. For $K\in\cT_h$, let $\kappa_{1,K}>0$ be such that $\bkappa\bxi\cdot\bxi\ge\kappa_{1,K}|\bxi|^2$ for a.e.\ $\bx\in K$ and all $\bxi\in\bbR^\rd$. For $j\ge0$, $\Pi_j$ is the ${\rL^2}$-orthogonal projection onto discontinuous piecewise polynomials of degree $j$ (componentwise for vectors and tensors), so that $\Pi_k={\Pi^p_h}$ on scalar functions, and $|\bullet|_{s,K}$ is the seminorm of ${\rH}^s(K)$. We denote by ${\Pi^{\bsigma}_h}$ and ${\Pi^{\bz}_h}$ the canonical (row-wise) BDM interpolation operators onto $\bbH^{{\bsigma}}_h$ and ${\bH^{\bz}_h}$, which satisfy $\bdiv{\Pi^{\bsigma}_h}{\btau} = {\Pi^{\bu}_h}\bdiv{\btau}$ and $\vdiv{\Pi^{\bz}_h}{\bw} = {\Pi^p_h}\vdiv{\bw}$ \cite[Section 2.5]{boffi13}. Since ${\bsigma}{\bn}=\cero$ and ${\bz}\cdot{\bn}=0$ on $\Gamma_{\mathrm{N}}$, we can define
\[{\Pi_h\xx} := ({\Pi^{\bsigma}_h}{\bsigma},{\Pi^{\bz}_h}{\bz},{\Pi^{\bu}_h}{\bu},{\Pi^{\bgamma}_h}{\bgamma},{\Pi^p_h}p)\in\bbX_h.\]
Non-homogeneous normal data on $\Gamma_{\mathrm{N}}$ are imposed in the discrete spaces through the same interpolation moments, and the argument below does not change. On $\bbX_h$, the extended norm below coincides with $\|\bullet\|_{\bbX_h}$.}

\begin{theorem}[Galerkin error in the extended discrete norm]
\label{th:rates}
{%
Let ${\xx}_h=({\bsigma}_h,{\bz}_h,{\bu}_h,{\bgamma}_h,p_h)\in\bbX_h$ be the solution of \eqref{eq:galerkin}, and assume that{, for some $s\in(1/2,k+1]$,} ${\bsigma},\bdiv{\bsigma},{\bz},{\bu},{\bgamma},p$ belong to ${\rH^{s}}(K)$ (componentwise) for all $K\in\cT_h$. Define
\begin{align*}
(E_h^G)^2 :={}& \|{\bsigma}-{\bsigma}_h\|_{\bbV_1}^2 + \|{\bz}-{\bz}_h\|_{\bbV_2}^2 + \|{\bu}-{\bu}_h\|_{\bQ_1}^2 + \|{\bgamma}-{\bgamma}_h\|_{\bQ_2}^2\\ &+ \|{\Pi^p_h} p-p_h\|_{{\bQ_3,h}}^2 + m\|p-{\Pi^p_h} p\|_{0,\Omega}^2,\\
S_K^2 :={}& \frac{1}{2\mu}\bigl(|{\bsigma}|_{{s},K}^2+|\bdiv{\bsigma}|_{{s},K}^2\bigr) + \frac{1}{\kappa_{1,K}}|{\bz}|_{{s},K}^2 + 2\mu\bigl(|{\bu}|_{{s},K}^2+|{\bgamma}|_{{s},K}^2\bigr) + m|p|_{{s},K}^2,\\
{\osc}_{\vdiv}(g) :={}& m^{-1/2}\|(I-\Pi_k)g\|_{0,\Omega}.
\end{align*}
Then
\[E_h^G\le C\bigl(1+\beta_{\flat}^{-1}\bigr)\Bigl(\sum_K h_K^{{2s}}S_K^2 + {\osc}_{\vdiv}^2(g)\Bigr)^{1/2},\]
where $C$ depends only on shape regularity, $k${, $s$} and $\rd$; in particular, it does not depend on $h$ or on the physical parameters. {No regularity of $\vdiv{\bz}$ is needed}, and the oscillation vanishes if $g|_K\in{\rP_k}(K)$ for all $K\in\cT_h$. For general data, the bound is of order $h^{{s}}$, uniformly along a parameter family, if $\sum_Kh_K^{{2s}}S_K^2\lesssim h^{{2s}}$ and ${\osc}_{\vdiv}(g)\lesssim h^{{s}}$ uniformly in the family. {For $s=k+1$ this is the optimal order. For $s<k+1$, for example near re-entrant corners, the rate is lower, as expected for uniform refinement.}}
\end{theorem}

\begin{proof}
{%
Let ${\mathsf{i}} := {\xx}-{\Pi_h\xx} = ({\mathsf{i}_{\bsigma}},{\mathsf{i}_{\bz}},{\mathsf{i}_{\bu}},{\mathsf{i}_{\bgamma}},{\mathsf{i}_p})$ and ${\mathsf{d}_h}:={\Pi_h\xx}-{\xx}_h\in\bbX_h$. By Galerkin orthogonality, $\cA({\mathsf{d}_h},{\yy}_h) = -\cA({\mathsf{i}},{\yy}_h)$ for all ${\yy}_h\in\bbX_h$, and Theorem~\ref{th:robust-stab-h} gives
\[\beta_{\flat}\|{\mathsf{d}_h}\|_{\bbX_h}\le\sup_{{\yy}_h\in\bbX_h\setminus\{0\}}\frac{|\cA({\mathsf{i}},{\yy}_h)|}{\|{\yy}_h\|_{\bbX_h}}.\]
Let ${\yy}_h=({\btau}_h,{\bw}_h,{\bv}_h,{\eeta}_h,q_h)\in\bbX_h$. By \ref{D1}, {$\bdiv{\btau}_h\in{\bH^{\bu}_h}$ and} $\vdiv{\bw}_h,q_h\in{\rH}^p_h$. Together with the commuting properties, {$\bdiv{\mathsf{i}_{\bsigma}} = (I-{\Pi^{\bu}_h})\bdiv{\bsigma}$ and} $\vdiv{\mathsf{i}_{\bz}} = (I-{\Pi^p_h})\vdiv{\bz}$, this gives
\[{({\mathsf{i}_{\bu}},\bdiv{\btau}_h) = ({\bv}_h,\bdiv{\mathsf{i}_{\bsigma}}) = 0,\qquad} ({\mathsf{i}_p},\vdiv{\bw}_h) = (q_h,\vdiv{\mathsf{i}_{\bz}}) = 0,\qquad w_0({\mathsf{i}_p},q_h)=0,\]
where the last identity uses that $w_0$ is constant. Let
\[D_h^2 := \|{\mathsf{i}_{\bsigma}}\|^2_{\bbV_1}+\|{\mathsf{i}_{\bz}}\|^2_{\bbV_2}+\|{\mathsf{i}_{\bu}}\|^2_{\bQ_1}+\|{\mathsf{i}_{\bgamma}}\|^2_{\bQ_2}+m\|{\mathsf{i}_p}\|^2_{0,\Omega}.\]
By the Cauchy--Schwarz inequality in the weighted norms, each of the remaining terms $(\cC^{-1}{\mathsf{i}_{\bsigma}},{\btau}_h)$, $(\bkappa^{-1}{\mathsf{i}_{\bz}},{\bw}_h)$, $({\btau}_h,{\mathsf{i}_{\bgamma}})$ and $({\mathsf{i}_{\bsigma}},{\eeta}_h)$ is bounded by $D_h\|{\yy}_h\|_{\bbX_h}$. For the coupling terms, we use $2\mu \rd\,c_\alpha^2\le w_0\le m$ and $w_0\|q_h\|^2_{0,\Omega}\le2\|q_h\|^2_{{\bQ_3,h}}$ (Lemma~\ref{lem:discrete-sum-norm}(iii)):
\[|d({\mathsf{i}_{\bsigma}},q_h)|\le\sqrt2\,\|{\mathsf{i}_{\bsigma}}\|_{\bbV_1}\|q_h\|_{{\bQ_3,h}},\qquad |d({\btau}_h,{\mathsf{i}_p})|\le\|{\btau}_h\|_{\bbV_1}\,m^{1/2}\|{\mathsf{i}_p}\|_{0,\Omega}.\]
Hence $\|{\mathsf{d}_h}\|_{\bbX_h}\lesssim\beta_{\flat}^{-1}D_h$. The pressure component of ${\mathsf{d}_h}$ is ${\Pi^p_h}p-p_h$, so the triangle inequality in each component gives $E^G_h\le D_h+\|{\mathsf{d}_h}\|_{\bbX_h}$.

It remains to bound $D_h$. {Since $s>1/2$, the canonical BDM interpolants are well defined, and $\|\bw-\Pi^{\bz}_h\bw\|_{0,K}\lesssim h_K^s|\bw|_{s,K}$, and the same for $\Pi^{\bsigma}_h$ \cite{boffi13,guermond2021feI}.} The local estimates for the canonical BDM interpolants and for the ${\rL^2}$ projections, and the commuting property $\bdiv{\mathsf{i}_{\bsigma}} = (I-\Pi_k)\bdiv{\bsigma}$, bound all terms of $D_h^2$ by $\sum_Kh_K^{{2s}}S_K^2$, except $m^{-1}\|\vdiv{\mathsf{i}_{\bz}}\|^2_{0,\Omega}$. For this term we do not use the regularity of $\vdiv{\bz}$, but the mass balance \eqref{eq:poroelast-5}, which reads $\vdiv{\bz} = g-w_0p-c_\alpha\tr{\bsigma}$. Since $(I-\Pi_k)$ commutes with the trace, $\|\tr{\btau}\|_{0,\Omega}\le\sqrt \rd\|{\btau}\|_{0,\Omega}$, and $2\mu \rd\,c_\alpha^2\le w_0\le m$, we get
\begin{equation}\label{eq:mass-balance-div-approx}
m^{-1/2}\|\vdiv{\mathsf{i}_{\bz}}\|_{0,\Omega}\le{\osc}_{\vdiv}(g) + m^{1/2}\|(I-\Pi_k)p\|_{0,\Omega} + (2\mu)^{-1/2}\|(I-\Pi_k){\bsigma}\|_{0,\Omega}.
\end{equation}
Therefore $D_h^2\lesssim\sum_Kh_K^{{2s}}S_K^2+{\osc}_{\vdiv}^2(g)$, which proves the estimate.}
\end{proof}


\section{Residual minimisation and preconditioning}\label{sec:minres}
\subsection{Abstract setting}
We recall the abstract Hilbert-space MinRes framework in the form we need. Let $\bbX_h\subseteq\bbY_h\subset\bbX$ be finite-dimensional spaces (trial and test), and let $(\bullet,\bullet)_{\bbY_h}$ be an inner product on $\bbY_h$ with norm $\|\bullet\|_{\bbY_h}$, which we also use on $\bbX_h$. Assume that
\begin{equation}\label{eq:assump-minres}
\begin{aligned}
|\cA(\xx_h,\yy_h)|
&\le C_{\cA}\|\xx_h\|_{\bbY_h}\|\yy_h\|_{\bbY_h}
&&\forall\,\xx_h,\yy_h\in\bbY_h,\\
\sup_{\yy_h\in\bbY_h\setminus\{0\}}
\frac{\cA(\xx_h,\yy_h)}{\|\yy_h\|_{\bbY_h}}
&\ge\beta_+\|\xx_h\|_{\bbY_h}
&&\forall\,\xx_h\in\bbY_h.
\end{aligned}
\end{equation}
The MinRes approximation is
\begin{equation}\label{eq:minres-min}
\xx_h := \argmin_{\bxi_h\in\bbX_h}\ \bigl\|\ell-\cA(\bxi_h,\bullet)\bigr\|_{\bbY_h'},\qquad \|r\|_{\bbY_h'} := \sup_{\yy_h\in\bbY_h\setminus\{0\}}\frac{r(\yy_h)}{\|\yy_h\|_{\bbY_h}}.
\end{equation}
Let $\ee_h\in\bbY_h$ be the Riesz representative of the discrete residual, $(\ee_h,\yy_h)_{\bbY_h} = \ell(\yy_h)-\cA(\xx_h,\yy_h)$ for all $\yy_h\in\bbY_h$. Then $\|\ee_h\|_{\bbY_h} = \|\ell-\cA(\xx_h,\bullet)\|_{\bbY_h'}$, and \eqref{eq:minres-min} is equivalent to: find $(\ee_h,\xx_h)\in\bbY_h\times\bbX_h$ such that
\begin{subequations}\label{eq:minres}
\begin{alignat}{2}
(\ee_h,\yy_h)_{\bbY_h} + \cA(\xx_h,\yy_h) &= \ell(\yy_h) &\qquad&\forall\,\yy_h\in\bbY_h,\label{eq:minres-1}\\
\cA(\bxi_h,\ee_h) &= 0 &&\forall\,\bxi_h\in\bbX_h,\label{eq:minres-2}
\end{alignat}
\end{subequations}
This is the Hilbert-space saddle-point reformulation obtained by
introducing the Riesz representative of the residual; see
\cite[Section~2.2, equation~(2.16)]{cohen12}. The first argument of
$\cA$ is the trial function. Since $\cA$ is not symmetric, the order
of the arguments in \eqref{eq:minres-2} matters; note that the matrix
of \eqref{eq:minres} is nevertheless symmetric. The following results
are standard; we state and prove them with explicit constants.

\begin{lemma}\label{lem:minres-abstract}
Assume \eqref{eq:assump-minres}, and let $\xx\in\bbX$ solve \eqref{eq:weak-global}.
\begin{enumerate}[label=(\roman*)]
\item Problem \eqref{eq:minres} has a unique solution, and
\[
\|\ee_h\|_{\bbY_h}+\|\xx_h\|_{\bbY_h}
\le \left(1+\frac{2}{\beta_+}\right)\|\ell\|_{\bbY_h'}.
\]
\item (quasi-optimality) Let $\|\bullet\|_{\ast}$ be any norm on $\bbX$ such that $|\cA(\bxi,\yy_h)|\le C_{\ast}\|\bxi\|_{\ast}\|\yy_h\|_{\bbY_h}$ for $\bxi\in\bbX$, $\yy_h\in\bbY_h$, and such that $\|\bxi_h\|_{\ast}\le c_{\ast}\|\bxi_h\|_{\bbY_h}$ on $\bbX_h$. Then
\[\|\xx-\xx_h\|_{\ast}\le\Bigl(1+\frac{c_{\ast} C_{\ast}}{\beta_+}\Bigr)\inf_{\bxi_h\in\bbX_h}\|\xx-\bxi_h\|_{\ast}.\]
\item (efficiency of $\ee_h$) $\|\ee_h\|_{\bbY_h}\le C_{\ast}\|\xx-\xx_h\|_{\ast}$.
\item {(conditional reliability) Let $\Pi_+:\bbX\to\bbY_h$ be the test-side projection defined by
$$
 \cA(\bxi_h,\yy-\Pi_+\yy)=0 \qquad\forall\,\bxi_h\in\bbY_h.
$$
Let $\xx_h^+\in\bbY_h$ be the primal Galerkin solution, defined by
$$
 \cA(\xx-\xx_h^+,\yy_h)=0 \qquad\forall\,\yy_h\in\bbY_h.
$$
Assume that $\beta\|\bxi\|_\ast\le \sup_{\yy\in\bbX\setminus\{0\}}\cA(\bxi,\yy)/\|\yy\|_{\bbX}$ for all $\bxi\in\bbX$ and that $\|\Pi_+\yy\|_{\bbY_h}\le C_F\|\yy\|_{\bbX}$. Then
$$
 \beta\|\xx-\xx_h\|_\ast \le C_F\|\ee_h\|_{\bbY_h} + C_{\cA}\|\xx-\xx_h^+\|_{\bbX}.
$$}
\end{enumerate}
\end{lemma}
\begin{proof}
(i) The Gram form is coercive on $\bbY_h$, and
\eqref{eq:assump-minres} gives the inf-sup condition for $\cA$ on
$\bbX_h\times\bbY_h$, because $\bbX_h\subseteq\bbY_h$. Hence, the
Babu\v{s}ka--Brezzi theory gives existence and uniqueness
\cite[Theorem~4.2.3]{boffi13}. Testing \eqref{eq:minres-1} with
$\yy_h=\ee_h$ and using \eqref{eq:minres-2} with
$\bxi_h=\xx_h$ gives
\[
\|\ee_h\|_{\bbY_h}\le\|\ell\|_{\bbY_h'}.
\]
Moreover, the discrete inf-sup condition and \eqref{eq:minres-1} yield
\[
\beta_+\|\xx_h\|_{\bbY_h}
\le \|\ell\|_{\bbY_h'}+\|\ee_h\|_{\bbY_h}
\le 2\|\ell\|_{\bbY_h'}.
\]
(ii) Let $P:\bbX\to\bbX_h$ map $\xx$ to the MinRes solution, which is linear and $P\bxi_h=\bxi_h$ on $\bbX_h$. By \eqref{eq:minres}, $\cA(\xx_h,\yy_h)=\cA(\xx,\yy_h)-(\ee_h,\yy_h)_{\bbY_h}$, and $\xx_h$ is the minimiser of $|\xx-\bxi_h|_E$ over $\bbX_h$, where $|\bxi|_E:=\|\cA(\bxi,\bullet)\|_{\bbY_h'}$ is a Hilbert seminorm on $\bbX$. So $\xx_h$ is the $|\bullet|_E$-orthogonal projection of $\xx$, and $|\xx_h|_E\le|\xx|_E$. Then
$\beta_+\|\xx_h\|_{\bbY_h}\le|\xx_h|_E\le|\xx|_E\le C_{\ast}\|\xx\|_{\ast}$, so $\|P\|\le c_{\ast} C_{\ast}/\beta_+$ in $\|\bullet\|_{\ast}$. Since $P$ is a projection, the triangle inequality gives $\|I-P\|\le1+\|P\|$. If $\|\bullet\|_{\ast}$ is a Hilbert norm, the sharper identity $\|I-P\|=\|P\|$ holds \cite{xu2003some}.
(iii) $\|\ee_h\|_{\bbY_h} = \sup_{\yy_h}\cA(\xx-\xx_h,\yy_h)/\|\yy_h\|_{\bbY_h}\le C_{\ast}\|\xx-\xx_h\|_{\ast}$.
(iv) For $\yy\in\bbX$ we write $\yy = \Pi_+\yy + (\yy-\Pi_+\yy)$. Then
$\cA(\xx-\xx_h,\Pi_+\yy) = (\ee_h,\Pi_+\yy)_{\bbY_h}\le C_{F}\|\ee_h\|_{\bbY_h}\|\yy\|_{\bbX}$, and, since $\xx_h,\xx_h^+\in\bbY_h$, $\cA(\xx-\xx_h,\yy-\Pi_+\yy) = \cA(\xx-\xx_h^+,\yy-\Pi_+\yy) = \cA(\xx-\xx_h^+,\yy)$, because $\cA(\xx-\xx_h^+,\Pi_+\yy)=0$ by Galerkin orthogonality. We conclude with the inf-sup condition.
\end{proof}
{%
The test-side projection $\Pi_+$ exists by the discrete inf-sup condition on $\bbY_h$. Its bound from $\bbX$ to $\bbY_h$ also requires continuity of the mixed continuous--discrete pairing in those norms. The reliability estimate in Lemma~\ref{lem:minres-abstract}(iv) is conditional on this bound. If, in addition, $\|\xx-\xx_h^+\|_{\bbX}\le \varrho\|\xx-\xx_h\|_\ast$ with $\varrho<\beta/C_{\cA}$, the last term can be absorbed into the left-hand side.}

\subsection{MinRes method for the Biot problem}
We choose the trial space $\bbX_h$ from Section~\ref{sec:fem} with polynomial degree $k$, and the test space $\bbY_h:=\bbX_h^+$, the same spaces with degree $k+1$. Then $\bbX_h\subset\bbY_h$. On $\bbY_h$ we use the inner product associated with the discrete weighted norm $\|\bullet\|_{\bbX_h^+}$ (Section~\ref{sec:fem} with $k$ replaced by $k+1$, and $\cG_h$ replaced by the discrete gradient $\cG_h^+$ on $\bbY_h$):
\begin{align*}
(\yy,\widetilde\yy)_{\bbY_h} := {}& \frac{1}{2\mu}\Bigl[(\btau,\widetilde\btau) + (\bdiv\btau,\bdiv\widetilde\btau)\Bigr] + \langle q,\widetilde q\rangle_{\bQ_3,h} + 2\mu(\bv,\widetilde\bv) + 2\mu(\eeta,\widetilde\eeta) \\
&+ (\bkappa^{-1}\bw,\widetilde\bw) + \frac{1}{1+w_0}(\vdiv\bw,\vdiv\widetilde\bw),
\end{align*}
where $\langle\bullet,\bullet\rangle_{\bQ_3,h}$ is the inner product of $\|\bullet\|_{\bQ_3,h}$. Observe that the infimum in the definition of $\|\bullet\|_{\bQ_3,h}$ is the infimal convolution of two quadratic forms, so it is again a quadratic form; see Section~\ref{sec:minres-impl}. Then the MinRes method for the Biot problem is \eqref{eq:minres} with these choices, with unknowns $\ee_h = (\ee^{\bsigma}_h,\ee^{\bz}_h,\ee^{\bu}_h,\ee^{\bgamma}_h,\ee^p_h)\in\bbY_h$ and $\xx_h = (\bsigma_h,\bz_h,\bu_h,\bgamma_h,p_h)\in\bbX_h$. In \eqref{eq:minres-2}, the form $\cA(\bxi_h,\ee_h)$ is \eqref{eq:global-form} with $\vec\btau=(\ee^{\bsigma}_h,\ee^{\bz}_h)$ and $\vec\bv = (\ee^{\bu}_h,\ee^{\bgamma}_h,\ee^p_h)$.

{%
We denote by ${\bH^{\bz,+}_h}$ and ${\rH^{p,+}_h}$ the flux and pressure spaces of $\bbY_h$ (of degrees $k+2$ and $k+1$), by $\cG_h^+$ the discrete gradient \eqref{eq:discrete-grad} on these spaces, and by $\|\bullet\|_{{\bQ_3,h}}^+$ the corresponding discrete pressure norm, which is the pressure part of $\|\bullet\|_{\bbY_h}$. For $f\in{\rL^2}(\Omega)$, let $\|f\|_{+,\ast} := \sup_{q_h\in{\rH^{p,+}_h}\setminus\{0\}}(f,q_h)/\|q_h\|^+_{{\bQ_3,h}}$. With $m$, $c_\alpha$, $\kappa_{1,K}$ and $\Pi_j$ as in Section~\ref{sec:fem}, we set $H_h:=\Pi_{k+1}-\Pi_k$ and
\[a_K := \min\bigl\{w_0^{-1},h_K^2/\kappa_{1,K}\bigr\},\qquad\text{with } w_0^{-1}:=+\infty \text{ if } w_0=0.\]}

\begin{lemma}[local flux lifting]\label{lem:local-lifting}
{%
For each $K\in\cT_h$ and each $f\in{\rP_{k+1}}(K)$ with $\int_Kf=0$, there is ${\bv}_K\in{\mathbf{BDM}}_{k+2}(K)$ such that
\[\vdiv{\bv}_K=f\ \text{in } K,\qquad {\bv}_K\cdot{\bn}=0\ \text{on }\partial K,\qquad \|{\bv}_K\|_{0,K}\lesssim h_K\|f\|_{0,K}.\]}
\end{lemma}

\begin{proof}
{%
Let $j:=k+1$ and let $\widehat K$ be the reference simplex. The divergence maps the subspace of ${\mathbf{RT}}_j(\widehat K)$ with zero normal trace into the mean-zero subspace of ${\rP_j}(\widehat K)$. If a mean-zero $q\in{\rP_j}(\widehat K)$ is ${\rL^2}$-orthogonal to the range, integration by parts gives $({\bv},\nabla q)_{\widehat K}=0$ for every ${\bv}$ in that subspace. By the unisolvence of the Raviart--Thomas degrees of freedom, the interior moments against ${\bP_{j-1}}(\widehat K)$ can be prescribed arbitrarily with all face moments equal to zero. Since $\nabla q\in{\bP_{j-1}}(\widehat K)$, this implies $\nabla q=\cero$, and hence $q=0$. So the divergence is onto the mean-zero subspace. A right inverse on the reference element is bounded, and the contravariant Piola transform {(which preserves zero normal traces and zero means)} gives the factor $h_K$, by shape regularity. Finally, ${\mathbf{RT}}_j(K)\subset{\mathbf{BDM}}_{j+1}(K)$.}
\end{proof}

\begin{lemma}[weighted dual bound for the enriched pressure]\label{lem:minres-local-weight}
{%
If $f_h\in{\rH^{p,+}_h}$ has zero mean on each element, then
\[\|f_h\|^2_{+,\ast}\lesssim\sum_K\bigl(m^{-1}+a_K\bigr)\|f_h\|^2_{0,K}.\]}
\end{lemma}

\begin{proof}
{%
Let $q_h,r_h\in{\rH^{p,+}_h}$, and split $(f_h,q_h)=(f_h,q_h-r_h)+(f_h,r_h)$. The first term is bounded by $m^{-1/2}\|f_h\|_{0,\Omega}\,m^{1/2}\|q_h-r_h\|_{0,\Omega}$. For the second term, let $\Omega_s$ be the union of the elements with $w_0^{-1}\le h_K^2/\kappa_{1,K}$ (empty if $w_0=0$). Then
\[|(f_h,r_h)_{\Omega_s}|\le\Bigl(\sum_{K\subset\Omega_s}w_0^{-1}\|f_h\|^2_{0,K}\Bigr)^{1/2}w_0^{1/2}\|r_h\|_{0,\Omega}.\]
On the other elements, let ${\bv}_K$ be given by Lemma~\ref{lem:local-lifting} for $f=f_h|_K$, and let ${\bv}_h$ be their sum, extended by zero to $\Omega_s$. Then ${\bv}_h\in{\bH^{\bz,+}_h}$, $\vdiv{\bv}_h = f_h$ in $\Omega\setminus\Omega_s$, and, by the definition of $\cG_h^+$,
\[(f_h,r_h)_{\Omega\setminus\Omega_s} = (\bkappa^{-1}\cG_h^+r_h,{\bv}_h)\le\|\bkappa^{-1/2}\cG_h^+r_h\|_{0,\Omega}\Bigl(\sum_{K\not\subset\Omega_s}\frac{h_K^2}{\kappa_{1,K}}\|f_h\|^2_{0,K}\Bigr)^{1/2},\]
up to a constant. We combine the three bounds with the Cauchy--Schwarz inequality and take the infimum over $r_h$ in the definition of $\|q_h\|^+_{{\bQ_3,h}}$.}
\end{proof}

\begin{theorem}[MinRes error in the extended discrete norm]\label{th:minres-biot}
{%
The MinRes problem \eqref{eq:minres} has a unique solution $(\ee_h,\xx_h)$, with $\xx_h=({\bsigma}_h,{\bz}_h,{\bu}_h,{\bgamma}_h,p_h)\in\bbX_h$. Under the regularity assumptions of Theorem~\ref{th:rates}, let
\begin{align*}
E_h^2 :={}& \|{\bsigma}-{\bsigma}_h\|_{\bbV_1}^2 + \|{\bz}-{\bz}_h\|_{\bbV_2}^2 + \|{\bu}-{\bu}_h\|_{\bQ_1}^2 + \|{\bgamma}-{\bgamma}_h\|_{\bQ_2}^2\\ &+ \bigl(\|{\Pi^p_h} p-p_h\|^+_{{\bQ_3,h}}\bigr)^2 + m\|p-{\Pi^p_h} p\|_{0,\Omega}^2,\\
{\osc}_{+}^2(g) :={}& \sum_K\bigl(m^{-1}+a_K\bigr)\|H_hg\|_{0,K}^2.
\end{align*}
Then, with $S_K$ and ${\osc}_{\vdiv}(g)$ as in Theorem~\ref{th:rates},
\[E_h\le C\bigl(1+\beta_+^{-1}\bigr)\Bigl(\sum_Kh_K^{{2s}}S_K^2+{\osc}_{\vdiv}^2(g)+{\osc}_{+}^2(g)\Bigr)^{1/2},\]
where $C$ depends only on shape regularity, $k${, $s$} and $\rd$. Both oscillations vanish if $g|_K\in{\rP_k}(K)$ for all $K\in\cT_h$. {For general data, the bound is of order $h^{s}$, uniformly along a parameter family, if the weighted regularity and both oscillations are uniformly of this order.}}
\end{theorem}

\begin{proof}
{%
Theorem~\ref{th:robust-stab-h} with degree $k+1$ gives \eqref{eq:assump-minres} with a robust $\beta_+$ (equal to $\beta_\flat$ of degree $k+1$), and Lemma~\ref{lem:minres-abstract}(i) gives unique solvability.

Let ${\mathsf{i}}=\xx-{\Pi_h\xx}$ and ${\mathsf{d}_h}={\Pi_h\xx}-\xx_h\in\bbX_h$ be as in the proof of Theorem~\ref{th:rates}, and let $T\bxi:=\cA(\bxi,\bullet)|_{\bbY_h}\in\bbY_h'$. Since $\cA(\xx,\yy_h)=\ell(\yy_h)$, $\xx_h$ minimises $\|T(\xx-\bxi_h)\|_{\bbY_h'}$ over $\bxi_h\in\bbX_h$, so $T(\xx-\xx_h)$ is orthogonal to $T\bbX_h$ in the inner product of $\bbY_h'$. As $T{\mathsf{i}} = T(\xx-\xx_h)-T{\mathsf{d}_h}$, Pythagoras' theorem and \eqref{eq:assump-minres} give
\[\beta_+\|{\mathsf{d}_h}\|_{\bbY_h}\le\|T{\mathsf{d}_h}\|_{\bbY_h'}\le\|T{\mathsf{i}}\|_{\bbY_h'}.\]
Let $\yy_h=({\btau}_h,{\bw}_h,{\bv}_h,{\eeta}_h,q_h)\in\bbY_h$. 
 Now $\bdiv\btau_h$, $\vdiv\bw_h$, $\bv_h$ and $q_h$ have degree $k+1$, so the cancellations in the proof of Theorem~\ref{th:rates} are no longer available. Except for $(q_h,\vdiv\mathsf{i}_{\bz})$, which we treat below, the terms that vanished there are bounded by the Cauchy--Schwarz inequality: $|(\mathsf{i}_{\bu},\bdiv\btau_h)|\le\|\mathsf{i}_{\bu}\|_{\bQ_1}\|\btau_h\|_{\bbV_1}$, $|(\bv_h,\bdiv\mathsf{i}_{\bsigma})|\le\|\bv_h\|_{\bQ_1}\|\mathsf{i}_{\bsigma}\|_{\bbV_1}$, and 
\[|({\mathsf{i}_p},\vdiv{\bw}_h)|\le m^{1/2}\|{\mathsf{i}_p}\|_{0,\Omega}\|{\bw}_h\|_{\bbV_2},\qquad w_0|({\mathsf{i}_p},q_h)|\le(2m)^{1/2}\|{\mathsf{i}_p}\|_{0,\Omega}\|q_h\|^+_{{\bQ_3,h}}.\]
All other terms except $(q_h,\vdiv{\mathsf{i}_{\bz}})$ are bounded as in the proof of Theorem~\ref{th:rates}. Since $\vdiv{\mathsf{i}_{\bz}}=(I-\Pi_k)\vdiv{\bz}$ and $q_h$ has degree $k+1$, we have $(q_h,\vdiv{\mathsf{i}_{\bz}}) = (q_h,H_h\vdiv{\bz})$, and therefore
\[\|T{\mathsf{i}}\|_{\bbY_h'}\lesssim D_h+\|H_h\vdiv{\bz}\|_{+,\ast}.\]
By the mass balance, $H_h\vdiv{\bz}=H_hg-w_0H_hp-c_\alpha\tr(H_h{\bsigma})$. The function $H_hg$ has zero mean on each element, so Lemma~\ref{lem:minres-local-weight} gives $\|H_hg\|_{+,\ast}\lesssim{\osc}_+(g)$. For the other two terms, we use $w_0^{1/2}\|q_h\|_{0,\Omega}\le\sqrt2\|q_h\|^+_{{\bQ_3,h}}$, $w_0\le m$ and $\sqrt \rd\,c_\alpha\le(w_0/(2\mu))^{1/2}$. This gives
\[\|H_h\vdiv{\bz}\|_{+,\ast}\lesssim{\osc}_{+}(g)+m^{1/2}\|H_hp\|_{0,\Omega}+(2\mu)^{-1/2}\|H_h{\bsigma}\|_{0,\Omega},\]
and the last two terms are bounded by $(\sum_Kh_K^{{2s}}S_K^2)^{1/2}$, since $\|H_hf\|_{0,K}\le\|(I-\Pi_k)f\|_{0,K}$. If $w_0=0$, then $s_0=\alpha=0$ and these two terms vanish. As in the proof of Theorem~\ref{th:rates}, $D_h^2\lesssim\sum_Kh_K^{{2s}}S_K^2+{\osc}_{\vdiv}^2(g)$ by \eqref{eq:mass-balance-div-approx}. Finally, the pressure component of ${\mathsf{d}_h}$ is ${\Pi^p_h}p-p_h$, and $E_h\le D_h+\|{\mathsf{d}_h}\|_{\bbY_h}$.}
\end{proof}

{The two oscillation terms depend only on $g$ and the mesh, and they can be computed. In the Galerkin term $\osc_{\vdiv}(g)$, the weight is $m^{-1}\le1$. In the MinRes term $\osc_+(g)$, the weight is $m^{-1}+a_K$, with $a_K=\min\{w_0^{-1},h_K^2/\kappa_{1,K}\}$. This weight is the same as the weight $\vartheta_K$ of the residual estimator in Section~\ref{sec:resest}, and as the weights of robust estimators for reaction--diffusion problems \cite{verfurth1998robust}. If $w_0>0$, then $a_K\le w_0^{-1}$ (for example, $w_0=1/2$ in regime R3 of Section~\ref{sec:conv-galerkin}, where $\kappa=10^{-8}$). If $w_0=0$, then $a_K=h_K^2/\kappa_{1,K}$. For smooth $g$, $\|H_hg\|_{0,K}\lesssim h_K^{k+1}|g|_{k+1,K}$, so $\osc_+(g)$ converges with the optimal order $h^{k+1}$. The constant is robust if $w_0\gtrsim1$ or $h_K^2\lesssim\kappa_{1,K}$. Moreover, $\osc_+(g)=0$ if $g$ is piecewise polynomial of degree $k$. This includes the common cases $g=0$ and $g$ piecewise constant.}

{%
For scalar constant permeability, the local dual estimate also follows directly for the interior-penalty pressure norm. On the elements where the lifting weight is selected, subtract the element mean of $r_h$ in $(f_h,r_h)$ and use the elementwise Poincar\'e inequality and the broken gradient term. The discrete norm equivalence in Remark~\ref{rem:dg-norm} transfers stability to the implemented Gram operator.}

\begin{remark}[efficiency of the MinRes indicator]\label{rem:minres-eff}
{Let $\xx_h\in\bbX_h$ be the MinRes solution, or any other function of $\bbX_h$ (for instance the Galerkin solution), and let $\ee_h\in\bbY_h$ be the Riesz representative of $\ell-\cA(\xx_h,\bullet)$ on $\bbY_h$. Let $E_h$ be defined as in Theorem~\ref{th:minres-biot} for this $\xx_h$, and let $\Pi^{\bz,+}_h$ be the canonical BDM interpolant onto $\bH^{\bz,+}_h$. Then
\[\|\ee_h\|_{\bbY_h}\lesssim E_h + \|\bz-\Pi^{\bz,+}_h\bz\|_{\bbV_2},\]
with a robust constant. To show this, we use that $\|\ee_h\|_{\bbY_h}=\sup_{\yy_h\in\bbY_h}\cA(\xx-\xx_h,\yy_h)/\|\yy_h\|_{\bbY_h}$. We split $p-p_h = (p-\Pi^p_hp)+(\Pi^p_hp-p_h)$ and use Lemma~\ref{lem:discrete-sum-norm}(i),(iii) at degree $k+1$ for the discrete part. Then all terms are bounded as in the proof of Theorem~\ref{th:minres-biot}, except $(q_h,\vdiv(\bz-\bz_h))$. Since $\vdiv\Pi^{\bz,+}_h\bz = \Pi_{k+1}\vdiv\bz$ and $q_h$ has degree $k+1$,
\[(q_h,\vdiv(\bz-\bz_h)) = (q_h,\vdiv(\Pi^{\bz,+}_h\bz-\bz_h))\le\|q_h\|^+_{\bQ_3,h}\bigl(\|\bz-\bz_h\|_{\bbV_2}+\|\bz-\Pi^{\bz,+}_h\bz\|_{\bbV_2}\bigr).\]
The last term is an interpolation error in the enriched space. For smooth solutions, it is of higher order than $E_h$. For its divergence part, we use the mass balance as in \eqref{eq:mass-balance-div-approx} (with $\Pi_{k+1}$ instead of $\Pi_k$), so we do not seem to need regularity of $\vdiv\bz$.}
\end{remark}
\subsection{Implementation of the sum-space inner product and local indicators}\label{sec:minres-impl}
Let $M_0$ be the mass matrix of $\rH^{p}_h$ (for $\bbY_h$), and let $K$ be the matrix of $(\bkappa^{-1}\cG^+_h\bullet,\cG^+_h\bullet)$ (or of the interior penalty form $\kappa j_h$ of Remark~\ref{rem:dg-norm}). Set $M := (1+w_0)M_0$ and $N := w_0M_0+K$. For vectors $\boldsymbol q$ of coefficients, the infimum in $\|\bullet\|_{\bQ_3,h}$ is an infimal convolution, and it gives the Gram matrix
\begin{equation}\label{eq:parallel-sum}
G_P = (M^{-1}+N^{-1})^{-1},
\end{equation}
which is the parallel sum of $M$ and $N$ \cite{baerland2020observation}. This matrix is dense. We avoid it as follows. For a residual vector $\boldsymbol\rho$, the Riesz representative is $\ee^p = G_P^{-1}\boldsymbol\rho = \ee_1+\ee_2$ with $M\ee_1 = \boldsymbol\rho$ and $N\ee_2 = \boldsymbol\rho$, and $\|\ee^p\|^2_{\bQ_3,h} = \ee_1^{\tt t}M\ee_1 + \ee_2^{\tt t}N\ee_2$. Hence, in \eqref{eq:minres} we can replace the pressure test space $\rH^{p}_h$ by $\rH^p_h\times\rH^p_h$, with test functions $(q_1,q_2)$, the inner product $(1+w_0)(e_1,q_1) + w_0(e_2,q_2) + (\bkappa^{-1}\cG_h^+e_2,\cG_h^+q_2)$, and $q = q_1+q_2$ inside $\cA$. The resulting system is sparse (with the interior penalty form) and gives the same $\xx_h$ and the same $\ee^p_h = e_1+e_2$.

The norm of $\ee_h$ is a sum of local contributions:
$\|\ee_h\|^2_{\bbY_h} = \sum_{K\in\cT_h}\eta_K^2$, with
\begin{align}
\eta_K^2 := {}& \frac{1}{2\mu}\Bigl(\|\ee^{\bsigma}_h\|^2_{0,K}+\|\bdiv\ee^{\bsigma}_h\|^2_{0,K}\Bigr) + (1+w_0)\|e_1\|^2_{0,K} + w_0\|e_2\|^2_{0,K} + \kappa\, j_{h,K}(e_2,e_2)\nonumber\\
& + 2\mu\Bigl(\|\ee^{\bu}_h\|^2_{0,K}+\|\ee^{\bgamma}_h\|^2_{0,K}\Bigr) + \|\bkappa^{-1/2}\ee^{\bz}_h\|^2_{0,K} + \frac{1}{1+w_0}\|\vdiv\ee^{\bz}_h\|^2_{0,K},\label{eq:minres-indicator}
\end{align}
where $j_{h,K}$ contains the volume term on $K$ and one half of the jump terms on the facets of $K$. We use $\eta_K$ as refinement indicator, with D\"orfler marking \cite{dorfler1996convergent}.

\subsection{Preconditioning}\label{sec:prec}
The weighted norms define block-diagonal preconditioners by operator preconditioning \cite{mardal-winther}. Let $R_{\bbX}$ be the Gram operator of $\|\bullet\|_{\bbX_h}$ on $\bbX_h$, and $G_{\bbY}$ the Gram operator of $\|\bullet\|_{\bbY_h}$ on $\bbY_h$. Let $\cA_h:\bbX_h\to\bbY_h'$ be the operator induced by $\cA$ on $\bbX_h\times\bbY_h$.

By Theorem~\ref{th:robust-stab-h}, the singular values of $R_{\bbX}^{-1/2}\cA_hR_{\bbX}^{-1/2}$ (with $\bbY_h=\bbX_h$) lie in $[\beta_{\flat},C_{\cA}]$, independently of $h$ and of the parameters. Since $\cA$ is not symmetric, one can use GMRES with the preconditioner $R_{\bbX}^{-1}$. Alternatively, one can multiply the flux and pressure equations by $-1$, which gives the symmetric form $\cA_{\rm s}$ of \eqref{eq:As}; then $R_{\bbX}^{-1}\cA_{{\rm s},h}$ has its eigenvalues in $[-C_{\cA},-\beta_{\flat}]\cup[\beta_{\flat},C_{\cA}]$, and the MINRES method can be used. In block form (with the ordering $\bsigma,\bz,\bu,\bgamma,p$),
\[R_{\bbX}^{-1} = \mathrm{diag}\Bigl( \bigl[(2\mu)^{-1}(I-\bnabla\bdiv)\bigr]^{-1},\ \bigl[\bkappa^{-1}I-(1+w_0)^{-1}\nabla\vdiv\bigr]^{-1},\ (2\mu)^{-1}M_{\bu}^{-1},\ (2\mu)^{-1}M_{\bgamma}^{-1},\ G_P^{-1}\Bigr),\]
where $G_P^{-1} = M^{-1}+N^{-1}$ is the inverse of the parallel sum \eqref{eq:parallel-sum}. So the pressure block is applied as the sum of a (scaled) mass-matrix solve and a solve with the reaction--diffusion matrix $N = w_0M_0+K$. In practice, each block is replaced by a spectrally equivalent approximation: algebraic multigrid for $N$, and $\bH(\vdiv)$ auxiliary space or multigrid methods for the stress and flux blocks \cite{arnold2000multigrid,hiptmair2007}. This is the preconditioner of \cite{boon2021robust} for the perturbed Darcy block and of \cite{baerland2017weakly} for the elasticity block. Any block that is spectrally equivalent to the corresponding block of $R_{\bbX}$, with robust constants, can be used instead, and the condition number bounds change only by these constants. In particular, by Remark~\ref{rem:norms}(b), the stress block can be replaced by the Gram operator of $(\cC^{-1}\btau,\btau)+(2\mu)^{-1}\|\bdiv\btau\|^2_{0,\Omega}$, as in \cite{baerland2017weakly}.

The MinRes problem \eqref{eq:minres} has the block form
\[\cM := \begin{pmatrix} G_{\bbY} & \cA_h\\ \cA_h^{\tt t} & 0\end{pmatrix},\]
which is symmetric even if $\cA$ is not.
We use the block-diagonal preconditioner $\cP := \mathrm{diag}(G_{\bbY}^{-1},R_{\bbX}^{-1})$, where now $R_{\bbX}$ is the Gram operator of $\|\bullet\|_{\bbY_h}$ restricted to $\bbX_h$.

\begin{lemma}\label{th:prec}
The eigenvalues of $\cP\cM$ are contained in
\[\{1\}\cup\Bigl[\frac{1-\sqrt{1+4C_{\cA}^2}}{2},\frac{1-\sqrt{1+4\beta_{\flat}^2}}{2}\Bigr]\cup\Bigl[\frac{1+\sqrt{1+4\beta_{\flat}^2}}{2},\frac{1+\sqrt{1+4C_{\cA}^2}}{2}\Bigr].\]
Hence the spectral condition number of $\cP\cM$ is bounded by
\[
\frac{1+\sqrt{1+4C_{\cA}^2}}
{\min\bigl\{2,\sqrt{1+4\beta_{\flat}^2}-1\bigr\}},
\]
independently of $h$ and the physical parameters.
\end{lemma}
\begin{proof}
Let $T := G_{\bbY}^{-1/2}\cA_hR_{\bbX}^{-1/2}$. By \eqref{eq:assump-minres} (with $\beta_+=\beta_{\flat}$), the singular values $s$ of $T$ lie in $[\beta_{\flat},C_{\cA}]$. The matrix $\cP\cM$ is similar to $\bigl(\begin{smallmatrix}I&T\\T^{\tt t}&0\end{smallmatrix}\bigr)$, whose eigenvalues are $1$ (with eigenvectors $(\yy,0)$, $T^{\tt t}\yy=0$) and $\frac12(1\pm\sqrt{1+4s^2})$, see for instance \cite{murphy2000}.
\end{proof}

One can also eliminate $\ee_h$ and solve the normal equations $\cA_h^{\tt t}G_{\bbY}^{-1}\cA_h\xx_h = \cA_h^{\tt t}G_{\bbY}^{-1}\ell$, which are symmetric and positive definite. Then $R_{\bbX}^{-1}$ is a preconditioner with condition number at most $(C_{\cA}/\beta_{\flat})^2$, and the conjugate gradient method can be used. Each application of the operator needs one solve with $G_{\bbY}$, which is block diagonal and can be done (approximately) with the same block solvers as above. With the sparse splitting of Section~\ref{sec:minres-impl}, the pressure block of $G_{\bbY}$ becomes $\mathrm{diag}(M,N)$, and no parallel sum has to be formed. The same solver for $G_{\bbY}$ also gives the MinRes Riesz representative of the residual of a Galerkin solution, since this only requires one solve with the Gram matrix of $\bbY_h$. Finally, for a clamped boundary ($|\Gamma_{\mathrm{N}}|=0$), the stress block must include the rank-one correction of \cite[Section 3.1]{baerland2017weakly}, see Remark~\ref{rem:clamped}.

\section{A posteriori error estimation}\label{sec:apost}
In this section we derive a residual-based a posteriori error estimator in the weighted norms, and we compare it with the MinRes indicator of Section~\ref{sec:minres}.

\subsection{A residual-based estimator}\label{sec:resest}
We restrict ourselves to $\rd=2$. We follow \cite{khan25}, see also \cite{carstensen1998posteriori,gatica21}, but we measure the residual in the weighted norms. For a scalar $\chi$ and a vector $\bv$ we use $\bcurl\chi = (\partial_2\chi,-\partial_1\chi)^{\tt t}$, $\rot\bv = \partial_1v_2-\partial_2v_1$; for tensors these act row-wise. On each edge $E$, $\bs$ is the unit tangent vector, $\jump{\bullet}$ is the jump across $E$, and $\cE_h$, $\cE_h(\Omega)$, $\cE_h(\Gamma_{\mathrm{D}})$ are the sets of all, interior, and Dirichlet edges. Let $\xx_h = (\bsigma_h,\bz_h,\bu_h,\bgamma_h,p_h)\in\bbX_h$. We define
\[\bpsi_h := \cC^{-1}(\bsigma_h+\alpha p_h\bbI)+\bgamma_h,\qquad \bphi_h := \bkappa^{-1}\bz_h,\qquad
r_p := g - s_0p_h - \frac{\alpha}{2\mu+\rd\lambda}\bigl(\tr\bsigma_h+\rd\alpha p_h\bigr) - \vdiv\bz_h.\]
These are the residuals of \eqref{eq:poroelast-1}, \eqref{eq:poroelast-4} (before taking the gradient), and \eqref{eq:poroelast-5}. For $K\in\cT_h$ we define the solid and fluid indicators
\begin{align*}
\Theta_{s,K}^2 := {}& \frac{1}{2\mu}\Bigl(\|\ff+\bdiv\bsigma_h\|^2_{0,K} + \|\bsigma_h-\bsigma_h^{\tt t}\|^2_{0,K}\Bigr) + 2\mu\Bigl( h_K^2\|\bpsi_h-\bnabla\bu_h\|^2_{0,K} + h_K^2\|\rot\bpsi_h\|^2_{0,K}\\
&\quad + \sum_{E\in\cE_h(\Omega)\cap\partial K} h_E\|\jump{\bpsi_h\bs}\|^2_{0,E} + \sum_{E\in\cE_h(\Gamma_{\mathrm{D}})\cap\partial K}\Bigl(h_E\|\bu_{\mathrm{D}}-\bu_h\|^2_{0,E} + h_E\Bigl\|\bpsi_h\bs - \frac{d\bu_{\mathrm{D}}}{d\bs}\Bigr\|^2_{0,E}\Bigr)\Bigr),\\
\Theta_{f,K}^2 := {}& \vartheta_K\|r_p\|^2_{0,K} + c_z^2\Bigl( h_K^2\|\bphi_h+\nabla p_h\|^2_{0,K} + h_K^2\|\rot\bphi_h\|^2_{0,K} + \sum_{E\in\cE_h(\Omega)\cap\partial K} h_E\|\jump{\bphi_h\cdot\bs}\|^2_{0,E}\\
&\qquad+ \sum_{E\in\cE_h(\Gamma_{\mathrm{D}})\cap\partial K}\Bigl(h_E\|p_{\mathrm{D}}-p_h\|^2_{0,E} + h_E\Bigl\|\bphi_h\cdot\bs + \frac{dp_{\mathrm{D}}}{d\bs}\Bigr\|^2_{0,E}\Bigr)\Bigr),
\end{align*}
with the weights
\[\vartheta_K := \frac{1}{1+w_0}+\min\Bigl\{\frac{1}{w_0},\frac{h_K^2}{\kappa_1}\Bigr\},\qquad c_z^2 := \max\{\kappa_2,\,1+w_0\}.\]
The global estimator is $\Theta^2 := \sum_{K\in\cT_h}(\Theta_{s,K}^2+\Theta_{f,K}^2)$.

\subsubsection{Reliability}
We assume that $\Gamma_{\mathrm{N}}$ is connected, that $\bu_{\mathrm{D}}\in\bH^1(\Gamma_{\mathrm{D}})$, $p_{\mathrm{D}}\in\rH^1(\Gamma_{\mathrm{D}})$, and that there is a convex domain $B\supseteq\Omega$ with $\Gamma_{\mathrm{N}}\subseteq\partial B$. This is needed for the stable Helmholtz decompositions of $\bbH_{\mathrm{N}}(\bdiv,\Omega)$ and $\bH_{\mathrm{N}}(\vdiv,\Omega)$ \cite[Lemma 3.9]{alvarez2016}, \cite[Lemma 6.2]{khan25}: every $\bw\in\bH_{\mathrm{N}}(\vdiv,\Omega)$ can be written as $\bw = \bzeta + \bcurl\chi$ with $\bzeta\in\bH^1(\Omega)$, $\bzeta\cdot\bn=0$ on $\Gamma_{\mathrm{N}}$, $\chi\in\rH^1(\Omega)$, $\chi=0$ on $\Gamma_{\mathrm{N}}$, and $\|\bzeta\|_{1,\Omega}+\|\chi\|_{1,\Omega}\lesssim\|\bw\|_{\vdiv,\Omega}$; and similarly, row-wise, for tensors.

We use the following conventions. On each edge $E$ with unit normal $\bn_E$, the unit tangent is $\bs_E := (-n_{E,2},n_{E,1})^{\tt t}$, and on $\partial\Omega$ we take $\bn_E=\bn$. A direct computation gives, for $v$ scalar and $\bv$ vector valued, and for each $K\in\cT_h$,
\begin{equation}\label{eq:green-curl}
(\bcurl\chi)\cdot\bn = \frac{\partial\chi}{\partial\bs},\qquad (\bv,\bcurl\chi)_K = (\rot\bv,\chi)_K - \langle\bv\cdot\bs,\chi\rangle_{\partial K},
\end{equation}
and the same row-wise for tensors. We denote by $\Pi^{\bsigma}_h$ and $\Pi^{\bz}_h$ the canonical BDM interpolation operators, which are well defined on $\bbH^1(\Omega)$ and $\bH^1(\Omega)$. They satisfy $\bdiv\Pi^{\bsigma}_h = \Pi^{\bu}_h\bdiv$, $\vdiv\Pi^{\bz}_h = \Pi^p_h\vdiv$, the edge orthogonality $\langle(\bzeta-\Pi^{\bz}_h\bzeta)\cdot\bn_E,q\rangle_E = 0$ for all $q\in\rP_{k+1}(E)$, and $\|\bzeta-\Pi^{\bz}_h\bzeta\|_{0,K}+h_E^{1/2}\|(\bzeta-\Pi^{\bz}_h\bzeta)\cdot\bn_E\|_{0,E}\lesssim h_K|\bzeta|_{1,K}$ for $E\subset\partial K$ \cite[Section 2.5]{boffi13} (the same holds row-wise for $\Pi^{\bsigma}_h$). Finally, $\cI_h$ is the Scott--Zhang (or Cl\'ement) interpolation operator onto continuous piecewise linear functions vanishing on $\Gamma_{\mathrm{N}}$, which satisfies $\|\chi-\cI_h\chi\|_{0,K}\lesssim h_K|\chi|_{1,\omega_K}$ and $\|\chi-\cI_h\chi\|_{0,E}\lesssim h_E^{1/2}|\chi|_{1,\omega_E}$, where $\omega_K$ and $\omega_E$ are the patches of elements around $K$ and $E$ \cite{verfurth2013}. Note that $\bcurl\cI_h\chi$ is piecewise constant, so it belongs to $\bH^{\bz}_h$.

Let $\cR_h(\yy) := \ell(\yy)-\cA(\xx_h,\yy)$ be the residual. By Theorem~\ref{th:robust-stab},
\begin{equation}\label{eq:res-error}
\beta\|\xx-\xx_h\|_{\bbX}\le\|\cR_h\|_{\bbX'}\le C_{\cA}\|\xx-\xx_h\|_{\bbX}.
\end{equation}
So it is enough to bound the dual norm of the residual. From the definitions, for $\yy = (\btau,\bw,\bv,\eeta,q)$,
\begin{align*}
\cR_h(\yy) = {}& \langle\bu_{\mathrm{D}},\btau\bn\rangle_{\Gamma_{\mathrm{D}}} - (\bpsi_h,\btau) - (\bu_h,\bdiv\btau) - \Bigl(\langle p_{\mathrm{D}},\bw\cdot\bn\rangle_{\Gamma_{\mathrm{D}}} + (\bphi_h,\bw) - (p_h,\vdiv\bw)\Bigr)\\
& - (\ff+\bdiv\bsigma_h,\bv) - (\sk\bsigma_h,\eeta) - (r_p,q).
\end{align*}

\begin{lemma}\label{lem:res-interp}
There is an operator $I_h:\bbX\to\bbX_h$ such that, for all $\xx_h\in\bbX_h$ and $\yy\in\bbX$,
\[|\cR_h(\yy-I_h\yy)|\lesssim\Theta\,\|\yy\|_{\bbX}.\]
The hidden constant depends only on $\Omega$, $\Gamma_{\mathrm{N}}$, shape regularity, and $k$.
\end{lemma}
\begin{proof}
We define $I_h$ componentwise and bound each part of $\cR_h(\yy-I_h\yy)$.

For displacement and rotation, let $I_h\bv := \Pi^{\bu}_h\bv$, $I_h\eeta := \Pi^{\bgamma}_h\eeta$. By the Cauchy--Schwarz inequality, $|(\ff+\bdiv\bsigma_h,\bv-\Pi^{\bu}_h\bv)|\le(2\mu)^{-1/2}\|\ff+\bdiv\bsigma_h\|_{0,\Omega}\|\bv\|_{\bQ_1}$, and since $\sk\bsigma_h = \frac12(\bsigma_h-\bsigma_h^{\tt t})$, $|(\sk\bsigma_h,\eeta-\Pi_h^{\bgamma}\eeta)|\le\frac12(2\mu)^{-1/2}\|\bsigma_h-\bsigma_h^{\tt t}\|_{0,\Omega}\|\eeta\|_{\bQ_2}$.

Regarding stress, we write $\btau = \bzeta+\bcurl\bchi$ (Helmholtz decomposition, row-wise), and set $I_h\btau := \Pi^{\bsigma}_h\bzeta + \bcurl(\cI_h\bchi)\in\bbH^{\bsigma}_h$. The part of $\cR_h$ that contains $\btau$ is $\cR_h^{\bsigma}(\btau):=\langle\bu_{\mathrm{D}},\btau\bn\rangle_{\Gamma_{\mathrm{D}}} - (\bpsi_h,\btau) - (\bu_h,\bdiv\btau)$.

First, let $\btau_1 := \bzeta-\Pi^{\bsigma}_h\bzeta$. Since $\bdiv\btau_1 = (I-\Pi^{\bu}_h)\bdiv\bzeta$ on each element, $(\bu_h,\bdiv\btau_1)_K = 0$. Integrating by parts on each element, and using that the moments of $\btau_1\bn_E$ against $\bP_{k+1}(E)\ni\bu_h|_E$ vanish on every edge, we get $(\bnabla\bu_h,\btau_1) = \sum_K\bigl(-(\bu_h,\bdiv\btau_1)_K + \langle\bu_h,\btau_1\bn\rangle_{\partial K}\bigr) = 0$, and also $\langle\bu_h,\btau_1\bn\rangle_{\Gamma_{\mathrm{D}}}=0$. Therefore
\begin{align*}\cR_h^{\bsigma}(\btau_1) &= \langle\bu_{\mathrm{D}}-\bu_h,\btau_1\bn\rangle_{\Gamma_{\mathrm{D}}} - (\bpsi_h-\bnabla\bu_h,\btau_1)\\
&\lesssim\Bigl(\sum_K h_K^2\|\bpsi_h-\bnabla\bu_h\|^2_{0,K}+\sum_{E\in\cE_h(\Gamma_{\mathrm{D}})}h_E\|\bu_{\mathrm{D}}-\bu_h\|^2_{0,E}\Bigr)^{1/2}|\bzeta|_{1,\Omega}.\end{align*}
Next, let $\bchi_1 := \bchi-\cI_h\bchi$, which vanishes on $\Gamma_{\mathrm{N}}$, and $\btau_2 := \bcurl\bchi_1$. Then $\bdiv\btau_2 = \cero$, and by \eqref{eq:green-curl}, $\langle\bu_{\mathrm{D}},\btau_2\bn\rangle_{\Gamma_{\mathrm{D}}} = \langle\bu_{\mathrm{D}},\partial\bchi_1/\partial\bs\rangle_{\Gamma_{\mathrm{D}}} = -\langle \partial\bu_{\mathrm{D}}/\partial\bs,\bchi_1\rangle_{\Gamma_{\mathrm{D}}}$, where the end-point terms vanish because $\bchi_1=\cero$ on $\overline{\Gamma_{\mathrm{N}}}$. With \eqref{eq:green-curl} on each element, and collecting the edge terms,
\[\cR_h^{\bsigma}(\btau_2) = -\sum_K(\rot\bpsi_h,\bchi_1)_K + \sum_{E\in\cE_h(\Omega)}\langle\jump{\bpsi_h\bs},\bchi_1\rangle_E + \sum_{E\in\cE_h(\Gamma_{\mathrm{D}})}\Bigl\langle\bpsi_h\bs-\frac{\partial\bu_{\mathrm{D}}}{\partial\bs},\bchi_1\Bigr\rangle_E,\]
and the estimates of $\cI_h$ give $|\cR_h^{\bsigma}(\btau_2)|\lesssim\bigl(\sum_K h_K^2\|\rot\bpsi_h\|^2_{0,K} + \sum_{E} h_E\|\jump{\bpsi_h\bs}\|^2_{0,E}+\sum_{E\subset\Gamma_{\mathrm{D}}}h_E\|\bpsi_h\bs-\partial_{\bs}\bu_{\mathrm{D}}\|^2_{0,E}\bigr)^{1/2}|\bchi|_{1,\Omega}$. Finally, $|\bzeta|_{1,\Omega}+|\bchi|_{1,\Omega}\lesssim\|\btau\|_{\bdiv,\Omega} = (2\mu)^{1/2}\|\btau\|_{\bbV_1}$. This explains the factor $2\mu$ in $\Theta_{s,K}$.

For the pressure, let $I_hq := \Pi^p_hq$. For any $r\in\rH^1_{\mathrm{D}}(\Omega)$, $q - \Pi^p_hq = (I-\Pi^p_h)(q-r) + (I-\Pi^p_h)r$, and on each $K$, $\|(I-\Pi^p_h)r\|_{0,K}\le\min\{\|r\|_{0,K},Ch_K\|\nabla r\|_{0,K}\}$. Hence
\begin{align*}|(r_p,q-\Pi^p_hq)|&\le\sum_K\|r_p\|_{0,K}\Bigl(\|q-r\|_{0,K} + \min\Bigl\{w_0^{-1/2},\frac{Ch_K}{\kappa_1^{1/2}}\Bigr\}\bigl(w_0\|r\|^2_{0,K}+\|\bkappa^{1/2}\nabla r\|^2_{0,K}\bigr)^{1/2}\Bigr)\\
&\lesssim\Bigl(\sum_K\vartheta_K\|r_p\|^2_{0,K}\Bigr)^{1/2}\Bigl((1+w_0)\|q-r\|^2_{0,\Omega}+w_0\|r\|^2_{0,\Omega}+\|\bkappa^{1/2}\nabla r\|^2_{0,\Omega}\Bigr)^{1/2},\end{align*}
and we take the infimum over $r$.

Finally, for the flux we write $\bw = \bzeta+\bcurl\chi$ and set $I_h\bw := \Pi^{\bz}_h\bzeta+\bcurl(\cI_h\chi)\in\bH^{\bz}_h$. The part of $\cR_h$ that contains $\bw$ is $\cR_h^{\bz}(\bw) := -\langle p_{\mathrm{D}},\bw\cdot\bn\rangle_{\Gamma_{\mathrm{D}}} - (\bphi_h,\bw) + (p_h,\vdiv\bw)$. Exactly as for the stress, with $\bw_1:=\bzeta-\Pi^{\bz}_h\bzeta$ and $\chi_1 := \chi-\cI_h\chi$,
\begin{align*}
\cR_h^{\bz}(\bw_1) &= -\langle p_{\mathrm{D}}-p_h,\bw_1\cdot\bn\rangle_{\Gamma_{\mathrm{D}}} - (\bphi_h+\nabla p_h,\bw_1),\\
\cR_h^{\bz}(\bcurl\chi_1) &= -\sum_K(\rot\bphi_h,\chi_1)_K + \sum_{E\in\cE_h(\Omega)}\langle\jump{\bphi_h\cdot\bs},\chi_1\rangle_E + \sum_{E\in\cE_h(\Gamma_{\mathrm{D}})}\Bigl\langle\bphi_h\cdot\bs+\frac{\partial p_{\mathrm{D}}}{\partial\bs},\chi_1\Bigr\rangle_E.
\end{align*}
These are bounded by the terms of $\Theta_{f,K}$ with $\bphi_h$ and $p_h$ (without the factor $c_z^2$), multiplied by $|\bzeta|_{1,\Omega}+|\chi|_{1,\Omega}\lesssim\|\bw\|_{\vdiv,\Omega}\le c_z\|\bw\|_{\bbV_2}$, where we used $\|\bw\|^2_{0,\Omega}\le\kappa_2\|\bkappa^{-1/2}\bw\|^2_{0,\Omega}$ and $\|\vdiv\bw\|^2_{0,\Omega} = (1+w_0)\,(1+w_0)^{-1}\|\vdiv\bw\|^2_{0,\Omega}$.

Summing all contributions proves the lemma.
\end{proof}

\begin{theorem}[reliability]\label{th:reliab}
Let $\xx_h$ be the Galerkin solution \eqref{eq:galerkin}. Then $\|\xx-\xx_h\|_{\bbX}\lesssim\beta^{-1}\Theta$, with a constant that does not depend on $h$ or on the physical parameters.
If instead $\xx_h$ is the MinRes solution \eqref{eq:minres}, then
\[\|\xx-\xx_h\|_{\bbX}\lesssim\beta^{-1}\bigl(\Theta + C_{\rm stab}\|\ee_h\|_{\bbY_h}\bigr),\qquad C_{\rm stab} := \sup_{\yy\in\bbX}\frac{\|{I^+_h}\yy\|_{\bbY_h}}{\|\yy\|_{\bbX}},\]
{where $I_h^+:\bbX\to\bbY_h$ is the operator of Lemma~\ref{lem:res-interp} constructed with polynomial degree $k+1$ instead of $k$ (see below).}
\end{theorem}
\begin{proof}
For the Galerkin solution, $\cR_h(I_h\yy)=0$, so $\cR_h(\yy) = \cR_h(\yy-I_h\yy)$, and we use \eqref{eq:res-error} and Lemma~\ref{lem:res-interp}. For the MinRes solution, {we use Lemma~\ref{lem:res-interp} with $I_h^+$, and $\cR_h(I^+_h\yy) = (\ee_h,I^+_h\yy)_{\bbY_h}$ by \eqref{eq:minres-1}, since $I^+_h\yy\in\bbY_h$.}
\end{proof}

{%
For the Galerkin solution, the reliability estimate follows from Galerkin orthogonality and the residual interpolation bound. For the MinRes solution, the continuous-error bound retains the factor $C_{\rm stab}$ multiplying $\|\ee_h\|_{\bbY_h}$. This factor measures the stability of {$I^+_h$} from the continuous weighted norm to the enriched discrete test norm.} {Here $I_h^+$ is defined as $I_h$ in the proof of Lemma~\ref{lem:res-interp}, with $\Pi_{k+1}$ instead of $\Pi^{\bu}_h$, $\Pi^{\bgamma}_h$, $\Pi^p_h$, and with the canonical interpolants onto the stress and flux spaces of $\bbY_h$ (the Scott--Zhang part is unchanged). The proof of Lemma~\ref{lem:res-interp} only uses that the interpolation errors are orthogonal to polynomials of degree $k$ (on elements and on edges), so it also holds for $I_h^+$. We now bound $C_{\rm stab}$ for each component. The stress, displacement and rotation components are robustly stable, because the Helmholtz-based stress interpolant is bounded in $\bbH(\bdiv,\Omega)$ and $\Pi_{k+1}$ is an $\rL^2$-orthogonal projection. For the pressure, for every $r\in\rH^1_{\mathrm{D}}(\Omega)$ we take $r_h=\Pi_{k+1}r$ in the infimum defining $\|\Pi_{k+1}q\|^+_{\bQ_3,h}$. Since $\vdiv\bw_h\in\rH^{p,+}_h$ for all $\bw_h\in\bH^{\bz,+}_h$,
\[\|\bkappa^{-1/2}\cG^+_h\Pi_{k+1}r\|_{0,\Omega} = \sup_{\bw_h\in\bH^{\bz,+}_h}\frac{(r,\vdiv\bw_h)}{\|\bkappa^{-1/2}\bw_h\|_{0,\Omega}} = \sup_{\bw_h\in\bH^{\bz,+}_h}\frac{-(\nabla r,\bw_h)}{\|\bkappa^{-1/2}\bw_h\|_{0,\Omega}}\le\|\bkappa^{1/2}\nabla r\|_{0,\Omega},\]
and hence $\|\Pi_{k+1}q\|^+_{\bQ_3,h}\le\|q\|_{\bQ_3}$, with constant one. For the flux, $\vdiv I^+_h\bw = \Pi_{k+1}\vdiv\bw$ and $\|I^+_h\bw\|_{0,\Omega}\lesssim\|\bw\|_{\vdiv,\Omega}\le c_z\|\bw\|_{\bbV_2}$, so that $\|I_h^+\bw\|_{\bbV_2}\lesssim(1+c_z^2/\kappa_1)^{1/2}\|\bw\|_{\bbV_2}$. Therefore,
\[C_{\rm stab}\lesssim\Bigl(1+\frac{\max\{\kappa_2,1+w_0\}}{\kappa_1}\Bigr)^{1/2},\]
This bound is of order one in the diffusion-dominated regime $\kappa_1\simeq\kappa_2\gtrsim1+w_0$. It is the only non-robust factor in the reliability bound for the MinRes solution, and it comes only from the flux interpolant. This interpolant must be compatible with the Helmholtz decomposition used in Lemma~\ref{lem:res-interp}.}

\subsubsection{Efficiency}
We use the bubble function technique \cite{verfurth2013}, see also \cite{carstensen1998posteriori,khan25}. Let $b_K$ be the cubic bubble on $K$, and for an edge $E$ shared by $K$ and $K'$ (or $E\subset\partial K\cap\partial\Omega$) let $b_E$ be the quadratic edge bubble supported in $\omega_E = K\cup K'$ (or $\omega_E=K$). For polynomials $v$ of a fixed degree on $K$ and $\varphi$ on $E$, and with a polynomial extension $L_E\varphi$ of $\varphi$ to $\omega_E$, there holds \cite[Section 3.6]{verfurth2013}
\begin{equation}\label{eq:bubbles}
\begin{gathered}
\|v\|^2_{0,K}\lesssim(v,b_Kv)_K,\qquad \|b_Kv\|_{0,K}\le\|v\|_{0,K},\qquad |b_Kv|_{1,K}\lesssim h_K^{-1}\|v\|_{0,K},\\
\|\varphi\|^2_{0,E}\lesssim\langle\varphi,b_E\varphi\rangle_E,\qquad \|b_EL_E\varphi\|_{0,\omega_E}\lesssim h_E^{1/2}\|\varphi\|_{0,E},\qquad |b_EL_E\varphi|_{1,\omega_E}\lesssim h_E^{-1/2}\|\varphi\|_{0,E}.
\end{gathered}
\end{equation}
We assume that $\bkappa$ and the data $\ff$, $g$, $\bu_{\mathrm{D}}$, $p_{\mathrm{D}}$ are piecewise polynomial; otherwise, the usual data oscillation terms have to be added. We also assume $h_K\le1$ (otherwise, $h_K^2$ is replaced by $\max\{1,h_K^2\}$ below). We write $\be_{\bsigma}:=\bsigma-\bsigma_h$, $\be_{\bz}:=\bz-\bz_h$, $\be_{\bu}:=\bu-\bu_h$, $\be_{\bgamma}:=\bgamma-\bgamma_h$, $e_p := p-p_h$, $\be_{\bzeta} := \be_{\bsigma}+\alpha e_p\bbI$, and $\cE_\omega(\bullet,\bullet)$ for the energy of Lemma~\ref{lem:a-props} restricted to a set $\omega$. Since the sum-space norm \eqref{eq:norm-p} is not local, we measure the errors locally with
\begin{align*}
E_{s,\omega}^2 &:= \frac{1}{2\mu}\Bigl(\|\be_{\bsigma}\|^2_{0,\omega}+\|\bdiv\be_{\bsigma}\|^2_{0,\omega}\Bigr) + \cE_\omega(\be_{\bsigma},e_p) + 2\mu\Bigl(\|\be_{\bu}\|^2_{0,\omega}+\|\be_{\bgamma}\|^2_{0,\omega}\Bigr),\\
E_{f,\omega}^2 &:= \|\bkappa^{-1/2}\be_{\bz}\|^2_{0,\omega}+\frac{1}{1+w_0}\|\vdiv\be_{\bz}\|^2_{0,\omega} + \cE_\omega(\be_{\bsigma},e_p) + (1+w_0)\|e_p\|^2_{0,\omega}.
\end{align*}

\begin{theorem}[efficiency]\label{th:effic}
For all $K\in\cT_h$, with hidden constants that depend only on shape regularity and $k$, we have 
\[\Theta_{s,K}\lesssim E_{s,\omega_K},\quad \Theta_{f,K}\lesssim C_{f,K}\,E_{f,\omega_K},\quad C_{f,K}^2 := 1+(1+w_0)\min\Bigl\{\frac{1}{w_0},\frac{h_K^2}{\kappa_1}\Bigr\} + \frac{c_z^2}{\kappa_1}+\frac{c_z^2}{1+w_0}.\]
Consequently, $\sum_K\Theta_{s,K}^2\lesssim\|\xx-\xx_h\|^2_{\bbX}$ with a robust constant, and $\sum_K\Theta_{f,K}^2\lesssim\max_KC_{f,K}^2\bigl(\|\xx-\xx_h\|^2_{\bbX}+(1+w_0)\|p-p_h\|^2_{0,\Omega}\bigr)$.
\end{theorem}
\begin{proof}
We use three facts. First, since $\cC^{-1}$ has the eigenvalues $(2\mu)^{-1}$ and $(2\mu+\rd\lambda)^{-1}\le(2\mu)^{-1}$, we have $2\mu\|\cC^{-1}\bxi\|^2_{0,\omega}\le(\cC^{-1}\bxi,\bxi)_\omega$, and hence $2\mu\|\cC^{-1}\be_{\bzeta}\|^2_{0,\omega}\le\cE_\omega(\be_{\bsigma},e_p)$ by \eqref{eq:e-identity}. Second, the exact solution satisfies $\bpsi:=\cC^{-1}\bzeta+\bgamma = \bnabla\bu$ and $\bphi:=\bkappa^{-1}\bz=-\nabla p$, so that
\[\bpsi_h-\bpsi = -\cC^{-1}\be_{\bzeta}-\be_{\bgamma},\qquad \bphi_h-\bphi = -\bkappa^{-1}\be_{\bz},\qquad \rot\bpsi = 0,\qquad \rot\bphi=0,\]
and $\bpsi\bs$ and $\bphi\cdot\bs$ have no jumps across interior edges. Third, $\ff+\bdiv\bsigma_h = -\bdiv\be_{\bsigma}$, $\bsigma_h-\bsigma_h^{\tt t} = (\be_{\bsigma})^{\tt t}-\be_{\bsigma}$, and $r_p = s_0e_p+\frac{\alpha}{2\mu+\rd\lambda}\tr\be_{\bzeta}+\vdiv\be_{\bz}$.

\emph{Solid part.} The first two terms of $\Theta_{s,K}^2$ are bounded by $\frac{1}{2\mu}(\|\bdiv\be_{\bsigma}\|^2_{0,K}+4\|\be_{\bsigma}\|^2_{0,K})$. Let $\bR_K := (\bpsi_h-\bnabla\bu_h)|_K$ and $\bv := b_K\bR_K$, which vanishes on $\partial K$. Since $\bpsi-\bnabla\bu=\mathbb{0}$, integration by parts gives
\[\|\bR_K\|^2_{0,K}\lesssim(\bR_K,\bv)_K = (\bpsi_h-\bpsi,\bv)_K + (\be_{\bu}\,,\bdiv\bv)_K\lesssim\bigl(\|\cC^{-1}\be_{\bzeta}\|_{0,K}+\|\be_{\bgamma}\|_{0,K}+h_K^{-1}\|\be_{\bu}\|_{0,K}\bigr)\|\bR_K\|_{0,K},\]
by \eqref{eq:bubbles}. Similarly, with $\chi := b_K\rot\bpsi_h$ and \eqref{eq:green-curl}, $\|\rot\bpsi_h\|^2_{0,K}\lesssim(\rot(\bpsi_h-\bpsi),\chi)_K = (\bpsi_h-\bpsi,\bcurl\chi)_K$, so that $h_K\|\rot\bpsi_h\|_{0,K}\lesssim\|\cC^{-1}\be_{\bzeta}\|_{0,K}+\|\be_{\bgamma}\|_{0,K}$. For an interior edge $E$, let $\bJ_E := \jump{\bpsi_h\bs}$ and $\bchi := b_EL_E\bJ_E$. By \eqref{eq:green-curl} on the two elements of $\omega_E$, and since $\jump{\bpsi\bs}=\cero$,
\[\|\bJ_E\|^2_{0,E}\lesssim\langle\bJ_E,\bchi\rangle_E = \sum_{K'\subset\omega_E}\Bigl((\rot(\bpsi_h-\bpsi),\bchi)_{K'}-(\bpsi_h-\bpsi,\bcurl\bchi)_{K'}\Bigr),\]
and \eqref{eq:bubbles} gives $h_E^{1/2}\|\bJ_E\|_{0,E}\lesssim\sum_{K'\subset\omega_E}\bigl(h_{K'}\|\rot\bpsi_h\|_{0,K'}+\|\bpsi_h-\bpsi\|_{0,K'}\bigr)$. For $E\subset\Gamma_{\mathrm{D}}$ the same argument, with $\bpsi\bs = \partial\bu_{\mathrm{D}}/\partial\bs$ on $E$, gives the same bound for $h_E^{1/2}\|\bpsi_h\bs-\partial_{\bs}\bu_{\mathrm{D}}\|_{0,E}$. For the last term, let $\varphi := \bu_{\mathrm{D}}-\bu_h$ on $E\subset\Gamma_{\mathrm{D}}\cap\partial K$, and let $\btau\in\bbP_{k+2}(K)$ be such that $\btau\bn = b_E L_E\varphi$ on $E$, $\btau\bn=\cero$ on the other edges of $K$, and $\|\btau\|_{0,K}+h_K\|\bdiv\btau\|_{0,K}\lesssim h_E^{1/2}\|\varphi\|_{0,E}$ (for instance, a scaled BDM edge function). Since $\bu=\bu_{\mathrm{D}}$ on $E$ and $\bpsi=\bnabla\bu$, integration by parts on $K$ gives
\[\|\varphi\|^2_{0,E}\lesssim\langle\varphi,\btau\bn\rangle_E = (\be_{\bu},\bdiv\btau)_K + (\bnabla\be_{\bu},\btau)_K = (\be_{\bu},\bdiv\btau)_K + (\bpsi-\bpsi_h,\btau)_K + (\bR_K,\btau)_K,\]
and therefore $h_E^{-1/2}\|\varphi\|_{0,E}\lesssim h_K^{-1}\|\be_{\bu}\|_{0,K}+\|\bpsi-\bpsi_h\|_{0,K}+\|\bR_K\|_{0,K}$. Multiplying all bounds by $2\mu h_K^2$ (or $2\mu h_E$), and using $2\mu\|\bpsi_h-\bpsi\|^2_{0,K}\le 2\cE_K(\be_{\bsigma},e_p)+2\cdot2\mu\|\be_{\bgamma}\|^2_{0,K}$ (first fact) and $h_K\le1$, we obtain $\Theta^2_{s,K}\lesssim E^2_{s,\omega_K}$. All factors $2\mu$ cancel, and no other parameter appears.

\emph{Fluid part.} By the third fact,
\[\Bigl\|s_0e_p+\frac{\alpha}{2\mu+\rd\lambda}\tr\be_{\bzeta}\Bigr\|^2_{0,K}\le 2s_0^2\|e_p\|^2_{0,K}+2\,\frac{\rd\alpha^2}{2\mu+\rd\lambda}\,\frac{1}{\rd(2\mu+\rd\lambda)}\|\tr\be_{\bzeta}\|^2_{0,K}\le 2w_0\,\cE_K(\be_{\bsigma},e_p),\]
because $s_0\le w_0$, $\frac{\rd\alpha^2}{2\mu+\rd\lambda}\le w_0$, and $\frac{1}{\rd(2\mu+\rd\lambda)}\|\tr\bxi\|^2_{0,K}\le(\cC^{-1}\bxi,\bxi)_K$. Since $\vartheta_Kw_0\le2$ and $\vartheta_K(1+w_0)\le 1+(1+w_0)\min\{w_0^{-1},h_K^2\kappa_1^{-1}\}$,
\[\vartheta_K\|r_p\|^2_{0,K}\le 8\,\cE_K(\be_{\bsigma},e_p) + 2\Bigl(1+(1+w_0)\min\Bigl\{\frac{1}{w_0},\frac{h_K^2}{\kappa_1}\Bigr\}\Bigr)\frac{1}{1+w_0}\|\vdiv\be_{\bz}\|^2_{0,K}.\]
The remaining terms are treated as in the solid part, with $(\bpsi_h,\bu_h,\bu_{\mathrm{D}})$ replaced by $(\bphi_h,-p_h,-p_{\mathrm{D}})$: with $\bR_K:=\bphi_h+\nabla p_h$ and $\bv:=b_K\bR_K$, $\|\bR_K\|^2_{0,K}\lesssim(\bphi_h-\bphi,\bv)_K-(e_p,\vdiv\bv)_K$, so that $h_K\|\bR_K\|_{0,K}\lesssim h_K\|\bkappa^{-1}\be_{\bz}\|_{0,K}+\|e_p\|_{0,K}$, and in the same way
\begin{gather*}
h_K\|\rot\bphi_h\|_{0,K}+h_E^{1/2}\|\jump{\bphi_h\cdot\bs}\|_{0,E}+h_E^{1/2}\|\bphi_h\cdot\bs+\partial_{\bs}p_{\mathrm{D}}\|_{0,E}\lesssim\|\bkappa^{-1}\be_{\bz}\|_{0,\omega_E},\\
h_E^{1/2}\|p_{\mathrm{D}}-p_h\|_{0,E}\lesssim\|e_p\|_{0,K}+h_K\|\bkappa^{-1}\be_{\bz}\|_{0,K}.
\end{gather*}
Finally, $\|\bkappa^{-1}\be_{\bz}\|^2_{0,\omega}\le\kappa_1^{-1}\|\bkappa^{-1/2}\be_{\bz}\|^2_{0,\omega}$ and $c_z^2\|e_p\|^2_{0,\omega} = \frac{c_z^2}{1+w_0}(1+w_0)\|e_p\|^2_{0,\omega}$. Multiplying by $c_z^2$ and adding the bound for $\vartheta_K\|r_p\|^2_{0,K}$ gives $\Theta_{f,K}^2\lesssim C_{f,K}^2E_{f,\omega_K}^2$.

\emph{Global bounds.} Each element belongs to a bounded number of patches $\omega_K$, so $\sum_KE_{s,\omega_K}^2\lesssim E_{s,\Omega}^2$ and $\sum_KE_{f,\omega_K}^2\lesssim E_{f,\Omega}^2$. By \eqref{eq:a-bounds} and Lemma~\ref{lem:sum-norm}(iii), $\cE_\Omega(\be_{\bsigma},e_p)\le 2\|\be_{\bsigma}\|^2_{\bbV_1}+4\|e_p\|^2_{\bQ_3}$, so $E_{s,\Omega}^2\lesssim\|\xx-\xx_h\|^2_{\bbX}$ and $E_{f,\Omega}^2\lesssim\|\xx-\xx_h\|^2_{\bbX}+(1+w_0)\|e_p\|^2_{0,\Omega}$.
\end{proof}

For the Galerkin solution, the estimator is reliable with robust constants. Its solid part is also efficient with robust constants in the norm $\|\bullet\|_{\bbX}$. For the fluid part there are two differences. First, the pressure error appears in the norm $(1+w_0)^{1/2}\|\bullet\|_{0,\Omega}$, which is stronger than the sum-space norm \eqref{eq:norm-p}; this is unavoidable for an estimator built from local $\rL^2$ quantities, since the sum-space norm is not local. Second, $C_{f,K}$ is of order one only when $\kappa_1\simeq\kappa_2\gtrsim h_K^2$ and $w_0\lesssim1$, which is the diffusion-dominated regime. In the regime $\kappa\ll h_K^2$ (low permeability) the factor $c_z^2/\kappa_1$ becomes large. This is the same loss of robustness as for residual estimators of reaction--diffusion problems in mixed form, and it comes from the fact that the residual of Darcy's law is measured in a negative norm, which is approximated by $h_K$-weighted $\rL^2$ norms. A fully robust residual estimator would need weights of the type $\min\{h_K^2/\kappa,(1+w_0)^{-1}\}$ in front of the Darcy residual terms, as in \cite{verfurth1998robust}. {%
This motivates examining the effectiveness of the MinRes indicator alongside the residual estimator in the numerical examples.}

For $\rd=3$ the same approach works with the Helmholtz decomposition of $\bH_{\mathrm{N}}(\vdiv)$ in terms of $\bH^1$ and $\bcurl\bH^1$, and the curl terms become tangential jumps of $\bpsi_h\times\bn$ and $\bphi_h\times\bn$, see \cite{alvarez2016,khan25}.

\subsection{Comparison of the two error estimators}\label{sec:compare}
We compare the residual estimator $\Theta$ of Section~\ref{sec:resest} and the MinRes indicator $\|\ee_h\|_{\bbY_h}$ of Section~\ref{sec:minres}. {%
For the Galerkin solution, the residual estimator $\Theta$ bounds the continuous dual residual under the hypotheses of Theorem~\ref{th:reliab}. The MinRes indicator $\|\ee_h\|_{\bbY_h}$ is the dual norm of the residual restricted to the enriched test space $\bbY_h$, computed by solving the corresponding Riesz problem.}

The MinRes indicator can also be used for the Galerkin solution $\xx_h^G$: let $\ee_h^G\in\bbY_h$ be the Riesz representative of $\cR_h^G := \ell-\cA(\xx_h^G,\bullet)$ restricted to $\bbY_h$. {%
The continuous-error estimate based on the enriched residual indicator and the enriched Galerkin error in Lemma~\ref{lem:minres-abstract}(iv) is conditional on the inf-sup and test-projection bounds stated there. The numerical experiments below compare the effectivities of $\Theta$ and the enriched residual indicator for both discrete solutions.}

Table~\ref{table:compare} summarises the main properties of the two estimators. {%
The residual estimator is local and explicit. Its fluid efficiency bound depends on the physical parameters as specified in Theorem~\ref{th:effic}. The enriched residual indicator requires a global Riesz solve on $\bbY_h$, which is part of the MinRes computation.}

\begin{table}[t]
\centering
\caption{Comparison of the residual estimator $\Theta$ and the MinRes indicator $\|\ee_h\|_{\bbY_h}$.}\label{table:compare}
\small
\renewcommand{\arraystretch}{1.2}
\begin{tabular}{@{}>{\raggedright\arraybackslash}p{3.0cm}>{\raggedright\arraybackslash\linespread{1.2}\selectfont}p{5.5cm}>{\raggedright\arraybackslash\linespread{1.2}\selectfont}p{5.5cm}@{}}
\toprule
 & Residual estimator $\Theta$ & MinRes indicator $\|\ee_h\|_{\bbY_h}$\\ \midrule
Reliability & robust, no extra term (Thm.~\ref{th:reliab}) & {conditional, up to $C_{\cA}\|\xx-\xx_h^+\|_{\bbX}$ and a bound for $\Pi_+$ (Lemma~\ref{lem:minres-abstract}(iv)); $\Theta+C_{\rm stab}\|\ee_h\|_{\bbY_h}$ is reliable, but not
parameter-robust in general (Thm.~\ref{th:reliab})} \\
\addlinespace[0.6em]
Efficiency & solid part robust; fluid part depends on $h_K^2/\kappa_1$, $w_0$, $\kappa_2/\kappa_1$, with the pressure in $(1+w_0)^{1/2}\rL^2$ (Thm.~\ref{th:effic}) & {robust with respect to the extended discrete error, up to the enriched interpolation error $\|\bz-\Pi^{\bz,+}_h\bz\|_{\bbV_2}$ (Remark~\ref{rem:minres-eff})} \\
\addlinespace[0.6em]
Assumptions & $\rd=2$ (or 3D Helmholtz), convex $B\supseteq\Omega$, $\bu_{\mathrm{D}},p_{\mathrm{D}}\in\rH^1(\Gamma_{\mathrm{D}})$ & Galerkin stability of $\bbY_h$ {(Thm.~\ref{th:robust-stab-h} with degree $k+1$)} \\
\addlinespace[0.6em]
Data oscillation & appears in efficiency & not needed\\
\addlinespace[0.6em]
Cost & explicit, local & global solve on $\bbY_h$ (but this is part of the MinRes solve)\\
\addlinespace[0.6em]
Locality & elementwise by definition & sum of $\eta_K^2$, \eqref{eq:minres-indicator}\\
\addlinespace[0.6em]
Applies to & any $\xx_h\in\bbX_h$; Galerkin orthogonality needed for the bound without $\ee_h$ & any $\xx_h\in\bbX_h$ (using $\bbY_h$-Riesz representative)\\
\bottomrule
\end{tabular}
\end{table}

For the MinRes solution, Theorem~\ref{th:reliab} shows that
$\Theta+C_{\rm stab}\|\ee_h\|_{\bbY_h}$ is a reliable estimator,
without the saturation assumption. The factor $C_{\rm stab}$ is not
parameter-robust in general. Combining both terms is therefore a
natural choice when an upper-bound estimator for the MinRes solution
is needed, with the parameter dependence described in
Theorem~\ref{th:reliab}. {We compare the effectivity indices of both estimators in the L-shaped domain example of Section~\ref{sec:lshape}.}


\section{Numerical experiments}\label{sec:results}
\paragraph{Implementation.} All methods are implemented in the Julia package \texttt{GridapBiotMINRES}, based on the finite element library Gridap \cite{Badia2020} and on GridapSolvers for the iterative solvers. The tensor-valued stress space (row-wise $\mathbf{BDM}_{k+1}$) is built as a Cartesian product of $\rd$ copies of the vector BDM element (\texttt{CartProdRefFE}). Boundary conditions that fix only one component of the traction $\bsigma\bn$ (needed for roller conditions in Section~\ref{sec:mandel}) are imposed column-wise. All systems are assembled block by block, with the ordering $(\bsigma,\bz,\bu,\bgamma,p)$ of Section~\ref{sec:model}. Direct solves use MUMPS. In the iterative solves we use the MINRES method, applied to the symmetric form $\cA_{\rm s}$ (Galerkin) or to the symmetric MinRes system \eqref{eq:minres}. The preconditioners are the block-diagonal Riesz maps of Section~\ref{sec:prec}, with the following spectrally equivalent choices: the stress block is the Gram operator of $(\cC^{-1}\btau,\btau)+(2\mu)^{-1}\|\bdiv\btau\|^2_{0,\Omega}$, the rotation block is the Gram operator of $\mu\|\eeta\|^2_{0,\Omega}$, and the pressure block is applied as $M^{-1}+N^{-1}$, with the interior penalty form $j_h$ of Remark~\ref{rem:dg-norm} (with penalty parameter $4$) in $N$. These choices gave the smallest iteration counts in a comparison of several equivalent scalings (all of them robust). All diagonal blocks are inverted exactly, as in Lemma~\ref{th:prec}. The stopping criterion is a reduction of the preconditioned residual by $10^{-6}$; with the tolerance $10^{-10}$ the number of iterations is about $1.6$ times larger. In the MinRes system, the blocks of $G_{\bbY}$ are the Gram operators of the test inner product, which is part of the method. Errors are measured in the weighted norm $\|\bullet\|_{\bbX}$. For the pressure norm \eqref{eq:norm-p}, the infimum is computed over continuous piecewise polynomials of degree $k+2$ on the same mesh, which gives an upper bound.

\subsection{Convergence and robustness of the Galerkin method}\label{sec:conv-galerkin}
We take $\Omega=(0,1)^2$, $\Gamma_{\mathrm{N}} = \{x=1\}\cup\{y=1\}$ and $\Gamma_{\mathrm{D}} = \{x=0\}\cup\{y=0\}$, and the manufactured solution
\[\bu = \begin{pmatrix} \tfrac{1}{10}\sin^2(\pi x)\sin(2\pi y) + \epsilon\sin(\pi x)\cos(\pi y)\\ -\tfrac{1}{10}\sin(2\pi x)\sin^2(\pi y) + \epsilon\,xy\end{pmatrix},\qquad p = \cos(\pi x)\sin(\pi y) + xy,\qquad \epsilon = \frac{1}{1+\lambda}.\]
The first part of $\bu$ is divergence free, so that $\vdiv\bu = O(1/\lambda)$ and the stress stays bounded when $\lambda\to\infty$. All other fields ($\bsigma$, $\bz$, $\bgamma$, $\ff$, $g$ and the non-homogeneous data on $\Gamma_{\mathrm{D}}$ and $\Gamma_{\mathrm{N}}$) are computed from $\bu$ and $p$. We consider four parameter regimes, which cover the limits discussed in the introduction:
\begin{center}\small
\begin{tabular}{@{}lccccc@{}}\toprule
 & $\mu$ & $\lambda$ & $\alpha$ & $s_0$ & $\kappa$\\\midrule
R1 (reference) & $1$ & $1$ & $1$ & $1$ & $1$\\
R2 (nearly incompressible, $s_0=0$) & $1$ & $10^6$ & $1$ & $0$ & $1$\\
R3 (low permeability, $s_0=0$) & $1$ & $1$ & $1$ & $0$ & $10^{-8}$\\
R4 (stiff, low storage, low permeability) & $10^4$ & $10^5$ & $1$ & $10^{-6}$ & $10^{-4}$\\\bottomrule
\end{tabular}
\end{center}
Tables~\ref{table:galerkin-k0} and \ref{table:galerkin-k1} show the errors, experimental rates, and number of preconditioned MINRES iterations for $ k=0$ and $ k=1$. {The total error reported in these tables converges at
approximately order $h^{k+1}$ in the tested regimes.} In regime R3, the flux error is very small (since $\bz=-\kappa\nabla p$) and shows pre-asymptotic super-convergence. The number of iterations stays between 22 and 63 for all meshes and all regimes. It grows only mildly under refinement, or not at all, and remains uniformly bounded across the tested regimes, although the parameters vary by up to eight orders of magnitude.  The tables also show the discrete pressure error $e_h(p) = \|\Pi^p_hp-p_h\|_{\bQ_3,h}$, computed with the Riesz map of the discrete pressure norm, that is, $e_h(p)^2 = \boldsymbol{e}^{\tt t}G_P\boldsymbol{e}$ for the coefficient vector $\boldsymbol{e}$ of $\Pi^p_hp-p_h$, with $G_P$ as in \eqref{eq:parallel-sum} (evaluated as $\boldsymbol{e}^{\tt t}M\boldsymbol{e}-(M\boldsymbol{e})^{\tt t}(M+N)^{-1}M\boldsymbol{e}$). For $k=0$, the observed rate is approximately $h^2$ in all four
tested regimes, consistently with the pressure supercloseness phenomenon for mixed methods \cite{boffi13}. {Note that $e_h(p)$ is the discrete pressure component of the extended error $E^G_h$ of Theorem~\ref{th:rates}. Table~\ref{table:galerkin-k0} also shows that $E^G_h$  converges with order $h$ in all four regimes, as predicted by Theorem~\ref{th:rates}. Its values are very similar in regimes R1--R3, although $\kappa$ and $\lambda$ change by eight orders of magnitude. The values in R4 are larger because $\mu=10^4$ appears in the weights of the stress and displacement norms. In this example $g\notin\rP_0$, so the oscillation term $\osc_{\vdiv}(g)$ is not zero, but it converges with the same order as the other terms.} In the remaining tables, we show only $e(p)$. These results are consistent with Theorem~\ref{th:robust-stab-h} and with the parameter robustness of the Riesz-map preconditioner.

\newcommand{\convheaderfull}{DoF & $h$ & $e(\bsigma)$ & rate & $e(\bz)$ & rate & $e(\bu)$ & rate & $e(\bgamma)$ & rate & $e(p)$ & rate & $\|\xx-\xx_h\|_{\bbX}$ & rate & $e_h(p)$ & rate & {$E^G_h$} & rate & its\\}
\newcommand{\convheader}{DoF & $h$ & $e(\bsigma)$ & rate & $e(\bz)$ & rate & $e(\bu)$ & rate & $e(\bgamma)$ & rate & $e(p)$ & rate & $\|\xx-\xx_h\|_{\bbX}$ & rate & its\\}
\begin{table}[t]
\centering\scriptsize\setlength{\tabcolsep}{1.1pt}
\caption{Galerkin method with $k=0$: errors in the weighted norms ($e(\bsigma) = \|\bsigma-\bsigma_h\|_{\bbV_1}$, $e(\bz)=\|\bz-\bz_h\|_{\bbV_2}$, $e(\bu)=\|\bu-\bu_h\|_{\bQ_1}$, $e(\bgamma)=\|\bgamma-\bgamma_h\|_{\bQ_2}$, $e(p)=\|p-p_h\|_{\bQ_3}$, $e_h(p) = \|\Pi^p_hp-p_h\|_{\bQ_3,h}${, and the extended discrete error $E^G_h$ of Theorem~\ref{th:rates}}), rates, and number of iterations of the preconditioned MINRES method.}\label{table:galerkin-k0}
\begin{tabular}{@{}rcccccccccccccccccc@{}}\toprule
\convheaderfull\midrule
\multicolumn{19}{@{}l}{R1 (reference)}\\
    416 & 0.354 & 2.46e+00 &   -   & 1.61e+00 &   -   & 1.21e-01 &   -   & 4.02e-01 &   -   & 2.00e-01 &   -   & 2.98e+00 &   -   & 3.37e-02 &   -   & 2.98e+00 &   -   & 31 \\
   1664 & 0.177 & 1.26e+00 & 0.97 & 8.14e-01 & 0.99 & 5.85e-02 & 1.05 & 1.95e-01 & 1.05 & 1.01e-01 & 0.99 & 1.51e+00 & 0.98 & 9.38e-03 & 1.84 & 1.52e+00 & 0.97 & 34 \\
   6656 & 0.088 & 6.32e-01 & 0.99 & 4.08e-01 & 1.00 & 2.88e-02 & 1.02 & 9.58e-02 & 1.02 & 5.06e-02 & 1.00 & 7.60e-01 & 0.99 & 2.41e-03 & 1.96 & 7.61e-01 & 0.99 & 35 \\
  26624 & 0.044 & 3.16e-01 & 1.00 & 2.04e-01 & 1.00 & 1.43e-02 & 1.01 & 4.76e-02 & 1.01 & 2.53e-02 & 1.00 & 3.81e-01 & 1.00 & 6.09e-04 & 1.99 & 3.80e-01 & 1.00 & 35 \\
 106496 & 0.022 & 1.58e-01 & 1.00 & 1.02e-01 & 1.00 & 7.16e-03 & 1.00 & 2.38e-02 & 1.00 & 1.26e-02 & 1.00 & 1.90e-01 & 1.00 & 1.52e-04 & 2.00 & 1.90e-01 & 1.00 & 36 \\
\midrule
\multicolumn{19}{@{}l}{R2 (nearly incompressible)}\\
    416 & 0.354 & 1.70e+00 &   -   & 2.54e+00 &   -   & 4.17e-02 &   -   & 2.09e-01 &   -   & 1.27e-01 &   -   & 3.07e+00 &   -   & 2.25e-02 &   -   & 3.07e+00 &   -   & 23 \\
   1664 & 0.177 & 8.74e-01 & 0.96 & 1.29e+00 & 0.98 & 1.96e-02 & 1.09 & 1.03e-01 & 1.02 & 6.39e-02 & 0.99 & 1.56e+00 & 0.98 & 6.26e-03 & 1.85 & 1.56e+00 & 0.97 & 24 \\
   6656 & 0.088 & 4.40e-01 & 0.99 & 6.45e-01 & 1.00 & 9.42e-03 & 1.06 & 5.08e-02 & 1.02 & 3.20e-02 & 1.00 & 7.83e-01 & 0.99 & 1.61e-03 & 1.96 & 7.83e-01 & 0.99 & 24 \\
  26624 & 0.044 & 2.20e-01 & 1.00 & 3.23e-01 & 1.00 & 4.65e-03 & 1.02 & 2.52e-02 & 1.01 & 1.60e-02 & 1.00 & 3.92e-01 & 1.00 & 4.06e-04 & 1.99 & 3.92e-01 & 1.00 & 24 \\
 106496 & 0.022 & 1.10e-01 & 1.00 & 1.61e-01 & 1.00 & 2.32e-03 & 1.00 & 1.26e-02 & 1.00 & 8.00e-03 & 1.00 & 1.96e-01 & 1.00 & 1.02e-04 & 2.00 & 1.96e-01 & 1.00 & 22 \\
\midrule
\multicolumn{19}{@{}l}{R3 (low permeability)}\\
    416 & 0.354 & 2.46e+00 &   -   & 1.70e-04 &   -   & 1.19e-01 &   -   & 3.95e-01 &   -   & 1.66e-01 &   -   & 2.50e+00 &   -   & 8.85e-02 &   -   & 2.50e+00 &   -   & 50 \\
   1664 & 0.177 & 1.26e+00 & 0.97 & 7.13e-05 & 1.26 & 5.82e-02 & 1.03 & 1.93e-01 & 1.03 & 7.67e-02 & 1.11 & 1.28e+00 & 0.97 & 2.47e-02 & 1.84 & 1.28e+00 & 0.97 & 57 \\
   6656 & 0.088 & 6.32e-01 & 0.99 & 2.73e-05 & 1.39 & 2.88e-02 & 1.02 & 9.55e-02 & 1.02 & 3.83e-02 & 1.00 & 6.41e-01 & 0.99 & 6.36e-03 & 1.96 & 6.41e-01 & 0.99 & 60 \\
  26624 & 0.044 & 3.16e-01 & 1.00 & 1.14e-05 & 1.26 & 1.43e-02 & 1.00 & 4.76e-02 & 1.01 & 1.94e-02 & 0.99 & 3.21e-01 & 1.00 & 1.61e-03 & 1.98 & 3.20e-01 & 1.00 & 62 \\
 106496 & 0.022 & 1.58e-01 & 1.00 & 5.79e-06 & 0.97 & 7.16e-03 & 1.00 & 2.38e-02 & 1.00 & 9.74e-03 & 0.99 & 1.60e-01 & 1.00 & 4.09e-04 & 1.98 & 1.60e-01 & 1.00 & 63 \\
\midrule
\multicolumn{19}{@{}l}{R4 (stiff, low storage)}\\
    416 & 0.354 & 1.09e+02 &   -   & 3.70e-02 &   -   & 4.20e+00 &   -   & 2.12e+01 &   -   & 1.38e-01 &   -   & 1.12e+02 &   -   & 2.78e-02 &   -   & 1.11e+02 &   -   & 42 \\
   1664 & 0.177 & 5.73e+01 & 0.93 & 1.16e-02 & 1.67 & 1.96e+00 & 1.10 & 1.04e+01 & 1.03 & 4.96e-02 & 1.48 & 5.83e+01 & 0.94 & 9.87e-03 & 1.50 & 5.83e+01 & 0.93 & 43 \\
   6656 & 0.088 & 2.90e+01 & 0.98 & 3.15e-03 & 1.88 & 9.43e-01 & 1.06 & 5.09e+00 & 1.03 & 2.89e-02 & 0.78 & 2.94e+01 & 0.98 & 2.80e-03 & 1.82 & 2.95e+01 & 0.98 & 46 \\
  26624 & 0.044 & 1.45e+01 & 1.00 & 8.11e-04 & 1.96 & 4.65e-01 & 1.02 & 2.53e+00 & 1.01 & 1.56e-02 & 0.89 & 1.48e+01 & 1.00 & 7.29e-04 & 1.94 & 1.47e+01 & 1.00 & 45 \\
 106496 & 0.022 & 7.27e+00 & 1.00 & 2.05e-04 & 1.98 & 2.32e-01 & 1.01 & 1.26e+00 & 1.00 & 7.94e-03 & 0.97 & 7.39e+00 & 1.00 & 1.85e-04 & 1.98 & 7.38e+00 & 1.00 & 45 \\
\bottomrule
\end{tabular}
\end{table}

\begin{table}[t]
\centering\scriptsize\setlength{\tabcolsep}{2.6pt}
\caption{Galerkin method with $k=1$. Same quantities as in Table~\ref{table:galerkin-k0}, except $e_h(p)$.}\label{table:galerkin-k1}
\begin{tabular}{@{}rccccccccccccccc@{}}\toprule
\convheader\midrule
\multicolumn{15}{@{}l}{R1 (reference)}\\
   1104 & 0.354 & 4.70e-01 &   -   & 2.44e-01 &   -   & 1.94e-02 &   -   & 7.53e-02 &   -   & 3.11e-02 &   -   & 5.36e-01 &   -   & 34 \\
   4416 & 0.177 & 1.22e-01 & 1.95 & 6.18e-02 & 1.98 & 4.92e-03 & 1.98 & 1.95e-02 & 1.95 & 7.90e-03 & 1.98 & 1.38e-01 & 1.96 & 35 \\
  17664 & 0.088 & 3.07e-02 & 1.99 & 1.55e-02 & 1.99 & 1.24e-03 & 1.99 & 4.94e-03 & 1.98 & 1.98e-03 & 1.99 & 3.48e-02 & 1.99 & 36 \\
  70656 & 0.044 & 7.69e-03 & 2.00 & 3.88e-03 & 2.00 & 3.10e-04 & 2.00 & 1.24e-03 & 1.99 & 4.96e-04 & 2.00 & 8.72e-03 & 2.00 & 36 \\
\midrule
\multicolumn{15}{@{}l}{R2 (nearly incompressible)}\\
   1104 & 0.354 & 3.67e-01 &   -   & 3.85e-01 &   -   & 9.03e-03 &   -   & 5.24e-02 &   -   & 1.97e-02 &   -   & 5.35e-01 &   -   & 25 \\
   4416 & 0.177 & 9.62e-02 & 1.93 & 9.77e-02 & 1.98 & 2.32e-03 & 1.96 & 1.37e-02 & 1.94 & 5.00e-03 & 1.98 & 1.38e-01 & 1.96 & 25 \\
  17664 & 0.088 & 2.43e-02 & 1.98 & 2.45e-02 & 1.99 & 5.87e-04 & 1.98 & 3.49e-03 & 1.97 & 1.25e-03 & 1.99 & 3.47e-02 & 1.99 & 23 \\
  70656 & 0.044 & 6.10e-03 & 2.00 & 6.14e-03 & 2.00 & 1.47e-04 & 2.00 & 8.79e-04 & 1.99 & 3.14e-04 & 2.00 & 8.70e-03 & 2.00 & 23 \\
\midrule
\multicolumn{15}{@{}l}{R3 (low permeability)}\\
   1104 & 0.354 & 4.70e-01 &   -   & 4.04e-05 &   -   & 1.94e-02 &   -   & 7.47e-02 &   -   & 2.08e-02 &   -   & 4.77e-01 &   -   & 57 \\
   4416 & 0.177 & 1.22e-01 & 1.95 & 1.90e-05 & 1.09 & 4.92e-03 & 1.98 & 1.93e-02 & 1.95 & 4.95e-03 & 2.07 & 1.23e-01 & 1.95 & 60 \\
  17664 & 0.088 & 3.07e-02 & 1.99 & 9.46e-06 & 1.01 & 1.24e-03 & 1.99 & 4.91e-03 & 1.98 & 1.23e-03 & 2.01 & 3.11e-02 & 1.99 & 62 \\
  70656 & 0.044 & 7.69e-03 & 2.00 & 4.69e-06 & 1.01 & 3.10e-04 & 2.00 & 1.23e-03 & 1.99 & 3.05e-04 & 2.01 & 7.80e-03 & 2.00 & 63 \\
\midrule
\multicolumn{15}{@{}l}{R4 (stiff, low storage)}\\
   1104 & 0.354 & 3.07e+01 &   -   & 3.68e-03 &   -   & 9.03e-01 &   -   & 5.24e+00 &   -   & 1.49e-02 &   -   & 3.11e+01 &   -   & 45 \\
   4416 & 0.177 & 8.13e+00 & 1.92 & 3.94e-04 & 3.22 & 2.32e-01 & 1.96 & 1.37e+00 & 1.93 & 3.66e-03 & 2.03 & 8.25e+00 & 1.92 & 43 \\
  17664 & 0.088 & 2.06e+00 & 1.98 & 5.85e-05 & 2.75 & 5.87e-02 & 1.98 & 3.50e-01 & 1.97 & 1.07e-03 & 1.77 & 2.09e+00 & 1.98 & 37 \\
  70656 & 0.044 & 5.18e-01 & 1.99 & 1.18e-05 & 2.31 & 1.47e-02 & 2.00 & 8.81e-02 & 1.99 & 2.98e-04 & 1.85 & 5.25e-01 & 1.99 & 35 \\
\bottomrule
\end{tabular}
\end{table}

\subsection{Convergence of the MinRes method}\label{sec:conv-minres}
We use the same manufactured solution and regimes, with the trial space $\bbX_h$ of degree $k=0$ and the test space $\bbY_h$ of degree $1$. Table~\ref{table:minres-k0} shows the errors of the MinRes solution, the residual indicator $\|\ee_h\|_{\bbY_h}$, its effectivity index $\|\ee_h\|_{\bbY_h}/\|\xx-\xx_h\|_{\bbX}$, and the number of MINRES iterations for the MinRes saddle-point system with the preconditioner $\mathrm{diag}(G_{\bbY}^{-1},R_{\bbX}^{-1})$. The DoF column counts only the trial unknowns. {The MinRes errors converge at approximately first order and are close to those of the Galerkin solution. The effectivity index of $\|\ee_h\|_{\bbY_h}$ is close to one and almost constant across the tested regimes.} The number of MINRES iterations for the MinRes system stays between $49$ and $105$; it grows mildly under refinement in regimes R1 and R3, it is constant in regime R2, and it decreases in regime R4, and it changes by about a factor of two between regimes whose parameters differ by up to eight orders of magnitude.

\begin{table}[t]
\centering\scriptsize\setlength{\tabcolsep}{1.9pt}
\caption{MinRes method with $\bbX_h$ of degree $0$ and $\bbY_h$ of degree $1$: errors in the weighted norms, rates, residual indicator $\|\ee_h\|_{\bbY_h}$, effectivity index, and preconditioned MINRES iterations.}\label{table:minres-k0}
\begin{tabular}{@{}rccccccccccccccccccc@{}}\toprule
DoF & $h$ & $e(\bsigma)$ & rate & $e(\bz)$ & rate & $e(\bu)$ & rate & $e(\bgamma)$ & rate & $e(p)$ & rate & $\|\xx-\xx_h\|_{\bbX}$ & rate & $\|\ee_h\|_{\bbY_h}$ & rate & eff & its\\\midrule
\multicolumn{18}{@{}l}{R1 (reference)}\\
    416 & 0.354 & 2.58e+00 &   -   & 1.61e+00 &   -   & 1.88e-01 &   -   & 1.19e+00 &   -   & 2.00e-01 &   -   & 3.28e+00 &   -   & 2.90e+00 &   -   & 0.88 & 63 \\
   1664 & 0.177 & 1.31e+00 & 0.98 & 8.15e-01 & 0.99 & 7.74e-02 & 1.28 & 4.72e-01 & 1.33 & 1.01e-01 & 0.98 & 1.62e+00 & 1.02 & 1.50e+00 & 0.95 & 0.93 & 73 \\
   6656 & 0.088 & 6.54e-01 & 1.00 & 4.08e-01 & 1.00 & 3.23e-02 & 1.26 & 1.68e-01 & 1.49 & 5.05e-02 & 1.00 & 7.92e-01 & 1.03 & 7.56e-01 & 0.99 & 0.95 & 81 \\
  26624 & 0.044 & 3.27e-01 & 1.00 & 2.04e-01 & 1.00 & 1.49e-02 & 1.12 & 6.27e-02 & 1.42 & 2.53e-02 & 1.00 & 3.92e-01 & 1.02 & 3.79e-01 & 1.00 & 0.97 & 85 \\
\midrule
\multicolumn{18}{@{}l}{R2 (nearly incompressible)}\\
    416 & 0.354 & 1.70e+00 &   -   & 2.54e+00 &   -   & 4.35e-02 &   -   & 2.27e-01 &   -   & 1.27e-01 &   -   & 3.07e+00 &   -   & 3.01e+00 &   -   & 0.98 & 51 \\
   1664 & 0.177 & 8.73e-01 & 0.96 & 1.29e+00 & 0.98 & 2.00e-02 & 1.12 & 1.07e-01 & 1.08 & 6.39e-02 & 0.99 & 1.56e+00 & 0.98 & 1.55e+00 & 0.96 & 0.99 & 51 \\
   6656 & 0.088 & 4.39e-01 & 0.99 & 6.45e-01 & 1.00 & 9.47e-03 & 1.08 & 5.14e-02 & 1.06 & 3.20e-02 & 1.00 & 7.83e-01 & 0.99 & 7.80e-01 & 0.99 & 1.00 & 51 \\
  26624 & 0.044 & 2.20e-01 & 1.00 & 3.23e-01 & 1.00 & 4.66e-03 & 1.02 & 2.53e-02 & 1.02 & 1.60e-02 & 1.00 & 3.92e-01 & 1.00 & 3.91e-01 & 1.00 & 1.00 & 49 \\
\midrule
\multicolumn{18}{@{}l}{R3 (low permeability)}\\
    416 & 0.354 & 2.46e+00 &   -   & 1.57e-04 &   -   & 1.24e-01 &   -   & 4.46e-01 &   -   & 1.58e-01 &   -   & 2.51e+00 &   -   & 2.40e+00 &   -   & 0.96 & 81 \\
   1664 & 0.177 & 1.25e+00 & 0.97 & 7.87e-05 & 1.00 & 5.93e-02 & 1.06 & 2.07e-01 & 1.11 & 7.66e-02 & 1.04 & 1.28e+00 & 0.98 & 1.25e+00 & 0.95 & 0.98 & 93 \\
   6656 & 0.088 & 6.30e-01 & 0.99 & 3.39e-05 & 1.21 & 2.89e-02 & 1.04 & 9.79e-02 & 1.08 & 3.83e-02 & 1.00 & 6.40e-01 & 1.00 & 6.29e-01 & 0.99 & 0.98 & 101 \\
  26624 & 0.044 & 3.15e-01 & 1.00 & 1.68e-05 & 1.02 & 1.44e-02 & 1.01 & 4.79e-02 & 1.03 & 1.94e-02 & 0.99 & 3.20e-01 & 1.00 & 3.15e-01 & 1.00 & 0.99 & 105 \\
\midrule
\multicolumn{18}{@{}l}{R4 (stiff, low storage)}\\
    416 & 0.354 & 1.09e+02 &   -   & 4.11e-02 &   -   & 4.40e+00 &   -   & 2.32e+01 &   -   & 8.36e-02 &   -   & 1.12e+02 &   -   & 1.04e+02 &   -   & 0.93 & 85 \\
   1664 & 0.177 & 5.71e+01 & 0.94 & 1.49e-02 & 1.46 & 2.01e+00 & 1.13 & 1.09e+01 & 1.09 & 3.95e-02 & 1.08 & 5.82e+01 & 0.94 & 5.64e+01 & 0.88 & 0.97 & 91 \\
   6656 & 0.088 & 2.89e+01 & 0.98 & 6.13e-03 & 1.28 & 9.50e-01 & 1.08 & 5.16e+00 & 1.08 & 2.28e-02 & 0.79 & 2.94e+01 & 0.99 & 2.88e+01 & 0.97 & 0.98 & 83 \\
  26624 & 0.044 & 1.45e+01 & 1.00 & 2.90e-03 & 1.08 & 4.66e-01 & 1.03 & 2.53e+00 & 1.03 & 1.38e-02 & 0.73 & 1.47e+01 & 1.00 & 1.45e+01 & 0.99 & 0.98 & 69 \\
\bottomrule
\end{tabular}
\end{table}

\subsection{Adaptive refinement on an L-shaped domain: residual versus MinRes estimators}\label{sec:lshape}
Let $\Omega = (-1,1)^2\setminus[0,1)\times(-1,0]$, with $\Gamma_{\mathrm{N}} = \{y=1\}\cup\{x=-1\}$ and $\Gamma_{\mathrm{D}}$ the rest of the boundary, which contains the re-entrant corner. We take the singular pressure $p = r^{2/3}\sin(2\theta/3)$ (harmonic, and zero on the two edges at the corner) and the smooth displacement $\bu = \frac{1}{10}(\sin(\pi x)\cos(\pi y),\,-\cos(\pi x)\sin(\pi y)+\frac12 xy)$. Then $\bz$, $\bsigma$ (through $\alpha p\bbI$) and $\ff$ (through $\alpha\nabla p$) are singular at the origin. We compare three strategies, all with $k=0$: (a) the Galerkin method with adaptive refinement driven by the residual estimator $\Theta$ of Section~\ref{sec:resest}; (b) the MinRes method with adaptive refinement driven by the MinRes indicator $\eta_K$ of \eqref{eq:minres-indicator}; (c) the Galerkin method with uniform refinement. We use D\"orfler marking with $\theta=0.5$ and newest vertex bisection. For the Galerkin solutions we also compute the MinRes indicator $\|\ee_h^G\|_{\bbY_h}$ of Section~\ref{sec:compare} (one block-diagonal solve), and for the MinRes solutions we also compute $\Theta$. We consider three cases: (A) $\mu=\lambda=\alpha=s_0=\kappa=1$ and the smooth displacement $\bu = \frac{1}{10}(\sin(\pi x)\cos(\pi y),\,-\cos(\pi x)\sin(\pi y)+\frac12 xy)$; (B) the same displacement, with $\mu=1$, $\lambda=10^4$, $\alpha=1$, $s_0=0$, $\kappa=10^{-4}$; and (C) the parameters of (A) with the singular displacement
\[\bu = \frac{1}{10}\nabla\bigl(r^{5/3}\sin(5\theta/3)\bigr) = \frac{1}{6}\,r^{2/3}\bigl(\sin(2\theta/3),\,\cos(2\theta/3)\bigr).\]
This displacement is divergence free and harmonic, so $\bdiv(2\mu\beps(\bu))=\cero$ and $\ff=\alpha\nabla p\in\bL^2(\Omega)$. In case (C), $\bsigma$, $\bgamma$ and $\bz$ behave like $r^{-1/3}$ near the corner and belong to $\rH^{2/3-\epsilon}$ for all $\epsilon>0$, so that uniform refinement gives the rate $O(h^{2/3}) = O(N^{-1/3})${, in agreement with Theorems~\ref{th:rates} and \ref{th:minres-biot} with $s=2/3-\epsilon$}, while the optimal rate for $k=0$ is $O(N^{-1/2})$.

\begin{figure}[t]
\centering
\includegraphics{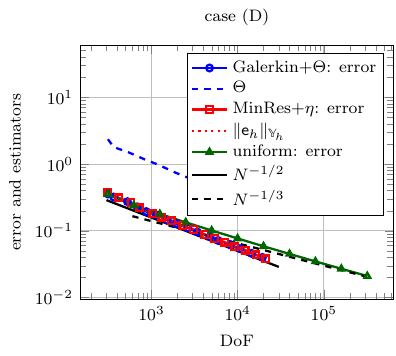}\qquad 
\includegraphics{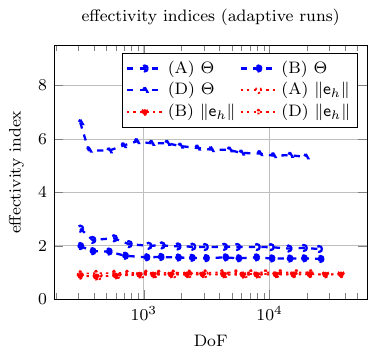}
\caption{L-shaped domain. Left: errors and estimators for adaptive Galerkin (driven by $\Theta$), adaptive MinRes (driven by $\eta$) and uniform refinement, case (C). Right: effectivity indices of $\Theta$ (Galerkin solution, blue) and of $\|\ee_h\|_{\bbY_h}$ (MinRes solution, red) along the adaptive runs, cases (A), (B) and (C).}\label{fig:lshape}
\end{figure}

\begin{figure}[t]
\centering
\includegraphics[width=0.245\textwidth]{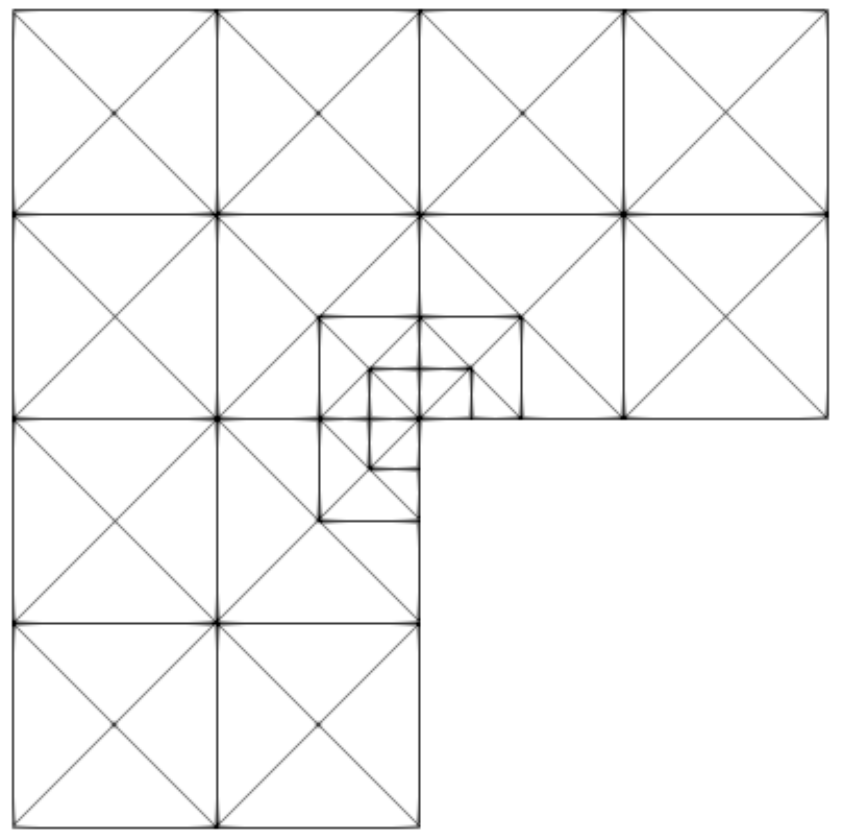}\hspace{0.04\textwidth}
\includegraphics[width=0.245\textwidth]{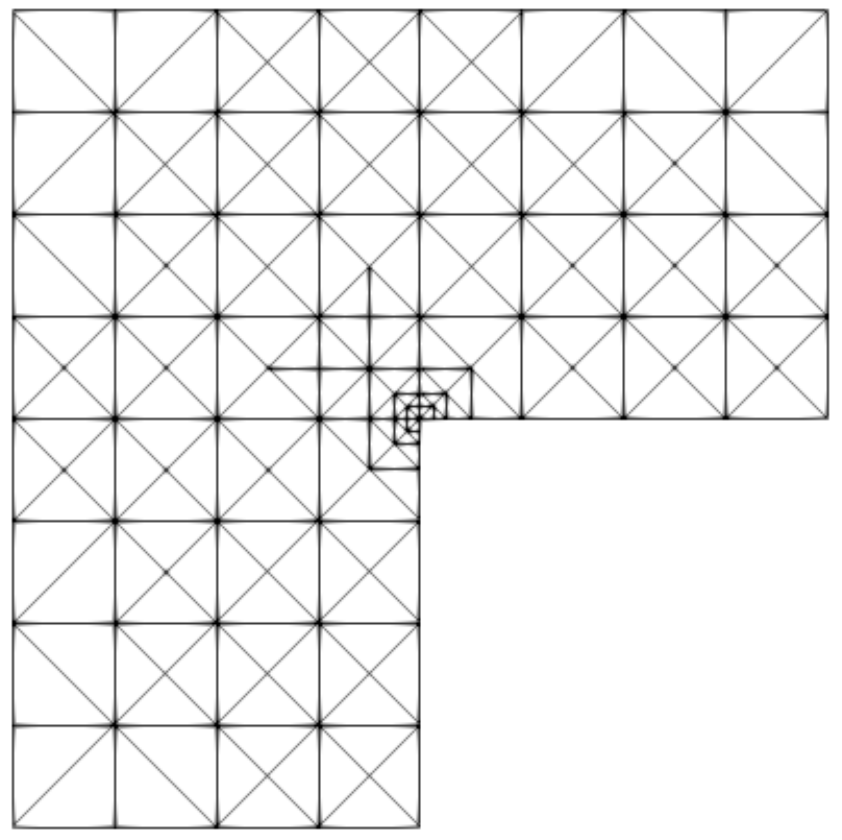}\hspace{0.04\textwidth}
\includegraphics[width=0.245\textwidth]{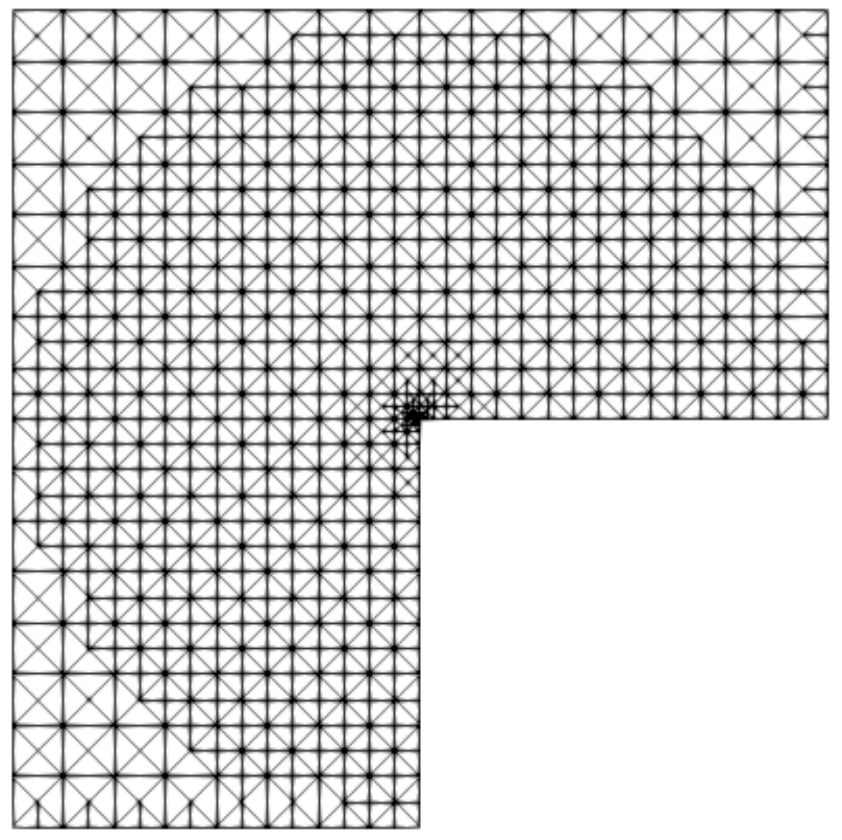}\\[2mm]
\includegraphics[width=0.245\textwidth]{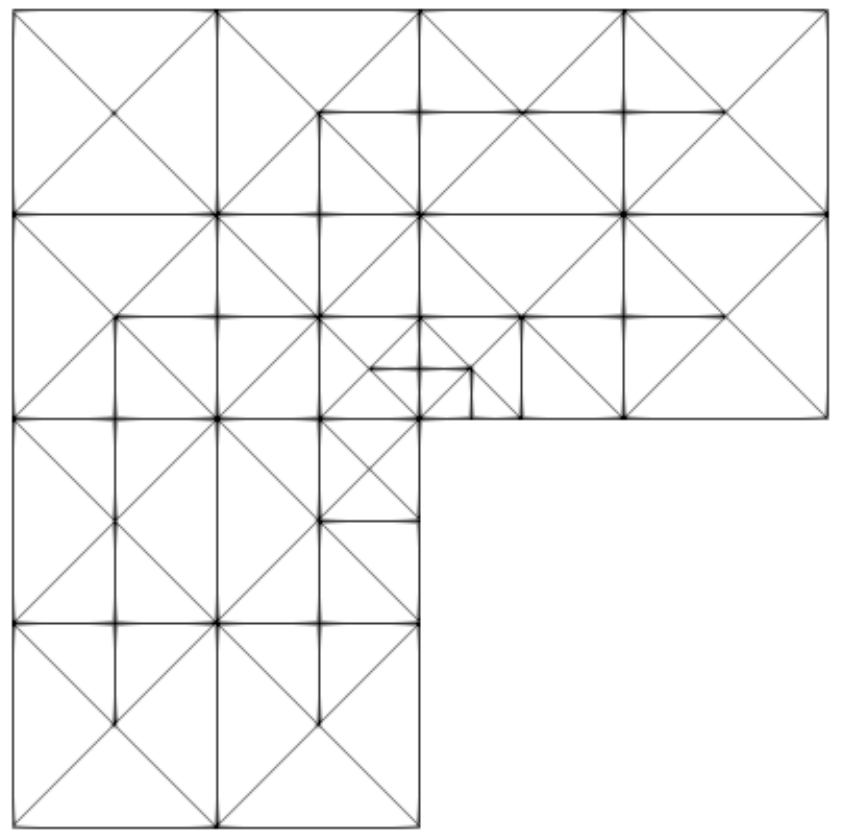}\hspace{0.04\textwidth}
\includegraphics[width=0.245\textwidth]{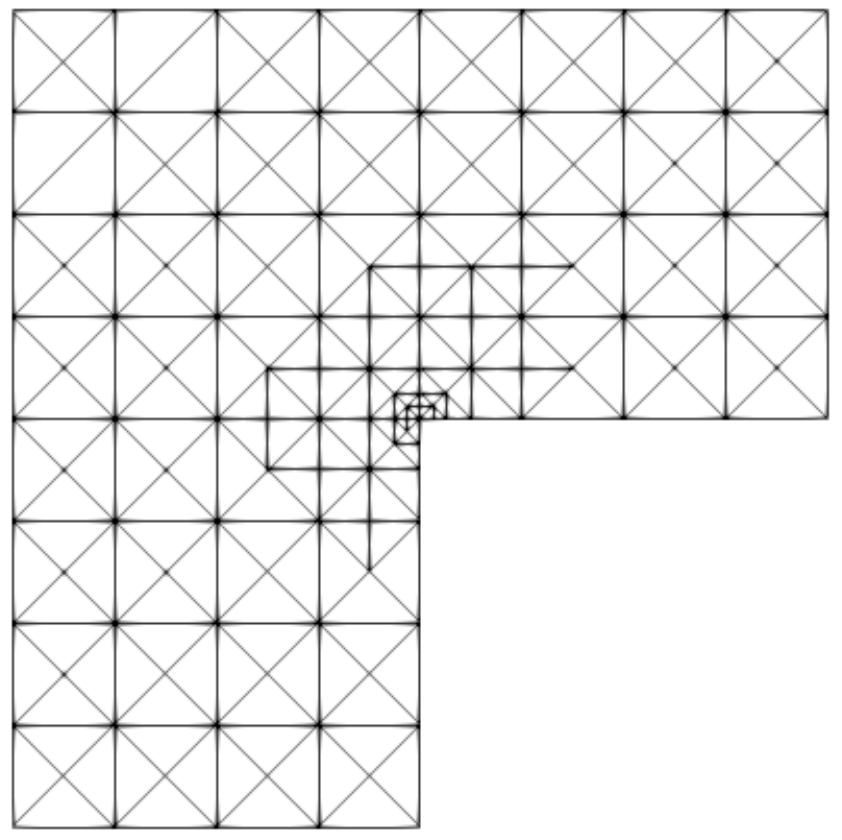}\hspace{0.04\textwidth}
\includegraphics[width=0.245\textwidth]{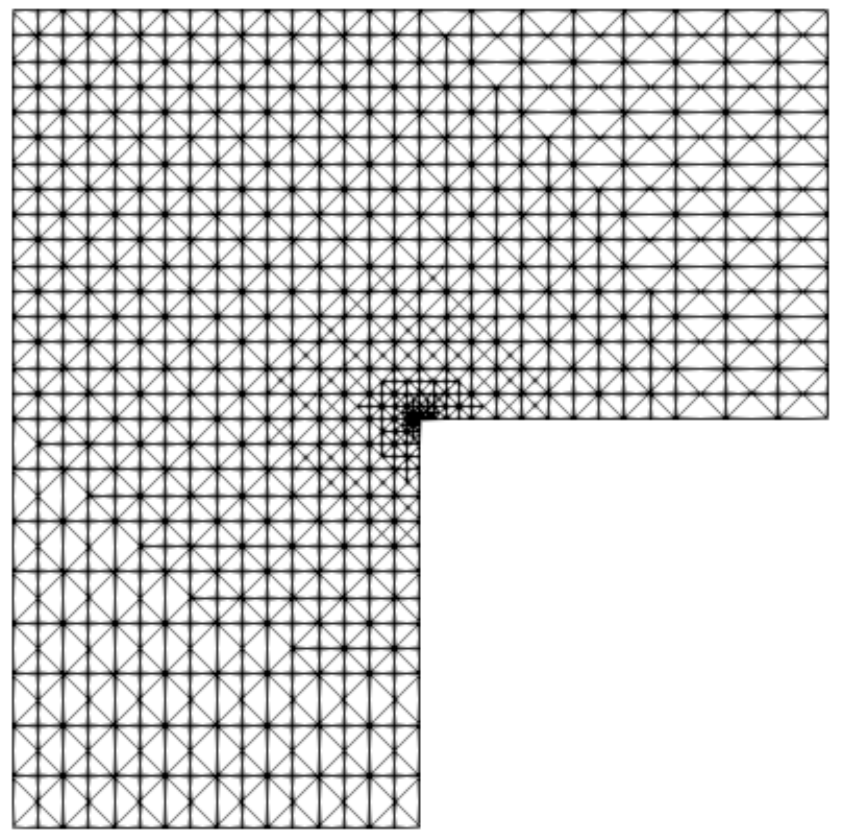}\\[2mm]
\includegraphics[width=0.245\textwidth]{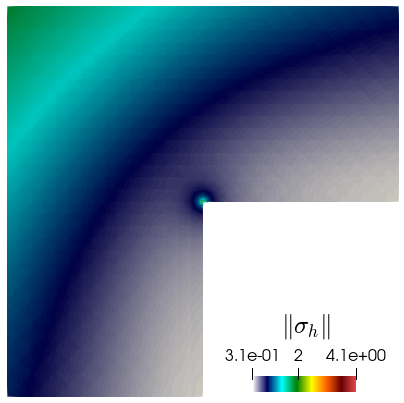}\hfill
\includegraphics[width=0.245\textwidth]{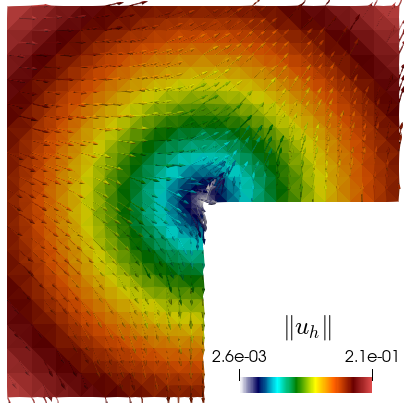}\hfill
\includegraphics[width=0.245\textwidth]{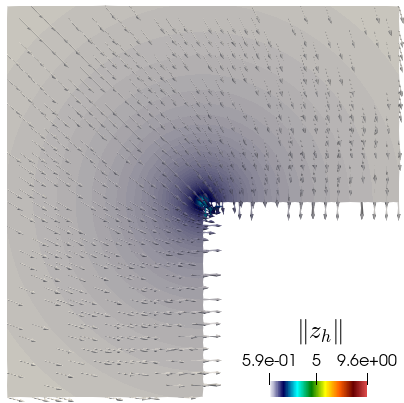}\hfill
\includegraphics[width=0.245\textwidth]{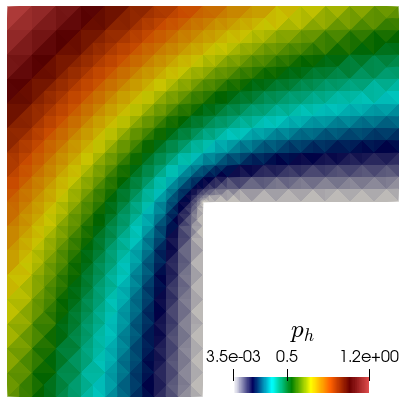}
\caption{L-shaped domain, case (C). Top: meshes of the Galerkin method with adaptive refinement driven by $\Theta$, after 4, 8 and 16 refinement steps. Middle: the same for the MinRes method with adaptive refinement driven by $\eta$. Bottom: Galerkin solution on the final adapted mesh: $\|\bsigma_h\|$, $\|\bu_h\|$ (with arrows for $\bu_h$), $\|\bz_h\|$ (with arrows for $\bz_h$), and $p_h$.}\label{fig:lshape-meshes}
\end{figure}

Figure~\ref{fig:lshape} shows the results. In case (C), uniform refinement gives the rate $N^{-0.37}$ on the finest meshes (close to the predicted $N^{-1/3}$), while adaptive refinement recovers the optimal rate: the observed rates are $N^{-0.50}$ for the Galerkin method driven by $\Theta$ and $N^{-0.52}$ for the MinRes method driven by $\eta$. Adaptive Galerkin reaches the error $4.0\cdot10^{-2}$ with $1.9\cdot10^4$ degrees of freedom, while uniform refinement needs $8\cdot10^4$ degrees of freedom for $3.5\cdot10^{-2}$. Figure~\ref{fig:lshape-meshes} shows the adapted meshes after 4, 8 and 16 refinement steps. Both estimators refine strongly towards the re-entrant corner, where $\bsigma$, $\bz$ and $\bgamma$ are singular, and they produce very similar meshes. The figure also shows the Galerkin solution on the final mesh: the stress and the flux concentrate at the corner, and the displacement field rotates around it. In cases (A) and (B), only the pressure is singular, and the smooth part of the stress dominates the total error, so the adaptivity gain is smaller.

{Both estimators give bounded effectivity indices in our numerical experiments.} The effectivity index of the MinRes indicator, $\|\ee_h\|_{\bbY_h}/\|\xx-\xx_h\|_{\bbX}$, lies between $0.86$ and $1.06$ in all cases, for all three strategies, and for both the Galerkin and the MinRes solutions. The effectivity index of $\Theta$ is also bounded, but its value depends more on the problem: it is about $2$ in case (A) on adapted meshes (and it grows from $2.6$ to $3.6$ under uniform refinement), between $1.5$ and $2.3$ in case (B), and between $5$ and $6$ in case (C). In these examples we do not observe the loss of efficiency for $\kappa\ll h_K^2$ allowed by Theorem~\ref{th:effic}, because the fluid contributions to $\Theta$ are small compared with the solid ones.

\subsection{Mandel's problem}\label{sec:mandel}
Mandel's problem is a classical benchmark for poroelasticity, because its analytical solution shows the non-monotone pressure response (Mandel--Cryer effect), which is difficult to reproduce with unstable discretisations \cite{abousleiman1996,cheng1988}. A long specimen $(-a,a)\times(-b,b)$ is squeezed between two rigid, frictionless and impermeable plates by a force $2F$ (per unit length), and the lateral sides $x=\pm a$ are traction free and drained. By symmetry we compute on $(0,a)\times(0,b)$, with $a=b=1$ and $F=10^3$, and the following conditions: on $x=0$, $u_x=0$, $(\bsigma\bn)_y=0$ and $\bz\cdot\bn=0$; on $y=0$, $u_y=0$, $(\bsigma\bn)_x=0$ and $\bz\cdot\bn=0$; on $x=a$, $\bsigma\bn=\cero$ and $p=0$; on $y=b$, $(\bsigma\bn)_x=0$, $\bz\cdot\bn=0$ and $u_y = w(t)$, where the plate displacement $w(t)$ is an additional scalar unknown, determined by the equilibrium of the plate, $\int_{y=b}(\bsigma\bn)_y = -F$. In the mixed formulation, the conditions on $\bsigma\bn$ and $\bz\cdot\bn$ are essential (imposed on single columns of the tensor-valued stress space), and the conditions on $\bu$, $w$ and $p$ are natural. We use backward Euler in time. After multiplying the mass balance by the time step $\Delta t$, each step has the form \eqref{eq:weak2}, with $\bkappa$ replaced by $\Delta t\,\bkappa$ and with a right-hand side that contains $(\bsigma^{n-1},p^{n-1})$; so the analysis of Sections~\ref{sec:model}--\ref{sec:minres} applies to each step, with constants independent of $\Delta t$. We take $E=10^4$, $\nu=0.2$, $\alpha=1$, $\kappa=10^{-4}$, and either $s_0=10^{-5}$ (case 1: Skempton coefficient $B=0.947$, undrained Poisson ratio $\nu_u=0.48$, consolidation coefficient $c=1$) or $s_0=0$ (case 2: incompressible constituents, $B=1$, $\nu_u=1/2$, $c=1.11$). We use 200 geometrically increasing time steps on $(0,2/c]$, starting from $\Delta t_1\approx1.6\cdot10^{-4}$, $k=0$, and a $32\times32$ mesh.

\begin{figure}[t]
\centering
\includegraphics[height=0.4\textwidth]{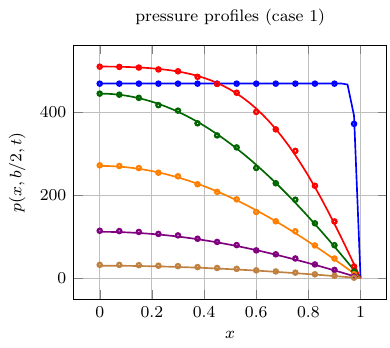}
\includegraphics[height=0.39\textwidth]{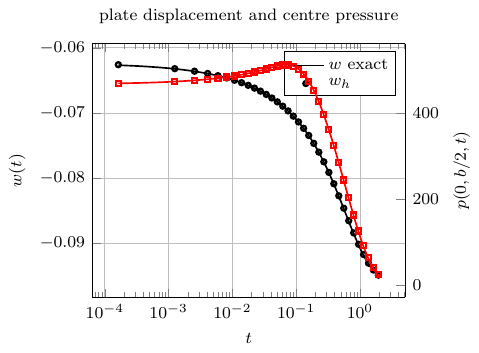}
\caption{Mandel's problem, case 1. Left: pressure profiles at $t\approx 1.6\cdot10^{-4},\,0.05,\,0.2,\,0.5,\,1,\,1.8$ (lines: analytical solution; markers: mixed method). Right: plate displacement (black) and pressure at the centre $x=0$ (red), showing the Mandel--Cryer effect.}\label{fig:mandel}
\end{figure}

Figure~\ref{fig:mandel} compares the numerical and the analytical solutions. The initial (undrained) pressure $p_0 = FB(1+\nu_u)/(3a)$, the increase of the pressure in the centre of the specimen at early times (Mandel--Cryer effect), and the plate displacement are reproduced accurately: the relative error of $w$ is below $1.4\cdot10^{-3}$ at all times, and the maximal pressure in the centre is $512.9$ (exact value $513.5$) in case 1 and $552.8$ (exact value $553.5$) in case 2. There are no pressure oscillations, also for $s_0=0$ and very small time steps. We also solved case 1 on a $16\times16$ mesh with the preconditioned MINRES method; the preconditioner is the Riesz map of Section~\ref{sec:prec}, extended by $2\mu|\Gamma_{\rm top}|$ for the plate unknown. The number of iterations stays between 37 and 53 for all time steps, although the scaled permeability $\Delta t\,\kappa$ changes by more than two orders of magnitude.

\subsection{A three-dimensional footing problem}\label{sec:footing}
Finally, we consider the three-dimensional footing benchmark used in \cite{rodrigo2024parameter} to test the robustness of block preconditioners. The domain is $\Omega = (-32,32)\times(-32,32)\times(0,64)$ (in m), and a uniform load of intensity $0.1$ is applied on the square $(-16,16)^2$ at the centre of the top face, that is, $\bsigma\bn = (0,0,-0.1)^{\tt t}$ there. The base $z=0$ is fixed ($\bu=\cero$), and the rest of the boundary is traction free. There is no flow through the loaded square ($\bz\cdot\bn=0$), and the rest of the boundary is drained ($p=0$). As in \cite{rodrigo2024parameter}, we take $E = 3\cdot10^4$, $\alpha=1$, $s_0=0$ (incompressible fluid), a fluid viscosity equal to one, and one time step of size $\tau = 0.01$, so that $\kappa = \tau K$, where $K$ is the permeability. We use $k=0$, that is, $\bbH^{\bsigma}_h$ made of row-wise $\mathbf{BDM}_1$ elements on tetrahedra, and the axial (vector) representation of the rotation.

\begin{figure}[h!]
\centering
\includegraphics[width=0.245\textwidth]{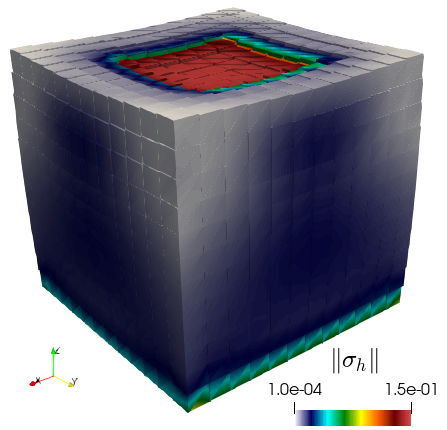}\hfill
\includegraphics[width=0.245\textwidth]{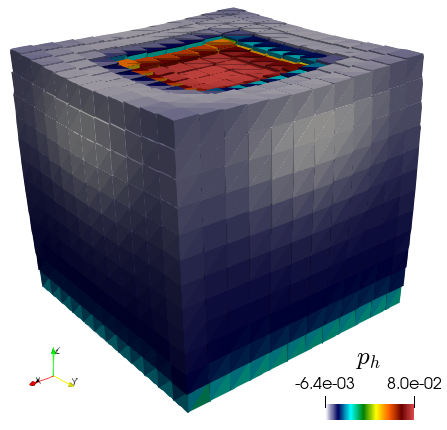}\hfill
\includegraphics[width=0.245\textwidth]{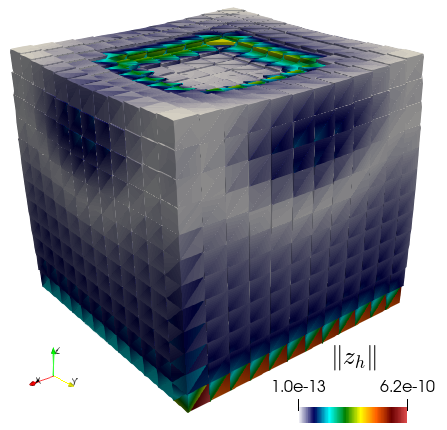}\hfill
\includegraphics[width=0.245\textwidth]{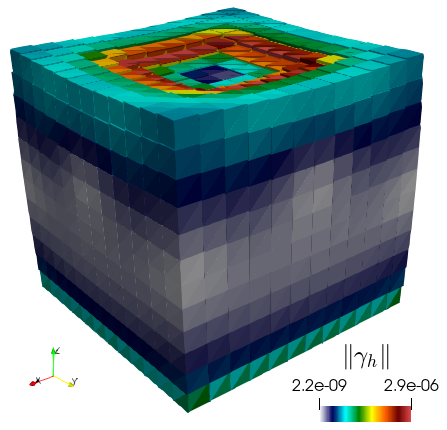}
\caption{3D footing problem with $K=10^{-6}$, $\nu=0.2$ and $n=12$: deformed configuration (displacement magnified by a factor $10^5$) coloured by $\|\bsigma_h\|$, $p_h$, $\|\bz_h\|$ and $\|\bgamma_h\|$ (from left to right), in physical units.}\label{fig:footing}
\end{figure}

The constants $C_{\rm d}$ and $C_{\rm e}$ of Lemma~\ref{lem:known}, and hence $\beta$, depend on the size of $\Omega$. Therefore, as usual, we first write the problem in non-dimensional form with the length scale $L=64$: with $\hat\bx = \bx/L$, $\hat\bu = \bu/L$, $\hat\bz = \bz/L$, $\hat\bsigma=\bsigma$ and $\hat p = p$, the equations \eqref{eq:poroelast} keep their form on $\hat\Omega = (-\frac12,\frac12)^2\times(0,1)$, with $\hat\kappa = \kappa/L^2$ and $\hat\ff = L\ff$. Without this scaling, we observed more than ten times as many iterations. We solve the Galerkin system with the MINRES method, preconditioned with the Riesz maps of the weighted norms, with a relative tolerance of $10^{-6}$. Table~\ref{table:footing} shows the number of iterations for different permeabilities $K$, Poisson ratios $\nu$ (up to the nearly incompressible value $\nu=0.499$), and meshes of $n\times n\times n$ cubes, each split into six tetrahedra. The number of iterations stays between $34$ and $92$. It shows no deterioration as $K$ decreases or as the mesh is refined, and it decreases as the material approaches the incompressible limit. This behaviour is consistent with the compliance-weighted stress block and with the parameter-robust preconditioner of Section~\ref{sec:prec}. Figure~\ref{fig:footing} shows the deformed configuration and the approximate stress, pressure, flux and rotation for $K=10^{-6}$, $\nu=0.2$ and $n=12$ (about $3.2\cdot10^5$ degrees of freedom). The pressure is concentrated below the loaded square, and it shows no spurious oscillations, although $s_0=0$ and the permeability is small; this is the regime where unstable discretisations produce non-physical pressure oscillations \cite{rodrigo2024parameter}. The displacements are small: the largest vertical displacement is about $7.2\cdot10^{-5}$\,m, which agrees with the size of the load relative to the Young modulus ($0.1/E\approx3.3\cdot10^{-6}$) times the height of the column. Therefore, in Figure~\ref{fig:footing} the displacement is magnified by a factor $10^5$ to show the deformation. Since the problem is linear, this is equivalent to multiplying the load by $10^5$, but it keeps the setting of \cite{rodrigo2024parameter}.

\begin{table}[t]
\centering\small
\caption{3D footing problem: number of preconditioned MINRES iterations (relative tolerance $10^{-6}$). Left: $\nu=0.2$, $n=8$ ($93\,984$ DoF) and varying permeability $K$. Middle: $K=10^{-6}$, $n=8$ and varying Poisson ratio $\nu$. Right: $K=10^{-6}$, $\nu=0.2$ and varying mesh.}\label{table:footing}
\begin{tabular}{@{}cc@{}}\toprule
$K$ & its\\\midrule
$1$ & 92\\ $10^{-2}$ & 81\\ $10^{-4}$ & 73\\ $10^{-6}$ & 73\\ $10^{-8}$ & 73\\ $10^{-10}$ & 73\\\bottomrule
\end{tabular}\qquad
\begin{tabular}{@{}cc@{}}\toprule
$\nu$ & its\\\midrule
$0.1$ & 82\\ $0.3$ & 62\\ $0.4$ & 51\\ $0.45$ & 44\\ $0.49$ & 37\\ $0.499$ & 34\\\bottomrule
\end{tabular}\qquad
\begin{tabular}{@{}ccc@{}}\toprule
$n$ & DoF & its\\\midrule
$4$ & $11\,592$ & 68\\ $8$ & $93\,984$ & 73\\ $12$ & $318\,600$ & 73\\\bottomrule
\end{tabular}
\end{table}

\bibliographystyle{siam}
\bibliography{references}
\end{document}